\documentclass[12pt,reqno]{amsart}

\usepackage[x11names]{xcolor}
\usepackage[linkcolor=Blue2,citecolor=purple,colorlinks]{hyperref}
\usepackage[tmargin=1in,bmargin=1in,rmargin=1in,lmargin=1in]{geometry}

\usepackage{color, bm, amscd, tikz-cd}

\usepackage{mathdots}
\usepackage{amsmath,amsthm,amssymb, mathrsfs, bbm}

\allowdisplaybreaks

\theoremstyle{plain}
\newtheorem{theorem}{Theorem}[section]

\newtheorem{lemma}[theorem]{Lemma}
\newtheorem{proposition}[theorem]{Proposition}

\theoremstyle{definition}
\newtheorem{definition}[theorem]{Definition}
\newtheorem{example}[theorem]{Example}

\newtheorem{remark}[theorem]{Remark}

\numberwithin{equation}{section}

\newcommand{\cP}{\mathcal{P}}

\newcommand{\N}{\mathbb{N}}

\newcommand{\R}{\mathbb{R}}
\newcommand{\C}{\mathbb{C}}

\newcommand{\Z}{\mathbb{Z}}
\newcommand{\D}{\mathbb{D}}
\newcommand{\T}{\mathbb{T}}
\newcommand{\ltt}{\left(}
\newcommand{\rtt}{\right)}

\newcommand{\one}{\boldsymbol{1}}
\newcommand{\ord}{\operatorname{ord}}

\newcommand{\bydef}{\stackrel{\rm def}{=}}
\usepackage{mismath}

\begin{document}
\title[Takagi-Pfister scheme]{Takagi-Pfister spectral analysis and rational approximation on the polydisk}

\author[M. Bhowmik]{Mainak Bhowmik }
\address{Indian Institute of Technology, Bombay, India }
\email{\tt mainak.bhowmik943@gmail.com, mainak@math.iitb.ac.in}

\author[A. Chatterjee]{Agniva Chatterjee}
\address{Bergische Universität Wuppertal, Wuppertal, Germany}
\email{chatterjee@uni-wuppertal.de, agnivachatterjee3@gmail.com}

\author[M. Putinar]{Mihai Putinar}
\address{University of California at Santa Barbara, CA} 
\email{\tt mputinar@math.ucsb.edu}





\begin{abstract} 
Takagi's treatment of the Carath\'eodory-Fej\'er problem associates a bounded holomorphic function in the unit disk with the leading solution of an antilinear eigenvalue problem for a truncated Hankel matrix. Pfister extended this eigenvalue problem to two variables and discovered that the resulting rational functions are no longer necessarily holomorphic. We study these functions on the polydisk as a Pad\'e-type approximation scheme for the Schur class. We prove locally uniform convergence whenever the denominators are zero-free, and we establish convergence in the sense of pluripotential theory: for specific classes of denominators, the approximants converge in capacity at a geometric rate. The capacity convergence holds for polynomials with positive coefficients belonging to the Schur class of the polydisk. The proof combines Perron-Frobenius theory applied to the multi-indexed Hankel matrix, the combinatorics of an associated interaction graph, and a partially killed random walk controlled by Donsker's invariance principle.
\end{abstract}

\maketitle

\section{Introduction} 
A holomorphic function $f$ on the unit polydisk $\D^d \subset \C^d$ is said to be a 
{\em Schur function}, provided $|f(z)| \leq 1$ for every $z \in \D^d$.
This article studies rational approximation, kept as constructive as possible, for Schur class functions on $\mathbb{D}^d$. From the rich, rather technical, and still developing realm of multivariate bounded holomorphic interpolation, we touch upon spectral analysis of a Hankel form induced by a bounded holomorphic symbol which is exploited as a gateway to a multivariate Pad\'e-type approximation scheme. 
In this pursuit, we closely follow two classical works: Takagi's century-old article \cite{Takagi} and Pfister's 1960 doctoral dissertation \cite{Pfister-thesis, Pfister}. Takagi's work provided a timely complement to the landmark contributions of Schur, Carath\'eodory, and Fej\'er to one-dimensional bounded holomorphic interpolation theory, whereas Pfister's thesis represents the first notable attempt to explore the multivariable counterpart of these classical advances. 

\subsection{The one-variable scheme of Takagi}
Let $f(z)=\sum_{j\ge 0}c_jz^j$ be a bounded holomorphic function in $\D$. For each non-negative integer $n$, the Carath\'eodory-Fej\'er problem \cite{CF} asks for the least supremum norm of a holomorphic function in $\D$ with prescribed Taylor coefficients $c_0,\ldots,c_n$. Complementing the contemporary work of Schur \cite{Schur}, Takagi \cite{Takagi} observed that the answer is encoded in an \emph{antilinear} eigenvalue problem:
\begin{align} \label{eq:Takagi-antilinear}
  B^{(n)}b=\sigma\,\overline{b},\quad \sigma\ge 0,\ \ b\in\C^{n+1}\setminus\{0\},  
\end{align}
for the complex symmetric Hankel matrix:
$$
B^{(n)}=\bigl(c_{n-i-j}\bigr)_{i,j=0}^{n}
=\begin{bmatrix}
c_n & c_{n-1} & \cdots & c_0\\
c_{n-1} & \reflectbox{$\ddots$} & c_0 & 0\\
\vdots & \reflectbox{$\ddots$} & \reflectbox{$\ddots$} & \vdots\\
c_0 & 0 & \cdots & 0
\end{bmatrix}.
$$
The largest admissible $\sigma$ is the operator norm $\sigma_n=\|B^{(n)}\|$, and a corresponding vector $b=(b_0,\ldots,b_n)$ produces the pair of polynomials
$$
q_n^*(z)=\sum_{j=0}^{n}b_jz^j \quad \text{and} \quad q_n(z)=\sum_{j=0}^{n}\overline{b_j}\,z^{n-j}=z^n\,\overline{q_n^*(1/\bar z)},
$$
which satisfy
$$
f\,q_n^*\equiv\sigma_n\,q_n \pmod{z^{n+1}} .
$$
Takagi's theorem asserts that, {\em after cancellation of common factors, $q_n/q_n^*$ is a finite Blaschke product of degree at most $n$, and that $\sigma_nq_n/q_n^*$ is the unique solution of the Carath\'eodory-Fej\'er problem}; see \cite[Theorem~I]{Takagi}. In particular, $\sigma_n\uparrow\|f\|_\infty$ and
$$
 \sigma_n\frac{q_n}{q_n^*}\rightarrow f\quad \text{as} \quad n\to\infty,
$$
uniformly on compact subsets of $\D$. Thus, every bounded holomorphic function in the disk is, constructively, a limit of constant multiples of finite Blaschke products which share with it a prescribed number of Taylor coefficients. Interpreted this way, Takagi's construction is a Pad\'e-type approximation scheme, based on the Takagi factorization of a complex symmetric matrix, in which the numerator is tied to the denominator by reflection. The same formulation, in which one looks directly for a multiple $\lambda\,q/q^*$ with prescribed initial Taylor coefficients, is presented in Akhiezer's lectures \cite{Akhiezer}. The far-reaching extension of this circle of ideas to all singular values of infinite Hankel operators is due to Adamyan, Arov and Kre\u{\i}n \cite{AAK}; see also \cite{FF, Peller-book}. A non-stationary version of (Schur-)Takagi problem has been studied by Alpay, Dewilde and Volok \cite{Alpay}.

\subsection{Pfister's contribution in multivariables}
Pfister's 1960 doctoral dissertation \cite{Pfister-thesis} and the companion article \cite{Pfister} are to our knowledge the first study of the coefficient problem for bounded holomorphic functions of two variables. He also remarked that the restriction to two variables is of a technical nature. We briefly describe below his contributions relevant to our rational inner approximation theme in the polydisk setting.
\begin{definition}[Rational inner function] \label{def:RIF}
A bounded holomorphic function $f$ on $\D^d$ is said to be {\em rational inner} provided $f$ is rational with poles off $\D^d$ and is unimodular almost everywhere with respect to the product arc-length measure $\Theta_d$ on the $d$-torus $\mathbb{T}^d$, the distinguished boundary of $\D^d$.
\end{definition}
Clearly, the finite Blaschke products are rational inner functions on $\D$. A simple exercise in complex analysis shows that these are all rational inner functions in $\D$. Pfister observed that the quotients $P/P^*$ are Schur functions in $\D^d$, where $P$ is a polynomial of multi-degree at most $n=(n_1, \dots, n_d)$ such that its reflection polynomial given by $P^*(z) = z^n \overline{P(1/\bar{z})}$ is a nonvanishing in $\D^d$. Moreover, every function holomorphic in $\D^d$, continuous on $\overline{\D}^d$ and unimodular on $\T^d$ is of this form. See \cite[Satz~3 and Satz~4]{Pfister-thesis}. Although Pfister originally considered quotients of the form $P^*/P$, for the purpose of the present article we use the reciprocal of those with appropriate modifications. 
The structure rational inner functions (as quotients of the above form) on $\D^d$ were later established in full generality by Rudin \cite[Theorem~5.2.5]{Rudin-book}. See \cite{Knese} for a recent survey on rational inner functions and \cite{BP} for a superresolution phenomena based on these extremal functions.

In connection with Carath\'eodory-Fej\'er interpolation, Pfister noted that a Schur function on $\D^d$ whose Taylor coefficients agree, up to the multi-degree $n=(n_1, \dots, n_d)$, with those of a quotient $P/P^*$ of multi-degree $n$ coincides with it \cite[Satz~8]{Pfister-thesis}. Requiring that a scalar multiple $\sigma P/P^*$ has prescribed Taylor coefficients up to the multi-degree $n$ leads to the {\em antilinear eigenvalue problem} as in \eqref{eq:Takagi-antilinear}, now for a multi-indexed Hankel matrix. Every holomorphic function in $\D^d$ with these Taylor coefficients has supremum norm at least $\sigma$, for every eigenvalue $\sigma$, and among the rational solutions $\sigma P_\sigma/P_\sigma^*$ at most those belonging to the largest eigenvalue $\sigma_n$ can be holomorphic in $\D^d$; see \cite[Satz~10]{Pfister-thesis}. 

In contrast with one-variable theory, the necessary condition $\sigma_n \le 1$ is not sufficient for the existence of a Schur function with the prescribed Taylor coefficients: there are data with $\sigma_n=1$ for which no such extremal rational function is holomorphic in $\D^d$. This is illustrated by an explicit determination of the coefficient body for prescribed Taylor data up to multi-degree $(1,1)$; see Satz~11, Satz~12 and $\S 6$ in \cite{Pfister-thesis}. Because the degree-by-degree correspondence between a prescribed set of Taylor coefficients up to a multi-degree $n$ and a rational inner function of multi-degree $n$ breaks down in several variables, Pfister provided an independent approximation theorem \cite[Satz~14]{Pfister-thesis}.
It asserts that every Schur function on $\D^d$ is a limit, uniformly on compact subsets, of rational inner functions. The proof exploits the Taylor expansion of the original Schur function and is independent of the eigenvalue problem. This is an analogue of Carath\'eodory approximation \cite[Section~284]{Caratheodory} in the polydisk setting.
See also the independent work \cite[Theorem~5.5.1]{Rudin-book} and \cite{Rudin-Stout} by Rudin and Stout. Recently, Alpay and his collaborators gave a different proof this approximation result using dilation theoretic technique  \cite{ABJK-blms}. The approximation result as well as structure of rational inner functions in the quotients of polydisk have been established in \cite{BK-JFA}.

 The solvability of the Carath\'eodory-Fej\'er problem on the polydisk is by now understood in terms of Agler-type positivity and commutant lifting \cite{Agler-Adv.Op.Th, Ball-Li-Timotin-Trent, Dautov-Khud, Eschmeier-Patton-Putinar, Gupta-Misra, Woerdeman}. The price to pay for adapting the well understood one complex variable setting to several complex variables is two fold: the powerful transfer function realization of Schur functions holds only for a more restrictive set of functions known as the Schur-Agler class \cite{Agler-Adv.Op.Th, Ball-Li-Timotin-Trent} and more importantly for the present article, deciding whether an arbitrary holomorphic function \(f : \mathbb{D}^d \to \mathbb{D}\) belongs to this class remains fundamentally non-constructive. Recently, a solvability criterion for the Carath\'eodory-Fej\'er problem in the Schur class via contractivity of a linear functional has been obtained in \cite{KD-Sarkar}. With all inherent limitations, the Pad\'e-type approximation scheme we propose is algorithmic and it applies to Schur functions outside the Schur-Agler class.

What Pfister's work leaves open is the behaviour of the eigen-solutions of the antilinear problem themselves. Although he showed that for a power series holomorphic in $\D^d$ defines a Schur function if and only if the condition $\sigma_n \le 1$ holds for every multi-index $n \in \N_0^d$. But this does not provide a solvability criterion for the Carath\'eodory-Fej\'er interpolation problem (for a finite Taylor data) in the Schur class. We return to Takagi and Pfister from today's perspective, in arbitrary dimension $d$, and ask to what extent, and in what sense, the constructive sequence produced by the largest eigenvalue still approximates the given function.

\subsection{The Takagi-Pfister scheme}
Let $f$ be a Schur function in $\D^d$. For a multi-index $n\in\N_0^d$ let $\C_n[z]$ be the space of polynomials of multi-degree at most $n$, let $\cP_n$ be the orthogonal projection of the Hardy space $H^2(\D^d)$ onto $\C_n[z]$, and consider the operators
$$
T_n q=\cP_n(fq),\quad (C_nq)(z)=q^*(z)=z^n\,\overline{q(1/\bar z)},\quad \text{for }\ q\in\C_n[z].
$$
The \emph{Takagi-Pfister problem} asks for $\sigma\ge 0$ and $q\ne 0$ in $\C_n[z]$ satisfying 
\begin{align} \label{eq:TP-problem-intro}
   T_nC_nq=\sigma q.
\end{align}
We shall demonstrate that in the monomial basis of $\C_n[z]$, this is again a Takagi problem $B^{(n)}b=\sigma\overline b$ for the multi-indexed Hankel matrix $B^{(n)}=(c_{n-\alpha-\beta})_{\alpha,\beta\le n}$ built from the Taylor coefficients of $f$. The largest eigenvalue is $\sigma_n=\|T_n\| \le 1$ and $\sigma_n$ tends to $\|f\|_\infty$ as $\min n\to\infty$, and a normalized eigenpolynomial $q_n$ satisfies
$$
f\,q_n^*=\sigma_nq_n+r_n \quad \text{with} \quad  r_n \in H^2(\D^d)\ominus \C_n[z],
$$
where $H^2(\D^d)$ is the Hardy-Hilbert space on $\D^d$.
The rational function
$$
R_n=\sigma_n\frac{q_n}{q_n^*}
$$
is our approximant. It has constant modulus $\sigma_n$ almost everywhere on the torus $\T^d$, and when $q_n^*(0)\neq 0$ its Taylor coefficients agree with those of $f$ for all multi-indices $\alpha\le n$. The zero set of the extremal denominator $q_n^*$ is a hypersurface which in general cannot be kept outside $\D^d$, so that $R_n$ need not be a Schur function, nor even holomorphic in the polydisk; moreover, $R_n$ need not be unique when $\sigma_n$ is a multiple singular value of $B^{(n)}$.

\subsection{Main results}
The first group of results describes the situations in which the one-variable picture persists for the Schur function $f$ in $\D^d$.
\begin{itemize}
\item[(a)] If the extremal denominators $q_n^*$ have no zeros in $\D^d$ along a sequence with $\min n\to\infty$, then the approximants $R_n$ are rational Schur functions interpolating the Taylor coefficients of $f$ up to the multi-degree $n$, and $R_n\to f$ uniformly on compact subsets of $\D^d$ (see Theorem~\ref{thm:zero-free}).
\item[(b)] This is the case when $f(z)=\prod_{j}\varphi_j\bigl(z_{J_j}^{\gamma_j}\bigr)$ which is a product of pullbacks of one-variable Schur functions by monomials in disjoint groups of variables; here $T_n$ is a tensor product, $\sigma_n$ is the product of the one-variable Takagi numbers, and $q_n/q_n^*$ is uniquely determined (see Theorem~\ref{th:pullback 1D}).
\item[(c)] If $\sigma_n=1$ for some $n$, then $f$ is a rational inner function and $f=q_n/q_n^*$. Thus, rational inner functions are recognized by the scheme in finitely many steps, whereas a polynomial which is not a monomial never is (see Subsection~\ref{subsec:detection-RIF}).
\item[(d)] We also provide a variational method for the computation of the pair $(\sigma_{2n},q_{2n})$ for each multi-index $n\in \N_0^d$. More specifically, the pair can be computed by maximizing the Hankel form 
$$\operatorname{Re} \int_{\T^d}f(\zeta)\varphi(\zeta)^2\,d\Theta_d(\zeta) $$ over trigonometric polynomials $\varphi$ of unit $L^2(\T^d)$-norm with Fourier coefficient supported in the box $\prod_{j=1}^d [-n_j,n_j]$. We observe that the probability measures $|\varphi_{2n}|^2\ d\Theta_d$ associated with the maximizers concentrate on the norm attaining set $\{ \zeta \in \T^d: |f(\zeta)| = \|f\|_\infty \}$ (see Proposition~\ref{prop:norm-attain-set}).
\end{itemize}

Although the one-variable phenomenon persists in the cases mentioned above, in higher dimensions the nature of this convergence scheme is far more intricate, as captured in our next result.

\begin{theorem}[Theorem~\ref{th:counter} below]\label{thm:intro-counter}
Let $f(z_1,z_2) = (z_1 + z_2)/2$ on $\D^2$, 
and let $n=n(k)=(k,k)$, $k\in \N$. Then, the normalized eigenpolynomials of the antilinear problem \eqref{eq:TP-problem-intro} associated with the largest eigenvalue $\sigma_n=\cos \frac{\pi}{2(k+1)}$ form a one-parameter family $q_{n,\theta}$, $\theta\in\R$, and, with $\tau=e^{2i\theta}$,
\begin{align*}\label{eq:counter closed}
\sigma_n\frac{q_{n,\theta}(z_1,z_2)}{q_{n,\theta}^*(z_1,z_2)}=\sigma_n\,\frac{2\sigma_nz_1z_2+\tau(z_1+z_2)}{2\sigma_n\tau+z_1+z_2}.
\end{align*}
Moreover, for every fixed $\tau\in\T$, as $k\rightarrow\infty$,
\begin{align*}
\sigma_n\frac{q_{n,\theta}(z_1,z_2)}{q_{n,\theta}^*(z_1,z_2)}\rightarrow \frac{2z_1z_2+\tau(z_1+z_2)}{2\tau+z_1+z_2},
\end{align*}
uniformly on compact subsets of $\D^2$.
\end{theorem}
This theorem shows that for any $\tau\in\T$, the approximants converge to $f$ only on the compact sets of the diagonal $\{(z_1,z_2)\in\D^2: z_1=z_2\}$, which depicts the limitations of the Takagi-Pfister scheme in higher dimensions.  
Each approximant has a polar line $z_1+z_2=-2\sigma_n\tau$ crossing the bidisk, and these lines escape to the boundary point $(-\tau,-\tau)$, the singularity of the limit. 
The mechanism behind this limitation is arithmetic: the exponents of $f$ differ by multiples of $(1,-1)$, the Takagi matrix $B^{(n)}$ splits into blocks indexed by total degree, and the extremal vectors live on monomials of degree $k-1$ and $k$, far from the origin. 
 
Since this shortcoming prevents locally uniform convergence, recovering convergence for the Takagi-Pfister approximants requires a weaker mode of convergence. In Pad{\'e} approximation, the standard remedy for wandering poles is convergence in capacity, as in the theorems of Nuttall and Pommerenke \cite{Nuttall, Pommerenke}, Gonchar \cite{Gonchar} and Stahl \cite{Stahl}; multivariate Pad\'e schemes of Montessus de Ballore type are studied in \cite{Cuyt, Guillaume-Huard}. On the polydisk, the analogue of logarithmic capacity is the relative capacity $\operatorname{cap}^*(\cdot,\mathbb{D}^d)$ of Bedford and Taylor \cite{BT82}, which measures the size of Borel sets and vanishes exactly on pluripolar sets (see Section~\ref{sub:pp}). Uniform convergence on compact subsets implies convergence in relative capacity, so the latter is a strictly more flexible criterion, since it tolerates exceptional sets of small capacity, such as the zero sets of the denominators.

Our capacity convergence result below shows that along the diagonal sequence $n=k\one$, where $\one=(1,\ldots,1)\in\N^d$, under a suitable decay condition on the denominators $q_n^*$, the approximants $R_n$ converge to $f$ in (relative) capacity.
\begin{theorem}[Theorem~\ref{th:conv cap} below]\label{thm:intro-cap}
Let $f$ be a Schur function on $\D^d$ and let $q_n$, $n=k\one$, be normalized eigenpolynomials for the largest eigenvalue $\sigma_n$ of the Takagi-Pfister problem \eqref{eq:TP-problem-intro}. Assume that
$$
\Phi_n=\frac1k\log|q_n^*|\rightarrow 0\quad\text{in }L^1_{\operatorname{loc}}(\D^d).
$$
Then, for any compact set $F\subset\D^d$, and any $\varepsilon >0$, as $k\rightarrow\infty$,
\begin{align*}
\operatorname{cap}^*\ltt\left\{z\in F:\frac{1}{k}\log\left|f(z)-\sigma_n\frac{q_n(z)}{q_n^*(z)}\right|>\log|z|_\infty+\varepsilon \right\},\D^d\rtt\rightarrow 0.
\end{align*}
Consequently, as $k\rightarrow\infty$, the sequence of rational functions $\sigma_n\frac{q_n}{q_n^*}$ converges in capacity to $f$ on $\D^d$.
\end{theorem}
The rate of convergence is governed by $\log|z|_\infty$, the pluricomplex Green's function of $\D^d$ with pole at the origin (Remark~\ref{rk:pcomplx green}). The proof rests on the bound of the remainder $|f(z)q_n^*(z)-\sigma_nq_n(z)|^2\le d\,|z|_\infty^{2(k+1)}(1-|z|_\infty^2)^{-d}$ (Proposition~\ref{le:error est}) and on a standard capacity estimate for sublevel sets of plurisubharmonic functions.  
It is worth mentioning that the proof of Theorem~\ref{thm:intro-counter} reveals that $\Phi_n(z)\to\log \max \{|z_1|, |z_2|\} <0$ in $L^1_{\operatorname{loc}}(\D^2)$, rather than converging to $0$. Hence the example does not satisfy the hypothesis of our convergence theorem. However, our final main result identifies a large class of symbols for which the criterion above can be verified. 

For a polynomial $f=\sum_{\mu\in S}c_\mu z^\mu$ with $c_\mu\neq0$ for $\mu\in S$, let $H_f\subset\Z^d$ be the subgroup generated by the differences $S-S$.

\begin{theorem}[Theorem~\ref{th:subclass conv} and Theorem~\ref{prop:extremal-perron} below]\label{thm:intro-positive}
Let $f=\sum_{\mu\in S}c_\mu z^\mu$ be a polynomial with $c_\mu>0$ for all $\mu\in S$, $|S|\ge 2$ and $H_f=\Z^d$. Then for all large $k$ the top singular value $\sigma_n$ of \eqref{eq:TP-problem-intro}, $n=k\one$, of the Takagi matrix $B^{(n)}$ is simple. The associated normalized extremal denominator $q_n^*$ is unique up to sign and has non-negative coefficients, and $k^{-1}\log|q_n^*|\to 0$ in $L^1_{\operatorname{loc}}(\D^d)$. Consequently, 
$$\sigma_nq_n/q_n^*\to f \quad \text{in capacity on } \D^d,$$
at the geometric rate of Theorem~\ref{thm:intro-cap}.
\end{theorem}
The symbols $(1+z_1+z_2)/3$ and $(z_2^2+z_1z_2+z_1^3)/3$ are covered, whereas $(z_1+z_2)/2$, for which $H_f=\Z(1,-1)$, is not. The lattice condition is therefore sharp in the sense that it separates Theorem~\ref{thm:intro-positive} from Theorem~\ref{thm:intro-counter}. By a rotation of the variables our result extends to symbols with $c_\mu=e^{i\theta}\omega^\mu|c_\mu|$, $\omega\in\T^d$.

For a symbol with positive coefficients, normalized by $f(\one)=\|f\|_\infty=1$, the Takagi matrix $B^{(n)}$ is real, symmetric and entrywise non-negative, and the antilinear problem becomes a Perron-Frobenius problem. The argument of the proof of Theorem~\ref{thm:intro-positive} has a combinatorial, a spectral and a probabilistic part.

We view the matrix $B^{(n)}$ as the weighted adjacency matrix of a graph on the box $V_n=\{\gamma \in \N_0^d: 0\le\gamma\le n\}$, with an edge $\gamma\sim\delta$ whenever $n-\gamma-\delta\in S$. A walk of two steps translates $\gamma$ by an element of $S-S$, and a balanced-ordering argument based on the Steinitz lemma shows that, when $H_f=\Z^d$, all vertices at a fixed distance from the boundary of the box lie in one connected component---termed as {\em the bulk component}. All other components are confined to a boundary layer of width independent of $n$.

The matrix $K_n=(B^{(n)})^2$ is substochastic: away from the boundary it is the transition matrix of the symmetric random walk on $\Z^d$ whose step distribution 
$$p(\gamma)=\sum_{\mu-\mu'=\gamma}c_\mu c_{\mu'}, \quad \gamma \in \Z^d,$$ consists of the Fourier coefficients of $|f|^2$ on $\T^d$, and at the boundary of the box $V_n$ the walk is killed. The norms of the diagonal blocks of $B^{(n)}$ supported on the components inside the boundary stay below a constant $\vartheta<1$, while $1-\sigma_n=O(k^{-2})$ along the diagonal sequence $n=(k, \ldots, k)$. Hence the block corresponding to the bulk component alone carries the largest singular value $\sigma_n$ and the block is primitive as the bulk component contains an odd closed walk. Consequently, the Perron-Frobenius theorem yields a simple top singular value and a non-negative Takagi vector $b$. More precisely, the entries of $b$ are strictly positive on the bulk component and zero elsewhere in $V_n$. In particular, the order of vanishing of $q_n^* = \sum_{\gamma \in V_n} b_\gamma z^{\gamma}$ at the origin is bounded independently of $n$.

Finally, we show that for $n=k\one$ with large enough $k \in \N$, $q_n^*(t\one)=\sum_{\gamma\in V_n} b_\gamma t^{|\gamma|_1}$ is not exponentially small for $0<t<1$, that is, that $b$ carries a fixed amount of mass on monomials of degree $o(k)$. 
Finally, the eigenvalue equation 
$$b=\sigma_n^{-2L}K_n^Lb\ge K_n^Lb $$ 
with $L\approx k^2$ steps transports this interior mass to a corner box of side $\delta k$ for $\delta \in (1, 1/4)$.
We use the Donsker's invariance principle and the positive probability of having a Brownian path inside a small ball around a linear path starting at the origin to demonstrate that the killed random walk started anywhere in the interior of $V_n$ reaches the corner box without leaving $V_n$ with probability bounded below uniformly in $k$. Letting $\delta\to0$ gives $\lim_k k^{-1}\log q_n^*(t\one)=0$ which yields $\lim_k \Phi_n(t\one) \ge 0$, the key step for the proof Theorem~\ref{thm:intro-positive}.

\subsection{Organization of the paper}
Section~\ref{sec:prelim} collects notation and the facts from pluripotential theory and probability used later. Section~\ref{sec:eigenvalue-problem} introduces the antilinear eigenvalue problem and the approximation scheme, and contains the results (a)--(d). Section~\ref{sec:Limitation} is devoted to the example of Theorem~\ref{thm:intro-counter}. Convergence in capacity is treated in Section~\ref{sec:capacity}, where Theorem~\ref{thm:intro-cap} is proved. 
Sections~\ref{Sec:lattice} and~\ref{Random-walk} contain the graph-theoretic and probabilistic analysis of the Takagi matrix of a positive polynomial symbol and the proof of Theorem~\ref{thm:intro-positive}. Section~\ref{sec:conlusion} gathers concluding remarks.

\section{Preliminaries} \label{sec:prelim}

\subsection{List of Notations} We list the notations which are frequently used throughout the paper below.
\begin{itemize}
    \item $\N_0 = \N \cup \{0\}$.
    \item We mostly use $n, \alpha, \beta, \eta, \gamma, \gamma', x, y$ as elements of $\N_0^d$ and $k\one=(k,..,k) \in \N_0^d$ with $\one=(1,\ldots, 1) \in \N^d$. Also, $\min n = \min \{n_1, \ldots, n_d\}$.
    \item  For $x=(x_1, \ldots, x_d), y=(y_1, \ldots, y_d) \in \R^d$, $x\le y \Leftrightarrow x_j \le y_j$ \ for every $j$.
    \item For $x\in \C^d$, $|x|_p=(\sum_{j=1}^d |x_j|^p)^{1/p}$ for $1\le p < \infty$ and $|x|_\infty = \max_{1\le j \le d}|x_j|$.
    \item For $f\in H^2(\D^d)$, $\|f\|_2$ denotes the Hardy space norm of $f$. 
    \item $\C_n[z]$ is the collection of polynomials in $d$ complex variables $z=(z_1, \ldots, z_d)$ of multi-degree less than or equal to $n\in \N_0^d$.
    \item For $n\in \N_0^d$, $z^n = \prod_{j=1}^d z_j^{n_j}$.
    \item $\mathcal{P}_n$ denotes the orthogonal projection from $H^2(\D^d)$ onto $\C_n[z]$.
\end{itemize}

\subsection{Pluripotential theoretic objects}\label{sub:pp}
Here we collect some of the preliminary objects in pluripotential theory which will be essential for our study. For a domain $\Omega\subset\C^n$, let $\operatorname{PSH}(\Omega)$ denote the class of real-valued plurisubharmonic (psh) functions on $\Omega$. Let us consier $u\in \operatorname{PSH}(\Omega)\cap L^\infty_{loc}(\Omega)$. Then, according to the Bedford-Taylor theory, the complex Monge-Amp{\`e}re operator of $u$, given by $(dd^cu)^n$ is well-defined as a positive Borel measure on $\Omega$. For more details regarding the definition of the complex Monge-Amp{\`e}re operator, see {\cite{BT76}, \cite{Klimek}, and \cite{GZ17}}. A fundamental objective of the complex Monge-Amp{\`e}re operator is to define a notion of capacity that measures the size of subsets in a domain. 
\begin{definition}[Relative and outer capacity of Borel sets] Let $\Omega\subset\C^n$ be a domain, and $E$ be a Borel set in $\Omega$. The {\em relative capacity} of $E$ in $\Omega$ is defined by
\[
\operatorname{cap}\ltt E,\Omega\rtt\bydef\sup\left\{\int_{E}(dd^cu)^n: u\in \operatorname{PSH}(\Omega), -1\leq u\leq 0 \right\},
\]
and the {\em outer capacity} of $E$ in $\Omega$ is defined as
\[
\operatorname{cap}^*\ltt E,\Omega\rtt\bydef\inf\{\operatorname{cap}\ltt G,\Omega\rtt: E\subset G, \text{ for } G \text{ open in }\Omega \}
\]
\end{definition}
For any relatively compact Borel set $E \Subset \Omega$, the relative capacity $\operatorname{cap}^*\ltt E,\Omega\rtt$
is finite and is equal to $\operatorname{cap}\ltt E,\Omega\rtt$. This follows from the so-called Chern--Levine--Nirenberg inequalities; for more details, see {\cite[Chapter~3]{Klimek}}. Also, for any two Borel subsets $E_1\subset E_2\subset\Omega$, it follows that $\operatorname{cap}^*\ltt E_1,\Omega\rtt\le \operatorname{cap}^*\ltt E_2,\Omega\rtt$, see \cite[Proposition 3.5.1]{Klimek}. An important property of the outer capacity, which captures the size of a set, is that when $\Omega$ is a convex (more generally hyperconvex) domain, a Borel set $E \subset \Omega$ is pluripolar, i.e. $E$ is 
contained in the $-\infty$ set of a plurisubharmonic function on $\Omega$, if and only if
$\operatorname{cap}^*(E,\Omega)=0$, see {\cite[\S 4.7]{Klimek}}. For any domain $\Omega$, a relatively closed pluripolar set $E\subset\Omega$ is ``small" in the sense that the Lebesgue measure of $E$ is $0$, as well as every locally bounded plurisubharmonic (or holomorphic) function on $\Omega\setminus E$ extends to a plurisubharmonic (or holomorphic) function on $\Omega$. The following notion of convergence captures convergence of a sequence of Borel measurable functions away from a pluripolar set. 
\begin{definition}[Convergence in capacity] Let $\Omega\subset\C^n$ be a domain. A sequence of Borel measurable functions $u_j$ on $\Omega$ is said to be {\em converging in capacity} to a Borel measurable function $u$ on $\Omega$, if for every $\varepsilon >0$, and for all compact sets $K\subset\Omega$,
\[
\operatorname{cap}^*\left(\left\{z\in K:|u_j(z)-u(z)|\geq \varepsilon \right\},\Omega\right)\rightarrow 0,\quad \text{as } j\rightarrow\infty. 
\]
\end{definition}
Convergence in capacity of a locally uniformly bounded sequence $u_j$ of Borel measurable functions to a Borel measurable function $u$ implies convergence in $L_{\mathrm{loc}}^1(\Omega)$, as $j\rightarrow\infty$, see \cite[Lemma~4.24]{GZ17}. The converse fails in general, but the lemma below gives a partial special case where it holds.
\begin{lemma}\label{le:cap conv L^1 conv}
    Let $\Omega\subset\C^n$ be a domain, $u_j\in \operatorname{PSH}(\Omega)$ be a sequence of plurisubhamronic functions such that $u_j$ converges to the constant function $0$ in $L^1_{\operatorname{loc}}(\Omega)$, as $j\rightarrow\infty$. Then for any compact set $K\subset\Omega$, and $\varepsilon >0$,
    \[
\operatorname{cap}^*\left(\left\{z\in K:u_j\leq -\varepsilon \right\},\Omega\right)\rightarrow 0,\quad \text{as } j\rightarrow\infty.
    \]
\end{lemma}
\begin{proof} 
    Consider a domain $\Omega'$ such that $K\subset\overline {\Omega'}\subset\Omega$. 
    By \cite[Proposition 4.19]{GZ17}, it follows that there exists a constant (depending only on $K$ and $\Omega'$) $A>0$ such that
      \[
\operatorname{cap}^*\ltt\{z\in K: u_j(z)<-\varepsilon \},\Omega\rtt\leq \frac{A}{\varepsilon}\|u_j\|_{L^1(\Omega')}, \quad \text{for all }j\in\N.
\]
Finally, since $u_j\rightarrow 0$ in $L^1_{\operatorname{loc}}(\Omega)$, as $j\rightarrow\infty$, it follows that $\|u_j\|_{L^1(\Omega')}\rightarrow0$, as $j\rightarrow\infty$. Hence, $\operatorname{cap}^*\ltt\{z\in K: u_j(z)<-\varepsilon \},\Omega\rtt \rightarrow 0$, as $j\rightarrow\infty$, which completes the proof.
\end{proof}
This lemma shows that if $u_j$ are non-positive for all $j\in\N$, and satisfy the hypothesis of the lemma, then $u_j$ converge in capacity to the constant function $0$, as $j\rightarrow\infty$. 

\subsection{Probability theoretic objects}\label{subsec:prob-th-objects}
We recall some basics of random walk and Brownian motion which we require for the asymptotic analysis of the Takagi vectors. We mostly follow the texts \cite{Billingsley, Bogachev, Durret} for these concepts. 
\begin{definition}[Random walk]
Let $p:\Z^d\to[0,1]$ be a probability mass function i.e., $\sum_{\gamma\in\Z^d}p(\gamma)=1$. Let $\xi_1,\xi_2,\ldots$ be identical independently distributed (i.i.d.) $\Z^d$-valued random vectors with law $p$. 
A {\em random walk} $(X_j)_{j\in \N_0}$ started at $x\in\Z^d$ is a stochastic process such that
$$
 X_0=x,\quad X_L=x+\sum_{j=1}^L\xi_j \quad \text{for } L\ge1.
$$
We denote its law and expectation by $\mathbb P_x$ and $\mathbb E_x$. The vectors $\xi_j = X_j - X_{j-1}$ are called as the {\em increment vectors}.
\end{definition}
The probability mass function is said to be {\em symmetric} if $p(\gamma)=p(-\gamma)$ for every $\gamma \in \Z^d$. 
 When $p$ is symmetric, the random vector $\xi_j$ has expectation $\mathbb{E} \xi_j = 0$ and its covariance matrix is given by,
$$
\Sigma = \mathbb{E}(\xi_j \xi_j^\mathsf T) = \sum_{\gamma \in \Z^d} p(\gamma) \gamma \gamma^\mathsf T.
$$


\noindent \textbf{Killed random walk:} 
Let $V\subset\Z^d$ be finite. The walk {\em killed on exiting} $V$ has transition matrix
$$
 P_V(x,y)=p(y-x)\mathbf 1_V(x)\mathbf 1_V(y),\quad x,y\in V,
$$
where $\mathbf 1_V$ denotes the indicator function of $V$. Entries of $P_V$ are non-negative and its row sums are at most one: such a matrix is called {\em substochastic}. Its powers have the exact
probabilistic interpretation
\begin{equation*} 
 P_V^L(x,y)=\mathbb P_x \left(\{X_L=y,\ X_1,\ldots,X_L\in V\} \right) \quad \text{for } \ L\ge 1.
\end{equation*}
In Section~\ref{Random-walk}, we shall deal with such a killed random walk associated to a substochastic matrix.

\noindent \textbf{Random functions:} Let $C([0, 1]; \R^d)$ be the Banach space of $\R^d$-valued continuous functions in $[0, 1]$ endowed with the sup-norm given by 
$$
\|F\|_{\infty, \R^d} = \sup_{t\in [0, 1]} |F(t)|_\infty, \quad F\in C([0, 1]; \R^d),
$$
where $|\cdot|_\infty$ denotes the $\sup$-norm on $\R^d$. For the purpose of this article, we consider {\em random functions} taking values in the metric space $C([0, 1]; \R^d)$. For such a random function $Y$ on a probability space (with probability measure $\mathbb P$), there is an induced probability measure on the Borel-sigma algebra of $C([0, 1]; \R^d)$. This induced measure is called as the probability law of $Y$ and is denoted by $\mathcal{L}(Y)$. For an open subset $G$ of $C([0, 1]; \R^d)$
$$
\mathcal{L}(Y)(G) = \mathbb{P}(\{Y\in G\}).
$$
\begin{definition}[Convergence in distribution]
We say that a sequence $\{Y_n\}_n$ of random functions {\em converges in distribution} to the random function $Y$, denoted by $Y_n \Rightarrow Y$, if 
$$
\mathcal{L}(Y_n) \xrightarrow{weakly} \mathcal{L}(Y), \quad \text{equivalently }\ \mathbb{E}(\psi(Y_n)) \rightarrow \mathbb{E}(\psi(Y)),  
$$
for every bounded continuous function $\psi$ on the metric space $C([0, 1]; \R^d)$.
\end{definition}
We need the following equivalent criterion for the distributional convergence of a sequence of random functions. It is a part of the standard Portmanteau theorem; cf. \cite[Chapter~1, Theorem~2.1]{Billingsley}.
\begin{theorem}[Portmanteau Theorem] \label{thm:Portmanteau}
    Let $Y_n$ and $Y$ be random functions. Then 
    $Y_n \Rightarrow Y$ if and only if for every open set $G \subseteq C([0, 1]; \R^d)$,
    $$
    \liminf_n \mathcal{L}(Y_n)(G) \ge \mathcal{L}(Y)(G).
    $$
\end{theorem}


\begin{definition}[Brownian motion]
Let $\Sigma$ be a positive definite $d\times d$ matrix. An $\R^d$-valued {\em Brownian motion} with covariance matrix $\Sigma$ is a stochastic process $W=(W_t)_{0\le t\le 1}$ such that
\begin{itemize}
    \item[(i)] $W_0=0$ almost surely; 
    \item[(ii)] its sample paths $t\mapsto W_t(\omega)$ are continuous for almost every sample $\omega$;
    \item[(iii)] increments over disjoint intervals are independent i.e., for $0\le t_0 < t_1 <\dots <t_n$,
    $$
    W_{t_0}, W_{t_1}-W_{t_0}, \dots, W_{t_n}-W_{t_{n-1}} \text{ are independent random vectors};
    $$
    \item[(iv)] for every $0\le s < t$,
    $$
    W_t - W_s \sim \mathcal N_d \left(0, (t-s)\Sigma\right),
    $$
\end{itemize}
where $\mathcal N_d \left(0, (t-s)\Sigma\right)$ denotes the normal distribution in $d$-variable with mean vector $0$ and covariance matrix $(t-s)\Sigma$. 
\end{definition}

When $\Sigma =I_d$, we get the standard Brownian motion $B=(B_t)_{t\ge 0}$. 
It can be checked that $W_t=\Sigma^{1/2}B_t$.
The positive definiteness of $\Sigma$ guarantees that the process can diffuse in every direction at macroscopic scale.

 We view a continuous stochastic process $\{W_t\}_t$ on $[0, 1]$ as a single random function on some probability space $\Omega$ (say), taking values in $C([0,1];\R^d)$:
$$
W: \Omega \rightarrow C([0,1];\R^d) \quad : \quad \omega \mapsto (t \mapsto W_t(\omega))
$$

\noindent \textbf{Polygonal rescaling of random walk:} Let us consider the random walk $(X_j)_j$ as described at the beginning of this subsection with increment vectors $(\xi_j)_j$ such that $\mathbb{E}\xi_j =0$ and the covariance matrix $\Sigma$ is positive definite. For each positive integer $L$, we construct a continuous path
$W^{(L)}:[0,1]\to\R^d$ given by
\begin{equation}\label{eq:brownian-rescaling}
 W^{(L)}\left(\frac{j}{L^2}\right) \bydef \frac{X_j-X_0}{L}
  =\frac{\xi_1+\cdots+\xi_j}{L},
  \quad \text{for }  0\le j\le L^2,
\end{equation}
with linear interpolation between the consecutive grid points: $j/L^2$ and $(j+1)/L^2$. More precisely, for $j=\lfloor L^2t \rfloor < L^2$ and $\theta = L^2t -j$,
$$
W^{(L)}(t) \bydef \frac1L \left( X_j -X_0 +  \theta \xi_{j+1} \right). 
$$
Thus, $W^{(L)}$ is the walk seen relative to its starting point, with space divided by $L$ and time divided by $L^2$.
The law of $W^{(L)}$ does not depend on the starting point $x$. 
We now present how the polygonal rescaling of a random walk gives rise to a Brownian motion; see e.g., \cite[Chapter~2]{Billingsley}, \cite[Chapter~2]{Bogachev}.
\begin{theorem}[Donsker invariance principle] \label{thm:Donsker}
\label{thm:donsker-prelim}
Let $(X_j)_j$ be a random walk on $\Z^d$ whose increments have mean zero and positive definite covariance matrix $\Sigma$, and let $W^{(L)}$ be its polygonal rescaling \eqref{eq:brownian-rescaling}.
Then the sequence of continuous random processes $ \{W^{(L)}\}_L$ converges in distribution to $W$, where $W$ is a Brownian motion with covariance $\Sigma$.
\end{theorem}

We also need another classical result from the theory of Brownian motion or more precisely, from the Cameron-Martin theory in Wiener integral. The following proposition regarding positive probability measure of a small ball around a piecewise linear path starting at origin, can easily be deduced from Theorem~2 of \cite{Cameron-Martin}. 
\begin{proposition}\label{prop:brownian-tube-intro}
Let $W$ be a Brownian motion with positive definite covariance matrix on $[0,1]$ and let
$h:[0,1]\to\R^d$ be piecewise linear with $h(0)=0$. Then for every
$\varepsilon>0$,
$$
 \mathbb P\left(\sup_{0\le t\le1} |W_t-h(t)|_\infty
             <\varepsilon \right)>0.
$$
\end{proposition}

\section{Takagi-Pfister eigenvalue problem and a Pade-type scheme} \label{sec:eigenvalue-problem}
In this section we propose a Pad\'e-type scheme to approximate a Schur function in $\D^d$ via solving a sequence of antilinear eigenvalue problems originating in the pioneering works of Takagi \cite{Takagi} and Pfister \cite{Pfister}. In its turn, this is a familiar Hankel form
approximation adapted to the multi-degree filtration in the space of trigonometric polynomials.

Let $f: \D^d \rightarrow \overline{\D}$ be a holomorphic function. For a fixed multi-index $n$ in $\mathbb{N}_{0}^d$, we define two operators $T_{n}$ and $C_{n}$ on the finite dimensional space $\mathbb{C}_{n}[z]$ of polynomials of multi-degree less than or equal to $n$, given by 
\begin{align}\label{eq:TnCn}
T_{n}(q) \bydef \cP_{n} (fq)  \ \text{ and } \ C_{n}(q)(z) = q^*(z) \bydef  z^{n} \overline{q\left(\frac{1}{\bar{z}}\right)}, 
\end{align}
for $q$ in $\mathbb{C}_{n}[z]$, where $\cP_n$ is the orthogonal projection from $H^2(\D^d)$ onto $\mathbb C_{n}[z]$.
 Note that, $T_{n}$ is linear but $C_{n}$ is antilinear.
Moreover, $C_{n}$ is involutive ($C_{n}^2 = I_{\mathbb{C}_{n}[z]} $) and isometric i.e., $$\langle p, q \rangle_{H^2(\D^d)} = \langle C_{n}(q), C_{n}(p)\rangle_{H^2(\D^d)}, \quad \text{for } p, q \in \mathbb{C}_{n}[z].$$ 
Then $T_{n}$ is $C_{n}$-symmetric because for $p, q \in \mathbb{C}_{n}[z]$,
\begin{align*}
\left \langle C_{n} T_{n}  C_{n}(p), q  \right \rangle_{H^2(\D^d)} =  \left \langle C_{n} (q), T_{n}  C_{n}(p)  \right \rangle_{H^2(\D^d)} =  \left \langle q^*, fp^*  \right \rangle_{H^2(\D^d)}  = \left \langle T_{n}^* p, q \right \rangle_{H^2(\D^d)}  
\end{align*}
implying $C_{n} T_{n}  C_{n} =  T_{n}^* $. See \cite{GP-TAMS07} for more details on $C$-symmetric operators.

\vspace{2mm}
\subsection{The antilinear eigenvalue problem} \label{subsec:Antilinear-Eig-problem}
For the truncated Toeplitz operator $T_{n}$, the {\em Takagi-Pfister antilinear eigenvalue problem} identifies non-negative eigenvalues $\sigma \in \mathbb{C}$ and non-zero polynomial eigenfunctions $q \in \mathbb{C}_{n}[z]$ such that 
\begin{align} \label{Eig-problem}
	T_{n }C_{n}(q) = \sigma q.
\end{align}
The antilinearity of $C_{n}$ allows to change the phase of the eigenvalue $\sigma$. Indeed, if $\sigma = |\sigma| e^{i\theta}$, then \eqref{Eig-problem} can be rewritten as 
$$
T_{n }C_{n}(e^{i\theta/2}q) = |\sigma| e^{i\theta/2} q.
$$
Thus, we can always take $\sigma \geq 0$ while finding the highest eigenvalue for the equation \eqref{Eig-problem}.
It is also important to observe the symmetry relations,
$$ T_{n} C_{n}(q) = \sigma q, \ \ T^\ast_{n} q = \sigma C_{n}(q),$$
which yield a Schmidt pair $(q, C_{n}(q))$ for the operator $T_{n}$.
The operator norm of $T_{n}$ coincides with the highest eigenvalue:
$$
\| T_{n} \| = \sigma_{n} \bydef \sup \{ \sigma \geq 0: T_{n}  C_{n} q = \sigma q , \ \text{ for } q \in \mathbb{C}_{n}[z] \setminus \{0\} \}.
$$
For a proof see \cite[Corollary 4]{GP-TAMS07}.
Clearly, $ \sigma_{n} \leq \| f \|_\infty$. Denoting $\min {n} = \min \{ n_1, n_2, \ldots, n_d\}$ one finds
$$ \lim_{\min  {n} \rightarrow \infty}  \sigma_{n} = \lim_{\min  {n} \rightarrow \infty} \| T_ {n} \| = \| f \|_\infty.
$$
The matrix representation of the function theoretic equation \eqref{Eig-problem} will be quite useful for our further analysis. We record it as a lemma.
\begin{lemma}\label{lem:B-from-antilinear}
Let $f$ be a Schur function on $\D^d$ with power series $f(z) = \sum_{\alpha \in \N_0^d} c_{\alpha} z^{\alpha}$. 
Put $c_{\alpha}=0$ when $\alpha \notin\N_0^d$. If $q\in \mathbb{C}_{n}[z]$ and
$$
     C_{n} q(z) = q^*(z)=\sum_{\gamma \le n}b_{\gamma} z^{\gamma},
$$
then the eigenvalue problem \eqref{Eig-problem} is equivalent to the matrix equation:
\begin{equation}\label{eq:takagi-denominator}
       B^{(n)}b=\sigma \overline b,
       \text{ with }
       B^{(n)}=(c_{n-\alpha-\beta})_{\alpha,\beta \le n} \text{ and } b=(b_{\beta})_{\beta \le n}.
\end{equation}
The eigenpolynomial in \eqref{Eig-problem} is reconstructed by
\begin{equation}\label{eq:numerator-denominator-coordinates}
       q^*(z)=\sum_{\gamma\le n}b_{\gamma} z^{\gamma},
       \quad \text{and } \ \
       q(z)=\sum_{\gamma\le n}\overline{b}_{\gamma} z^{n-\gamma}.
\end{equation}
\end{lemma}

\begin{proof}
In the monomial basis of $\mathbb{C}_{n}[z]$ the matrix representation of $T_n$ is given by,
$$(T_{n})_{\alpha, \beta}=\langle f z^{\beta}, z^{\alpha}\rangle =c_{\alpha-\beta}.$$
Comparing the coefficients
of $z^{n-\alpha}$ in \eqref{Eig-problem}, we get
\begin{align*}
    \langle T_{n} q^*, z^{n - \alpha} \rangle_{H^2(\D^d)} = \langle C_{n} q^*,  z^{n - \alpha} \rangle_{H^2(\D^d)} \, \text{ and hence, }
     \sum_{\beta \le n} c_{n-\alpha-\beta} b_{\beta} =\sigma \overline{b_{\alpha}}.
\end{align*}
Thus, for the coefficient vector $b=(b_{\boldsymbol{\beta}})_{\boldsymbol{\beta} \leq n}$, the coefficient equations yields \eqref{eq:takagi-denominator}. Finally, $q=C_{n}q^*$ gives the reconstruction formulas in \eqref{eq:numerator-denominator-coordinates}.
\end{proof}

We refer to the associated Hankel matrix $B^{(n)}$ as the {\em Takagi matrix}. For our rational approximation purpose, we are interested in the largest eigenvalue $\sigma_{n}$ and the associated eigenpolynomials $q_{n}$ of the problem \eqref{Eig-problem} or its matrix version \eqref{eq:takagi-denominator}. For such an eigenpolynomial $q_n$, we call the polynomial $C_{n}(q_{n})= q_{n}^*$ an {\em extremal denominator}. 
We now illustrate a method to obtain $q_{n}$ via Takagi factorization \cite[Theorem~II]{Takagi} applied to $B^{(n)}$. See also \cite[Corollary~4.4.4]{Horn-Johnson}.

\smallskip
\noindent \textbf{Solving the eigenvalue problem via Takagi factorization:} For each $n \in \N_0^d$,  we apply Takagi factorization to the complex symmetric matrix $B^{(n)}$ for obtaining the largest positive eigenvalue and associated eigenpolynomial of \eqref{Eig-problem}. Then we have 
$$
B^{(n)} = U D U^{\mathsf{T}},
$$
for some unitary matrix $U$ and diagonal matrix $D$ both of size $\prod_{j=1}^d (n_j +1)$ and the entries of $D$ are singular values of $B^{(n)}$ arranged in descending order.

If $J_{n}$ is the
coordinate-reversal linear transformation on $\mathbb{C}_{n}[z]$, defined on the monomial basis as $J_{n} z^{\alpha}=z^{n-\alpha}$, then $J_{n}$ is a unitary involution. Moreover, simple calculations show that
\begin{equation*} 
       B^{(n)}=J_{n}T_{n},
       \quad
(B^{(n)})^*B^{(n)}=T_{n}^*T_{n},
       \quad \text{and }\ \ \|B^{(n)}\|=\|T_{n}\| = \sigma_{n}.
\end{equation*}
Thus, $\sigma_{n}$ is the largest singular value of $B^{(n)}$. Suppose $v_{n}$ is a top Takagi-vector that is a column vector, $j$-th column (say), of $U$ associated to the top singular value $\sigma_{n}$. Let $b_{n} = \bar{v}_{n}$. Since $v_{n}$ is a unit vector, so is $b_{n}$. Let $e_j$ be the $j$-th standard basis vector of $\mathbb{C}^{\prod_{s=1}^d (n_s +1)}$. Then $Ue_j = v_{n}$.
Then
\begin{align*}
    B^{(n)} b_{n} = U D U^{\mathsf{T}} \bar{U} \bar{e}_j  =   UD e_j = \sigma_{n} \bar{b}_{n}. 
\end{align*}
Thus, from the columns of $U$ associated to the top singular value $\sigma_{n}$ of $B^{(n)}$ we have produced unit vectors $b_{n}$ which solves the antilinear problem \eqref{eq:takagi-denominator} and hence, \eqref{Eig-problem}.

\begin{remark}\label{rem:pf-selection}
If the coefficients $c_{\alpha}$ in the power series of $f$ are positive, then $B^{(n)}$ is a real symmetric matrix with non-negative entries. If $B^{(n)}$ is irreducible, then by the Perron-Frobenius theorem, $\rho(B^{(n)})=\|B^{(n)}\|=\sigma_{n}$ is a simple eigenvalue with unique normalized entrywise strictly positive eigenvector. But in this case $-\sigma_{n}$ is also a possible eigenvalue. Additionally, if $B^{(n)2}$ is irreducible, then $B^{(n)2}$ being positive semidefinite it will have $\sigma_{n}^2$ as a simple eigenvalue. This implies that $-\sigma_{n}$ cannot be an eigenvalue of $B^{(n)}$. Hence, $\sigma_{n}$ will be a simple eigenvalue and it is of largest absolute value. This fact will be crucial in our investigation of polynomials with positive coefficients. For more details on Perron-Frobenius theory we refer to \cite{Horn-Johnson}.
\end{remark}

\subsection{The approximation scheme}\label{sub:scheme} 
For the holomorphic function $f: \D^d \rightarrow \overline{\D}$, our Pad\'e-type approximation scheme runs as follows.
 
 Consider a sequence of multi-indices $n$ such that $\min n$ tends to infinity.
Let $\sigma_{n}$ be the highest eigenvalue of Takagi-Pfister problem \eqref{Eig-problem} with an associated eigenvector $q_{n}$ such that $\| q_{n} \|_2 =1.$ Denote for simplicity $q^\ast_{n} = C_{n}
q_{n}.$ Then the equation \eqref{Eig-problem} implies that
\begin{align}\label{eq:iden TP}
f q^\ast_{n} = \sigma_{n} q_{n} + r_{n},
\end{align}
where the remainder $r_{n} \in H^2(\D^d) \ominus \mathbb{C}_{n}[z]$.
This identity can be interpreted as a formal series matching 
$$ f =  \sigma_{n} \frac{q_{n}}{ q^\ast_{n}} + \frac{ r_{n}}{ q^\ast_{n}}$$
between $f$ and the rational function  $\sigma_{n} \frac{q_{n}}{ q^\ast_{n}}$.
Indeed, if $q^\ast_{n}(0) \neq 0$, then the germs of power series at $z=0$ of $f$ and $\sigma_{n} \frac{q_{n}}{ q^\ast_{n}}$ coincide up to the multi-index $n$.
The rational functions $\sigma_{n} \frac{q_{n}}{ q^\ast_{n}}$ are our proposed approximants which have modulus $\sigma_{n}$ almost everywhere on $\T^d$. 

The following result establishes locally uniform convergence of the rational approximants under a zero-free hypothesis on the extremal denominators $q_{n}^*$.
\begin{theorem}\label{thm:zero-free}
Let $f: \D^d \rightarrow \overline{\D}$ be a holomorphic function. Suppose that along a sequence $n$ such that $\min n$ tends to infinity, there exists a sequence eigenpolynomials $q_{n}$ of the problem \eqref{Eig-problem} associated to the largest eigenvalue $\sigma_{n}$ such that $q^*_{n}$ is nonvanishing in $\D^d$. Then the rational Schur functions 
$$ \sigma_n\frac{q_{n}}{ q^*_{n}} \rightarrow f, \ \text{ as } \ \min n \to \infty,$$ 
uniformly on compact subsets of $\D^d$. Moreover, the Taylor coefficients of
$f$ and $\sigma_{n} \frac{q_{n}}{ q^*_{n}}$ are the same up to the multi-index $n$.
\end{theorem}
\begin{proof}
It is immediate that $|q_{n}|=|q_{n}^*|$ on $\T^d$. Since $q_n^*$ has no zeros in $\D^d$,
$R_n= q_{n}/q_{n}^*$ is rational inner and $\|R_n\|_\infty =1$. Thus, $$\|\sigma_{n}R_{n}\|_\infty = \sigma_{n} \leq 1.$$ 
From the discussion preceding the statement of this theorem, we have 
\[
 f- \sigma_{n}R_{n}=\frac{r_{n}}{q_{n^*}}.
\]
and $1/q_{n}^*$ being holomorphic on $\D^d$, the Taylor coefficients of $f$ and $\sigma_{n}R_{n}$ are the same up to the multi-index $n$.
The sequence $\sigma_{n}R_{n}$ is uniformly bounded by $1$ and every locally
uniformly convergent subsequence therefore has has a limit function whose all Taylor coefficients equal
to those of $f$, hence, has limit $f$ as $\min n \to \infty$. Therefore, by Montel's theorem
$\sigma_{n} R_{n} \to f$ uniformly on compact subsets $\D^d$. 
\end{proof}


\subsection{Pullbacks from one variable}
 We now show that the scheme converges when the Schur function on $\mathbb{D}^d$ is a finite product of pullbacks of one-variable Schur functions, by reducing to the one-variable Takagi scheme. We first treat the pullback of a single Schur function, and then pass to finite products.
\begin{lemma}\label{le:pullback one}
   Let $J\subset \{1,2,\cdots,d\}$ be non-empty and $\gamma\in \N_0^J$; we regard $\gamma$ as an element of $\N_0^d$ by setting $\gamma_i=0$ for $i\notin J$. Suppose $\varphi\not\equiv 0$ is a Schur function on $\D$. Consider the Schur function $g:\D^d\rightarrow\overline{\D}$, defined as
    \[
    g(z_1,z_2,\cdots z_d)=\varphi(z^\gamma_J),
    \]
    where $z_J^\gamma=\prod_{i\in J}z_i^{\gamma_{i}}$. For $n=n(k)=
    k\gamma$, where $k\in \N_0$, let $q_n$ be any eigenpolynomial of the problem \eqref{Eig-problem} for the Schur function $g$ associated with the largest eigenvalue $\sigma_n$. Then,
    \begin{itemize}
        \item[(i)]
    Let $\tilde q_k$ be a normalized eigenpolynomial of the problem \eqref{Eig-problem} for the one-variable Schur function $\varphi$ associated with the largest eigenvalue $\tilde \sigma_k$. Then
   $\sigma_n=\tilde{\sigma}_k,$
for all $k\in\N_0$. Also, the function $\mathfrak q_n(z) \bydef \tilde q_k(z^\gamma_J)$, for $z=(z_1,z_2,\cdots,z_d)\in\D^d$ is an eigenpolynomial of the problem \eqref{Eig-problem} for $g$.
    \item[(ii)]Furthermore, for $n=n(k)=k\gamma$, as $k \rightarrow \infty$, the sequence of rational Schur functions, 
    \[
    \sigma_n\frac{\mathfrak q_n}{\mathfrak q_n^*}\rightarrow g,
    \]
    uniformly on compact subsets of $\D^d$.
    \end{itemize}
\end{lemma}
\begin{proof}
  By the one-variable Takagi scheme as mentioned in the introduction, for each $k\in\N_0$, 
   if $q_k$ is a normalized eigenpolynomial associated to the largest eigenvalue $\tilde\sigma_k$ of the problem \eqref{Eig-problem}, the sequence of rational Schur functions
    \begin{align}\label{eq:conv 1D}
   \tilde\sigma_k \frac{\tilde q_k}{\tilde q_k^*}\rightarrow \varphi,\quad \text{as } k\rightarrow\infty,
   \end{align}
   uniformly on compact sets of $\D$.
    Furthermore, by \eqref{eq:iden TP},
   \begin{align}\label{eq:1D rem}
   \varphi(w)\tilde q_k^*(w)=\tilde\sigma_k\tilde q_k(w)+\tilde r_k(w),\quad\text{for } w\in\D,
   \end{align}
    $\tilde r_k(w)\in \operatorname{span}\{w^\ell:\ell>k\}$, for $w\in\D$. 
By definition, for every $n=n(k)=k\gamma$, $\mathfrak q_n^*(z)=\tilde q^*_k(z_J^\gamma),\, \text{for all }z\in\D^d$. By \eqref{eq:1D rem}, we get that for $z\in\D^d$,
\begin{align}\label{eq:rem in D^d}
g(z)\mathfrak q_n^*(z)=\tilde\sigma_k\mathfrak q_n(z)+\tilde r_k(z^\gamma_J).
\end{align}
Applying $\cP_n$ to both the sides, we yield
\begin{align}\label{eq:soln pullback}
T_n(\mathfrak q_n^*)=\tilde\sigma_k\mathfrak q_n.
\end{align}
Thus, $\tilde\sigma_k$ is an eigenvalue of the Takagi-Pfister antilinear problem for $g$, and hence $\tilde\sigma_k\leq\sigma_n=\|T_n\|$. Again, by \eqref{eq:rem in D^d}, and since $\tilde q^*_k(w)\neq 0$, for all $w\in\D$, from \eqref{eq:rem in D^d}, it follows that
\[
g(z)=\tilde\sigma_k\frac{\mathfrak q_n(z)}{\mathfrak q_n^*(z)}+\frac{\tilde r_k(z^\gamma_J)}{\mathfrak q_n^*(z)}, \quad \text{for } z\in \D^d.
\]
As for any $h\in \C_n[z]$, $\cP_n\ltt\frac{\tilde r_k(z^\gamma_J) h(z)}{\mathfrak q_n^*(z)}\rtt=0$,
\begin{align}\label{eq:Tn action}
T_n(h)=\cP_n(gh)= \tilde\sigma_k \cP_n\ltt \frac{\mathfrak q_n }{\mathfrak q_n^*}h\rtt. 
\end{align}
Furthermore, as
$\|\frac{\tilde q_k}{\tilde q_k^*}\|_{\infty}=1$, it follows that
\[
\sigma_n=\|T_n\|\leq \tilde\sigma_k\left\|\frac{\mathfrak q_n }{\mathfrak q_n^*}\right\|_\infty\leq \tilde \sigma_k.
\]
Thus, $\sigma_n=\tilde\sigma_k$. Consequently, by \eqref{eq:soln pullback}, (i) follows.
Finally, by \eqref{eq:conv 1D}, we get that
\[
\sigma_n\frac{\mathfrak q_n(z) }{\mathfrak q_n^*(z)}=\tilde\sigma_k\frac{\tilde q_k(z_J^\gamma) }{ \tilde q_k^*(z_J^\gamma)}\rightarrow \varphi(z_J^\gamma)=g(z),
\]
uniformly on compact sets of $\D^d$, which completes the proof of (ii), and hence the proof of the lemma.
\end{proof}
\begin{theorem}\label{th:pullback 1D}
    Let $J_1,J_2,\cdots,J_m$ be pairwise disjoint subsets of $\{1,2,\cdots,d\}$, such that $\sqcup_{j=1}^m J_j=\{1,2,\cdots,d\}$. Furthermore, let $\varphi_1,\varphi_2,\cdots,\varphi_m$ be Schur functions on $\D$. Consider the Schur function $f:\D^d\rightarrow \overline {\D}$, defined as 
    \[
    f(z_1,z_2,\cdots,z_d)=\prod_{j=1}^ m \varphi_j(z^{\gamma_j}_{J_j}),
    \]
    where $\gamma_j\in \N^{J_j}$, and $z_{J_{j}}^{\gamma_j}=\prod_{i\in J_j}z_i^{\gamma_{i,j}}$. Also, for $n=n(k)=k(\gamma_1,\gamma_2,\cdots,\gamma_m)$, where $k\in\N_0$, let  $q_n$ be any normalized eigenpolynomial of the problem in \eqref{Eig-problem} associated with the largest eigenvalue $\sigma_n$. Then,
    \begin{itemize}
        \item[(i)] For every $j\in\{1,2,\cdots,m\}$, let $\tilde q^{(j)}_k$ be any normalized eigenpolynomial of the problem \eqref{Eig-problem} for the one-variable function $\varphi_j$ associated with the largest eigenvalue $\tilde\sigma^j_k$. Then, for each $n=n(k)=k(\gamma_1,\gamma_2,\cdots,\gamma_m)$,
        \begin{align*}
            \sigma_n=\prod_{j=1}^m \tilde\sigma^{(j)}_k \quad \text{and }\quad \frac{q_n(z)}{q_n^*(z)}=\frac{\prod_{j=1}^m \tilde q^{(j)}_{k}(z_{J_j}^{\gamma_j})}{\prod_{j=1}^m \tilde q^{(j)^*}_{k}(z_{J_j}^{\gamma_j})}, \,\,\text{for all } z\in\D^d.
        \end{align*}
        \item [(ii)] Furthermore, for $n=n(k)=k(\gamma_1,\gamma_2,\cdots,\gamma_m)$, as $ k \rightarrow \infty$, the sequence of rational Schur functions   
        \[
    \sigma_n\frac{q_n}{q_n^*}\rightarrow f,
    \]
    uniformly on the compact subsets of $\D^d$.
    \end{itemize}
    \end{theorem}

\begin{proof}
Suppose for $j\in\{1,2,,\cdots,m\}$, the power series expansion of $\varphi_j$ is given by $\varphi_j(w)=
\sum\limits_{k=0}^\infty \widehat \varphi_j(k) w^k$, for $w\in\D$. Also, for each $j\in\{1,2,,\cdots,m\}$, let us consider $g_j:\D^d\rightarrow \overline \D$, defined by
\[
g_j(z)= \varphi_j(z_{J_j}^
{\gamma_j}),\quad\text{for } z\in\D^d 
\]
In terms of the power series,
$g_j(z)=\sum\limits_{\nu\in\mathbb N^{J_j}}\widehat g_j(\nu)\,z_{J_j}^{\nu}$, where
\[
  \widehat g_j(\nu)=
  \begin{cases}
    \widehat\varphi_j(k), & \nu=k\gamma_j,\ \text{for some }k\in\mathbb N_0,\\
    0, & \text{otherwise.}
  \end{cases}
\]
 Since the sets $J_i$ are pairwise disjoint and
$ f(z)=\prod_{j=1}^ m g_j(z)$, by computation the power series for $f$ is given as follows 
\[
  f(z)=\prod_{j=1}^m\ \sum_{\nu_j\in\mathbb N^{J_j}}\widehat g_j(\nu_j)\,z_{J_j}^{\nu_j}
  =\sum_{\mu\in\mathbb N^d}\widehat f(\mu)\,z^\mu,
  \]
  where writing $\mu=(\mu_{1},
  \mu_2\cdots,\mu_m)$ with $\mu_j\in \N_0^{J_j}$,
  \begin{align}\label{eq:prod coeff}
  \widehat f(\mu)=\prod_{j=1}^m\widehat g_j\bigl(\mu_{j}\bigr).
   \end{align}
For each $j\in\{1,2,\cdots,m\}$, and for $n_j=n_j(k)=k\gamma_j$,
let $T^j_{n_j}$, and $C_{n_j}$ be the operators on $\C_{n_j}[z]$ defined as in \eqref{eq:TnCn} by taking $f=g_j$, and $n(k)=k\gamma_j$. Due to \eqref{eq:prod coeff}, in terms of the monomial basis of $\C_n[z]$, the matrix of $T_n$ is given by $(T_n)_{\alpha\beta}=\hat f(\alpha-\beta)=\prod_{j=1}^m\widehat g_j\bigl(\alpha_{j}-\beta_j\bigr)=\prod_{j=1}^m(T^j_{n_j})_{\alpha_j\beta_j}$.
Hence,
\begin{align}\label{eq:decomp of Tn}
    T_n=T^{n_1}_1\otimes T^{n_2}_2\cdots\otimes T^{n_m}_m.
\end{align}
Furthermore, $C_n$ acts on $\C_n[z]$ blockwise, i.e., for $h_j\in\C_{n_j}[z]$,
\begin{align}\label{eq:decomp of C_n}
C_n\ltt\prod_{j=1}^m h_j\rtt=\prod_{j=1}^mC_{n_j}h_j.
\end{align}
Let $\tilde q^j_{k}$ be the normalized eigenpolynomial associated to $\tilde\sigma_k$, as given in the hypothesis. By Lemma~\ref{le:pullback one}(i) and \eqref{eq:decomp of Tn}, we have 
\begin{align}\label{eq:ev prod}
    \sigma_n=\|T_n\|=\prod_{j=1}^m\|T_{n_j}^j\|=\prod_{j=1}^m \tilde\sigma^{(j)}_k.
\end{align}
Let us write $\mathfrak q_n(z)=\prod_{j=1}^m \tilde q^{(j)}_{k}(z_{J_j}^{\gamma_j})$. Consequently, combining  \eqref{eq:decomp of Tn}, \eqref{eq:decomp of C_n}, and \eqref{eq:ev prod}, we obtain that
\[
T_nC_n(\mathfrak q_n)=\ltt\prod_{j=1}^m \tilde\sigma^{(j)}_k\rtt \mathfrak q_n=\sigma_n \mathfrak q_n.
\]
Thus, the polynomial $\mathfrak q_n$ is an eigenpolynomial of the problem in \eqref{Eig-problem} for $f$, associated with the largest eigenvalue $\sigma_n$. Since, for every $j\in\{1,2,\cdots,m\}$, and $k\in\N_0$,  the one-variable polynomial $q_k^{(j)^*}(w)\neq 0$ for all $w\in\D$, the polynomial $\mathfrak q_n^*(z)=C_n\mathfrak q_n(z)\neq 0$ for all $z\in\D^d$. Also, by Lemma~\ref{le:pullback one}(ii), it follows that as $k \rightarrow\infty$ with $n=n(k)=k(\gamma_1,\gamma_2,\cdots,\gamma_m)$,
\begin{align}\label{eq:conv pullback ev}
\sigma_n\frac{\mathfrak q_n}{\mathfrak q_n^*}\rightarrow f,
\end{align}
uniformly on compact sets of $\D^d$. Hence the proof of (ii) will be completed if we show that $\frac{q_n(z)}{q_n^*(z)}=\frac{\mathfrak q_n(z)}{\mathfrak q_n^*(z)}$, for all $z\in\D^d$. Since each $q^{(j)^*}_{k}(w)\neq 0$, for all $w\in\D$, the polynomial $\mathfrak q_n^*(z)\neq 0$, for all $z\in\D^d$. Thus, performing a similar computation to obtain \eqref{eq:Tn action}, we get that for every $h\in\C_n[z]$,
 \begin{align}\label{eq:Tn action prod}
 T_n(h)=\ltt\prod_{j=1}^m \tilde\sigma^{(j)}_k\rtt \cP_n\ltt\frac{\mathfrak q_n}{\mathfrak q_n^*}h\rtt.
 \end{align}
 Taking $h=q_n^*$ in \eqref{eq:Tn action prod} yields
\[
\sigma_n q_n=T_n(q_n^*)=\ltt\prod_{j=1}^m \tilde\sigma^{(j)}_k\rtt \cP_n\ltt \frac{\mathfrak q_n }{\mathfrak q_n^*}q_n^*\rtt.
\]
Since $\sigma_n=\prod_{j=1}^m \tilde\sigma^{(j)}_k $, we get that
\begin{align}\label{eq:P_n iden}
\cP_n\ltt \frac{\mathfrak q_n }{\mathfrak q_n^*}q_n^*\rtt=q_n.    
\end{align}
Since $\|q_n\|_{2}=1$, and due to the orthogonality of the monomials with respect to the $H^2(\D^d)$-norm, we obtain
\begin{align}\label{eq:parseval}
\left\|\frac{\mathfrak q_n }{\mathfrak q_n^*}q_n^*\right\|^2_{2}&=\left\|\cP_n\ltt \frac{\mathfrak q_n }{\mathfrak q_n^*}q_n^*\rtt\right\|^2_{2}+\left\|(I-\cP_n)\ltt \frac{\mathfrak q_n }{\mathfrak q_n^*}q_n^*\rtt\right\|^2_{2}\nonumber\\
& =1+\left\|(I-\cP_n)\ltt \frac{\mathfrak q_n }{\mathfrak q_n^*}q_n^*\rtt\right\|^2_{2}.
\end{align}
However, as $\|q_n\|_{2}=\|q_n^*\|_{2}=1$, and $ \left\|\frac{\mathfrak q_n }{\mathfrak q_n^*}\right\|_\infty\leq 1$, by Cauchy-Schwartz, we have that
\[
\left\|\frac{\mathfrak q_n }{\mathfrak q_n^*}q_n^*\right\|^2_{2}\leq 1. 
\]
Thus, by \eqref{eq:parseval}, it follows that $(I-\cP_n)\ltt \frac{\mathfrak q_n }{\mathfrak q_n^*}q_n^*\rtt=0$. Consequently, by \eqref{eq:P_n iden}, it follows that
\[
q_n=\cP_n\ltt \frac{\mathfrak q_n }{\mathfrak q_n^*}q_n^*\rtt=\frac{\mathfrak q_n }{\mathfrak q_n^*}q_n^*.
\]
Since $\mathfrak q_n^*(z)\neq 0$, for all $z\in\D^d$, by the above identity, it follows that the zero set of $q_n^*$ is a subset of the zero set of $q_n$. Hence, $\frac{q_n}{q_n^*}$ is a rational inner function in $\D^d$, and $\frac{q_n(z)}{q_n^*(z)}=\frac{\mathfrak q_n(z) }{\mathfrak q_n^*(z)}$, for all $z\in\D^d$, which completes the proof of (i), and hence by \eqref{eq:conv pullback ev}, (ii) follows, which completes the proof of the theorem.
\end{proof}

\subsection{Decay of the remainder}
The orthogonality of $q_{n}$ and the remainder $r_{n}$ in \eqref{eq:iden TP}, we obtain: 
\begin{align} \label{Eq: decay}
	\| r_{n}\|_2^2  \leq (\|f \|_\infty^2 -\sigma_{n}^2) \| q_{n} \|_2^2.
\end{align}
Again, regarded as a Fourier or power series, $r_{n}$ contains only terms involving monomials $z^{\alpha}$ with $\alpha \nleq n$, i.e., 
\begin{align*}
	r_{n} (z) = \sum_{\alpha \nleq n} a_{\alpha} z^{\alpha}.
\end{align*}
The following proposition provides the rate of decay of the remainder term associated with the largest eigenvalue. It will be useful for our general capacity convergence result in a later section. 
\begin{proposition}\label{le:error est}
    Let $f$ be a Schur function on $\D^d$. For $n\in\N^d_0$, let  $q_n$ be any normalized eigenpolynomial of the problem in \eqref{Eig-problem} for $f$ associated with the largest eigenvalue $\sigma_n$. Then, the remainder $r_n=fq_n^*-\sigma_nq_n$, satisfies the following estimate.
    \begin{align}\label{eq:decay est r_n}
            |r_n(z)|^2\leq d\frac{|z|_\infty^{2(\min n+1)}}{(1-|z|_\infty^2)^d},\quad \text{for } z\in\D^d.
 \end{align}
\end{proposition}
\begin{proof}

Since $\|q_n\|_2^2=1$ and $\|f\|_\infty\le 1$, we get from \eqref{Eq: decay} that
$\|r_n\|_2 \leq 1- \sigma_n\leq 1$. 
Writing $r_n(z)=\sum_{\alpha\nleq n}a_\alpha z^\alpha$, and applying the Cauchy-Schwartz inequality and Parseval's identity, for $z\in \D^d$, we get that 
\begin{align}\label{eq:r_n est}
\nonumber|r_n(z)|^2=\left|\sum\limits_{\alpha\nleq n}c_\alpha z^\alpha\right|^2 \leq \ltt\sum\limits_{\alpha\nleq n}|c_\alpha|^2\rtt\ltt \sum\limits_{\alpha\nleq n}\|z^\alpha\|^2_2\rtt
   &= \|r_n\|_2^2 \ltt \sum\limits_{\alpha\nleq n}|z^\alpha|^2\rtt\\
    &\leq \sum\limits_{j=1}^d\sum_{\alpha_j\geq n_j+1} |z^\alpha|^{2}.
\end{align}
Furthermore, for a fixed $j\in\{1,2,\cdots, d\}$,
\begin{align}\label{eq:prod closed form}
    \nonumber\sum_{\alpha_j\geq n_j+1} |z^\alpha|^{2}= \sum_{\alpha_j\geq n_j +1}\prod\limits_{i=1}^d |z_i|^{2\alpha_i}
&=\ltt\sum\limits_{m\geq n_j+1} |z_j|^{2m}\rtt\prod\limits_{i\neq j}\ltt\sum\limits_{m\geq 0}|z_i|^{2m}\rtt\\
    &=\frac{|z_j|^{2(n_j+1)}}{1-|z_j|^2}\prod\limits_{i\neq j}\frac{1}{1-|z_i|^2}.
\end{align}
Note that $|z_j|^{2(n_j +1)} \le |z_j|^{2(\min n +1)} \le |z|_\infty^{2(\min n +1)}$ as $0 \le |z_j| < 1$.
Thus, combining \eqref{eq:r_n est} and \eqref{eq:prod closed form}, we obtain that
\begin{align*}
    |r_n(z)|^2\leq d\frac{|z|_\infty^{2(\min n +1)}}{(1-|z|_\infty^2)^d}.
\end{align*}
    This completes the proof.
\end{proof}

\vspace{2mm}
\subsection{Detecting rational inner functions} \label{subsec:detection-RIF}
While running the approximation scheme for the holomorphic function $f : \D^d \rightarrow \overline{\D}$, suppose we find some $n \in \mathbb{N}_0^d$ such the largest positive eigenvalue $\sigma_{n}$ of the problem \eqref{Eig-problem} is $1$ with a normalized eigenpolynomial $q_{n} \in \mathbb{C}_{n}[z]$. Then $\|f\|_\infty =1$ and the equation \eqref{Eq: decay} shows that $r_{n} =0$. Thus
$f C_{n}q_{n} = q_{n} $ and so, $f = \frac{q_{n}}{C_{n}q_{n}}$ except possibly on the zero set of the polynomial $q_{n}$ in $\D^d$. But $f$ being bounded in $\D^d$, the rational function $ \frac{q_{n}}{C_{n}q_{n}}$ can have only removable singularity in $\D^d$. This means either $C_{n}q_{n}$ has no zero in $\D^d$ or $\operatorname{gcd}(q_{n}, C_{n}q_{n})$ have zeros in $\D^d$. In the second case, dividing the numerator and the denominator by $\operatorname{gcd}(q_{n}, C_{n}q_{n})$, the rational function $ \frac{q_{n}}{C_{n}q_{n}}$ reduces to $\frac{\varphi}{C_{m}\varphi}$ for some polynomial $\varphi$ of lower multi-degree $m$; cf. \cite[Lemma~4.3]{BK-JFA}. Thus 
$$f= \frac{\varphi}{C_{m}\varphi}$$ and $C_{m}\varphi$ has no zero in $\D$ and hence, $f$ is rational inner function on $\D^d$. We should also note that, in this case any eigenfunction $q_{n} $ corresponding to $\sigma_{n}=1$ of the eigenvalue problem \eqref{Eig-problem} produces the same rational function which is equal to $f$.

\begin{remark}
We warn the reader on a fundamental dichotomy between rational approximation by inner functions and polynomial approximation. Specifically,  the Takagi-Pfister approximation scheme does not finish in finitely many steps on a polynomial which is not a monomial. Indeed, Schwarz reflection implies that a polynomial depending on a single complex variable which has modulus equal to one on the unit circle is a monomial.
\end{remark}

\vspace{2mm}
\subsection{Hankel form optimization}\label{Hankel-optimization}
In our approximation scheme the largest positive eigenvalue $\sigma_{n}$ and the associated eigen-polynomials $q_{n}$ of the problem \eqref{Eig-problem} for a Schur function $f$ on $\D^d$ are the key protagonists. Apart from the Takagi factorization method mentioned earlier, they can also be computed via an optimization technique as illustrated below. For the multi-index $2n$, the largest eigenvalue $\sigma_{2n}$ is the optimal value of the maximization problem:
\begin{align} \label{Eq:optimum}
\text{Maximize}, \ \Re	\left \langle  T_{2 n }C_{2 n}(q) , q  \right \rangle = \Re \int_{\mathbb{T}^d} {f(\zeta)} \zeta^{2n}   \overline{q(\zeta)}^2 \ d\Theta_d(\zeta),
\end{align}
where $q \in \mathbb{C}_{2 n}[z]$ with $\| q\|_2 =1$. Note that the collection of all trigonometric polynomials of the form $\zeta^{n}   \overline{q(\zeta)}$ for $q \in \mathbb{C}_{2 n}[z]$, is the same as the collection $\operatorname{Trig}_{n}$ of trigonometric polynomials whose Fourier coefficients vanish outside the rectangle $\prod_{j=1}^{d} [-n_j, n_j] \cap \mathbb{Z}^d$. We denote the vector space of all trigonometric polynomials by $\operatorname{Trig}$.
The optimization problem \eqref{Eq:optimum} can be restated as 
\begin{align} \label{Eq:optimum-2}
	\text{Maximize}, \  \Re \int_{\mathbb{T}^d} {f(\zeta)}   \varphi(\zeta)^2 \ d\Theta_d(\zeta),
\end{align}
where $\varphi \in \operatorname{Trig}_{n}$ with $\| \varphi\|_2 =1$. 

This prompts us to define the bounded Hankel form on $\operatorname{Trig}$ associated to the symbol $f$:
$$
\mathcal{H}_f (\varphi, \psi) \bydef \langle f \varphi , \bar{\psi} \rangle \ \text{ for } \varphi, \psi \in \operatorname{Trig}.
$$
Thus, the optimization problem \eqref{Eq:optimum-2} is equivalent to finding the maximum of $\Re \mathcal{H}_f(\varphi, \varphi)$ with normalized $\varphi$ varying over $\operatorname{Trig}_{n}$. If the optimal value $\sigma_{2n}$ is attained at $\varphi_{2n}$ in $\operatorname{Trig}_{n}$, then the polynomial $q_{2n}$ in $\mathbb{C}_{2n}[z]$ given by $C_{2n}q_{2n} \bydef z^{n} \varphi_{2n}$ is an eigen-polynomial of the Takagi-Pfister problem \eqref{Eig-problem} for the multi-index $2n$.

Since $\sigma_{2n}$ converges to $\| f\|_{\infty}$ as $\min{n}$ goes to $\infty$, the above optimization procedure yields: 
\begin{align*}
    \int_{\mathbb{T}^d} f(\zeta) \varphi_{2n}^2 (\zeta)\ d\Theta_d(\zeta) \rightarrow \|f\|_{\infty}\ \ \text{as } \min{n} \to \infty.
\end{align*}
Again,
\begin{align*}
    \int_{\mathbb{T}^d} f(\zeta) \varphi_{2n}^2 (\zeta) \ d\Theta_d(\zeta) \leq \int_{\mathbb{T}^d} |f(\zeta)| |\varphi_{2n} (\zeta)|^2 \ d\Theta_d(\zeta) \leq \|f\|_{\infty}. 
\end{align*}
Therefore,
\begin{align*} 
    \int_{\mathbb{T}^d} (\|f\|_{\infty} - |f(\zeta)|) |\varphi_{2n}(\zeta)|^2 \ d\Theta_d(\zeta) \rightarrow 0 \ \text{ as } \min{n} \to \infty.
\end{align*}
Thus, by a standard measure theoretic argument, we obtain the following.

\begin{proposition}\label{prop:norm-attain-set}
Let $f: \D^d \rightarrow \overline{\D}$ be a holomorphic function, continuous on the closed polydisk. For every multi-index ${n} \in \mathbb{N}_0^d$, denote an optimal solution of
(\ref{Eq:optimum-2}) by $\varphi_{2n}$. Any weak-star limit point of the probability measures $|\varphi_{2 n}(\zeta)|^2 \ d\Theta_d(\zeta)$ as $\lim \min{n} = \infty$ is a positive measure supported on the set
$$ \{ \zeta \in \mathbb{T}^d : \ |f(\zeta)| = \| f \|_\infty \}.$$
\end{proposition}


\section{Limitations of Takagi-Pfister Scheme in higher dimensions.}\label{sec:Limitation}
As mentioned in the introduction, in one variable, for an eigenpolynomial $q_n$ associated with the largest eigenvalue of the antilinear problem, after canceling common factors of $q_n$ and $q_n^*$ the rational function $q_n/q_n^*$ has no pole in $\mathbb{D}$ and $\sigma_n q_n/q_n^*$ converges to $f$ locally uniformly on $\D$. In several variables, the zero set of $q_n^*$ is a hypersurface that in general cannot be pushed out of $\mathbb{D}^d$. In this section, we present a simple but instructive example that shows the intricate nature of the situation in $\D^2$ along the diagonal sequence.
\begin{theorem}\label{th:counter} 
Let us consider the Schur function on $\D^2$, given by 
\begin{align*}
f(z_1,z_2)=\frac{z_1+z_2}{2},\quad (z_1,z_2)\in\D^2,
\end{align*}
and let $n=n(k)=(k,k)$, $k\in \N$. Then we have the following.
\begin{itemize}
\item[(i)] The normalized eigenpolynomials of the problem \eqref{Eig-problem} associated with the largest eigenvalue $\sigma_n = \cos \frac{\pi}{2(k+1)}$ form a one-parameter family $q_{n,\theta}$, $\theta\in\R$, and, with $\tau=e^{2i\theta}$,
\begin{align}\label{eq:counter closed}
\sigma_n\frac{q_{n,\theta}(z_1,z_2)}{q_{n,\theta}^*(z_1,z_2)}=\sigma_n\,\frac{2\sigma_nz_1z_2+\tau(z_1+z_2)}{2\sigma_n\tau+z_1+z_2}.
\end{align}
\item[(ii)] For every fixed $\tau\in\T$, as $k\rightarrow\infty$,
\begin{align}\label{eq:conv counter}
\sigma_n\frac{q_{n,\theta}(z_1,z_2)}{q_{n,\theta}^*(z_1,z_2)}\rightarrow \frac{2z_1z_2+\tau(z_1+z_2)}{2\tau+z_1+z_2},
\end{align}
uniformly on compact subsets of $\D^2$.
\end{itemize}
\end{theorem}
Before proceeding with the proof, it is worth noting that the limit in \eqref{eq:conv counter} is a rational inner function, and that it coincides with $f$ exactly when $4z_1z_2=(z_1+z_2)^2$. Thus the sequence $\sigma_n\frac{q_n}{q_n^*}$ converges to $f$ only on the diagonal $\{(z_1,z_2)\in\D^2:z_1=z_2\}$, whatever the choice of the extremal vectors, which shows the limitation of this scheme in higher dimensions.
\begin{proof}
    By definition, the  power series of $f$ contains only two non-zero coefficients, in particular, writing $f(z)=\sum\limits_{\gamma\in\N_0^2} c_{\gamma} z^{\gamma}$, where 
    \begin{align}\label{eq:matrix eq}
c_{\gamma}=\begin{cases}
        \frac{1}{2},\quad  \gamma=(1,0)\text{ or } (0,1),\\
        0,\quad \text{ otherwise }.
    \end{cases}
     \end{align}
    By Lemma~\ref{lem:B-from-antilinear}, the Takagi-Pfister eigenvalue problem in \eqref{Eig-problem}, is equivalent to solving the equation in \eqref{eq:takagi-denominator}, and due to the approximation scheme described in Section~\ref{subsec:Antilinear-Eig-problem}, we are interested to solve the problem in \eqref{eq:takagi-denominator} for the largest singular value of $B^{(n)}$, 
    i.e,
    \begin{align}\label{eq:anti linear prob}
    B^{(n)}b=\sigma_n \overline b,
       \text{ with }
       B^{(n)}=(c_{n-\alpha-\beta})_{\alpha,\beta \le n} \text{ and } \sigma_n=\|B^{(n)}\|.
    \end{align}
    Since, of $B^{(n)}$ is a real symmetric matrix, $B^{(n)^2}b=\sigma_n^2 b$. Thus, to solve the above problem, it is enough to find the largest eigenvalue of $B^{(n)^2}$.
     By \eqref{eq:matrix eq}. we get that for $n=(k,k)$, the entry $c_{n-\alpha-\beta}$ is non-zero if and only if 
    \begin{align}\label{eq:condition non zero}
    \alpha+\beta=(k-1,k) \text{ or } (k,k-1),
    \end{align}
    and in either case $c_{n-\alpha-\beta}=\frac{1}{2}$.
    Thus, the entries of $B^{(n)}$ is non-zero only if $|\alpha|_1+|\beta|_1=2k-1$.
    For any $n=(k,k) \in\N_0^2$, consider the $(k+1)^2$-dimensional space $\C_{n}[z]$ with the monomial basis: $\{z_1^a z_2^b: 0\leq a,b\leq k\}$. For each $m\in\{0,1,\cdots,k-1\}$, let us consider the following two families in $\C_{n}[z]$. The degree $m$-monomials, i.e.,
\[
h^{(m)}_{j}=z^{m-j}w^j,\quad {\text{ where } j\in\{0,1,\cdots,m\}},
\]
and 
the family of degree $2k-1-m$-monomials, i.e.,
\[
e_j^{(m)}=z^{k-1-m+j}w^{k-j}, \quad {\text{ where } j\in\{0,1,\cdots,m+1\}}.
\]
Then, we order the basis of $\C_{n}[z]$ as follows:
\[
\{h^{(0)}_0,e^{(0)}_0,e^{(0)}_1,h^{(1)}_0,h^{(1)}_1,e^{(1)}_0,e^{(1)}_1, e^{(1)}_2,\cdots, h^{(k-1)}_0,h^{(k-1)}_1,\cdots,h^{(k-1)}_{k-1},e^{(k-1)}_0,e_1^{(k-1)},\cdots,e^{(k-1)}_k,z^kw^k\}.
\]
Due to \eqref{eq:condition non zero}, by representing the matrix $B^{(n)}$ using the above ordered basis, we get that
\begin{align}\label{eq:decomp matrix}
B^{(n)}=\bigoplus_{m=0}^{k-1} \begin{pmatrix}
0 & A_{m+2}\\A_{m+2}^* & 0
\end{pmatrix}_{(2m+3)\times(2m+3)}\oplus (0),
\end{align}
where $A_{m+2}$ is a bi-diagonal matrix of order $(m+1)\times (m+2)$, given by  
\begin{align*}\label{eq:bidiag form}
A_{m+2}=\frac{1}{2}\begin{pmatrix}
 1&1&0&\cdots&0\\
 0&1&1&\ddots&\vdots\\
 \vdots&\ddots&\ddots&\ddots&0\\
 0&\cdots&0&1&1
 \end{pmatrix}_{(m+1)\times(m+2)}.
\end{align*}
This simplification implies that
\[
B^{(n)^2}=\bigoplus_{m=0}^{k-1} \begin{pmatrix}
 A_{m+2}A^*_{m+2} &0\\  0 &A_{m+2}^* A_{m+2}
\end{pmatrix}_{(2m+3)\times(2m+3)}\oplus (0).
\]
Since for each $m\in\{0,1,,\cdots,k-1\}$, the non-zero eigenvalues of $A_{m+2}A^*_{m+2}$ and $A^*_{m+2}A_{m+2}$ are same,  to find the largest eigenvalue of $B^{(n)^2}$ is same as the maximum(over $m\in\{0,1,\cdots,k-1\}$) of the largest eigenvalue of $A_{m+2}A_{m+2}^*$.
By computation
\[
A_{m+2} A_{m+2}^*=\frac{1}{4}\begin{pmatrix}
 2&1&0&\cdots&0\\
 1&2&1&\ddots&\vdots\\
 0&1&2&\ddots&0\\
 \vdots&\ddots&\ddots&\ddots&1\\
 0&\cdots&0&1&2
 \end{pmatrix}_{(m+1)\times(m+1)}.
\]
For each $\ell\in\{1,\cdots m+1\}$, and consider the vector,

$u^\ell_m=(u^\ell_{1,m},u^\ell_{2,m},\cdots,u^\ell_{m,m+1})^{\mathsf T}$, where
\[
u^\ell_{j,m}=\sin \left(\frac{\pi \ell j}{m+2}\right),\quad\text{for } j\in\{1,2,\cdots,m+1\}.
\]
A direct computation yields that the $j$-th coordinate of $A_{m+2}A^*_{m+2}u^\ell_m$, denoted by $(A_{m+2}A^*_{m+2}u^\ell_m)_j$,  is given by
\begin{align*}
(A_{m+2}A^*_{m+2}u^\ell_m)_j&=\frac{1}{4}\ltt u_{j-1,m}^\ell+2u_{j,m}^\ell+u_{j+1,m}^\ell\rtt,\\
&=\cos^2\ltt\frac{\pi\ell} {2(m+2)}\rtt u^\ell_{j,m}
\end{align*}
where $u_{0,m}^\ell$ and $u_{m,m+2}^\ell$ are assigned to be $0$.
Hence, the set of eignvalues of  $A_{m+2}A^*_{m+2}$ is $\{\cos^2\ltt\frac{\pi\ell} {2(m+2)}\rtt, \ell\in\{1,2,\cdots,m+1\}\}.$ Hence, the largest eigenvalue of $A_{m+2}A^*_{m+2}$ is given by $\cos^2\ltt\frac{\pi} {2(m+2)}\rtt$, and consequently the largest eigenvalue of $B^{(n)^2}$ is given by $\cos^2\ltt\frac{\pi} {2(k+1)}\rtt$. Thus, for $n=(k,k)$,
\begin{align*} 
\sigma_n= \cos\ltt\frac{\pi} {2(k+1)}\rtt.
\end{align*}
To find the corresponding normalized eigenvector, let us consider the $1\times k$ vector,

\[
\tilde{u}_{k}\bydef \frac{u^{1}_{k-1}}{|u^1_{k-1}|_2}=\frac{1}{|u^{1}_{k-1}|_2}(u^{1}_{1,k-1},u^1_{2,k-1},\cdots,u^1_{k,k-1})^{\mathsf T},
\]
where
\[
\frac{u^1_{j,k-1}}{|u^1_{k-1}|_2}=\ltt\frac{2}{k+1}\rtt^{\frac{1}{2}}\sin \left(\frac{\pi  j}{k+1}\right),\quad\text{for } j\in\{1,2,\cdots,k\},
\]
and $1\times (k+1)$- vector,
\begin{align*}
\tilde{v}_k& \bydef \frac{A_{k+1}^*\tilde{u}_k}{\sigma_n}=\frac{1}{\sigma_n |u^{1}_{k-1}|_2}(v^{1}_{0,k-1},v^1_{1,k-1},\cdots,v^1_{k,k-1})^{\mathsf T},
\end{align*}
where 
\begin{align*}
    \frac{v^1_{j,k-1}}{\sigma_n |u^{1}_{k-1}|_2}&=\ltt\frac{2}{k+1}\rtt^{\frac{1}{2}}\frac{u^1_{j,k-1}+u^1_{j+1,k-1}}{2\sigma_n}\\
    &=\ltt\frac{2}{k+1}\rtt^{\frac{1}{2}} \sin\ltt\frac{(2j+1)\pi}{2(k+1)}\rtt,\quad\text{for } j\in\{0,1,\cdots,k\},
\end{align*}
where $u^1_{0,k-1}$ and $u_{k+1,k-1}$ are assigned to be $0$.
Hence, it follows that $A^*_{k+1} \tilde{u}_k=\sigma_n\tilde{v}_k$ and $A_{k+1}\tilde{v}_k=\sigma_n \tilde{u}_k$.
The solutions of \eqref{eq:anti linear prob} are the real linear combinations of $(\tilde u_k,\tilde v_k)$ and $i(\tilde u_k,-\tilde v_k)$, extended by zero to the other blocks. Hence the unit solutions are exactly the vectors
\[
b_\theta=\frac{1}{\sqrt 2}\,(0,\cdots,0,e^{i\theta}\tilde{u}_k,e^{-i\theta}\tilde{v}_k,0)^{\mathsf T},\qquad \theta\in\R;
\] Thus, by \eqref{eq:numerator-denominator-coordinates}, we get that 
\begin{align}\label{eq:q_n*}
q_{n,\theta}^*(z_1,z_2)=\ltt\frac{1}{k+1}\rtt^\frac{1}{2}\ltt e^{i\theta} \Psi_{k-1}(z_1,z_2)+e^{-i\theta} \Gamma_k(z_1,z_2)\rtt,\quad (z_1,z_2)\in\D^2,
\end{align}
where 
\begin{align*} 
    \Psi_{k-1}(z_1,z_2)&=\sum\limits_{j=0}^{k-1} \sin\ltt\frac{(j+1)\pi}{k+1}\rtt z_1^{k-1-j} z_2^j,
\end{align*}
and
\begin{align*} 
    \Gamma_{k}(z_1,z_2)&=\sum\limits_{j=0}^{k} \sin\ltt\frac{(2j+1)\pi}{2(k+1)}\rtt z_1^{j} z_2^{k-j}.
    \end{align*}
    It can be checked that 
    \begin{align} \label{eq:simplified-expression}
        \Psi_{k-1}(z_1,z_2) = \frac{ z_1^{k+1} + z_2^{k+1}}{z_1^2 -2z_1 z_2 \cos (\pi/(k+1)) + z_2^2} \ \sin \left(\frac{\pi}{k+1} \right).
    \end{align}
Also, by \eqref{eq:numerator-denominator-coordinates}, we get that
\begin{align}\label{eq:q_n}
    \nonumber &q_{n,\theta}(z_1, z_2) \\
    \nonumber &=\ltt\frac{2}{k+1}\rtt^\frac{1}{2}\ltt e^{i\theta}\sum\limits_{j=0}^{k-1} \sin\ltt\frac{(j+1)\pi}{k+1}\rtt z_1^{1+j} z_2^{k-j}+e^{-i\theta}\sum\limits_{j=0}^{k} \sin\ltt\frac{(2j+1)\pi}{2(k+1)}\rtt z_1^{k-j} z_2^{j}\rtt\\
  \nonumber  &=\ltt\frac{2}{k+1}\rtt^\frac{1}{2}\ltt e^{i\theta}z_1 z_2\sum\limits_{j=0}^{k-1} \sin\ltt\frac{(j+1)\pi}{k+1}\rtt z_1^{j} z_2^{k-j-1}+e^{-i\theta}\sum\limits_{j=0}^{k} \sin\ltt\frac{(2j+1)\pi}{2(k+1)}\rtt z_1^{k-j} z_2^{j}\rtt\\
  \nonumber  &=\ltt\frac{2}{k+1}\rtt^\frac{1}{2}\ltt e^{i\theta} z_1 z_2\sum\limits_{j=0}^{k-1} \sin\ltt\frac{(k-j)\pi}{k+1}\rtt z_1^{k-1-j}z_2^{j}+e^{-i\theta}\sum\limits_{j=0}^{k} \sin\ltt\frac{(2(k-j)+1)\pi}{2(k+1)}\rtt z_1^{j}z_2^{k-j}\rtt\\
  \nonumber&=\ltt\frac{2}{k+1}\rtt^\frac{1}{2}\ltt e^{i\theta} z_1z_2\sum\limits_{j=0}^{k-1} \sin\ltt\pi-\frac{(j+1)\pi}{k+1}\rtt z_1^{k-1-j}z_2^{j}+e^{-i\theta}\sum\limits_{j=0}^{k} \sin\ltt\pi-\frac{(2j+1)\pi}{2(k+1)}\rtt z_1^{j}z_2^{k-j}\rtt\\
  &=\ltt\frac{2}{k+1}\rtt^\frac{1}{2}\ltt e^{i\theta}z_1z_2 \Psi_{k-1}(z_1,z_2)+e^{-i\theta} \Gamma_{k}(z_1,z_2)\rtt, \quad\text{for }(z_1,z_2)\in\D^2. 
\end{align}
Furthermore, by direct computations we get that
\begin{align}\label{eq:reln bw two poly}
    \nonumber 2\sigma_n \Gamma_k(z_1,z_2)&=\sum\limits_{j=0}^{k} 2\cos\ltt \frac{\pi}{2(k+1)}\rtt\sin\ltt \ltt j+\frac{1}{2}\rtt\frac{\pi}{(k+1)}\rtt z_1^{j}z_2^{k-j}\\
    \nonumber&=z_2\sum\limits_{j=0}^{k} \sin\ltt\frac{(j+1) \pi}{(k+1)}\rtt z_1^{j}z_2^{k-j-1}+z_1\sum\limits_{j=0}^{k} \sin\ltt  \frac{j\pi}{(k+1)}\rtt z_1^{j-1}z_2^{k-j}\\
   \nonumber &=(z_1+z_2) \sum\limits_{j=0}^{k-1} \sin\ltt\frac{(j+1)\pi}{k+1}\rtt z_1^{k-1-j}z_2^j\\
    &=(z_1+z_2)\Psi_{k-1}(z_1,z_2),\quad\text{for }(z_1,z_2)\in\D^2.
\end{align}
Using \eqref{eq:reln bw two poly} in \eqref{eq:q_n*} and \eqref{eq:q_n}, we get that for $(z_1,z_2)\in\D^2$
\begin{align*}
    q_{n,\theta}^*(z_1,z_2)&=\ltt\frac{1}{k+1}\rtt^\frac{1}{2}\ltt e^{i\theta}+e^{-i\theta}\frac{z_1+z_2}{2\sigma_n}\rtt \Psi_{k-1}(z_1,z_2),\\
    q_{n,\theta}(z_1,z_2)&=\ltt\frac{1}{k+1}\rtt^\frac{1}{2}\ltt e^{-i\theta}z_1 z_2+e^{i\theta}\frac{z_1+z_2}{2\sigma_n}\rtt \Psi_{k-1}(z_1, z_2).
\end{align*}
Hence,  multiplying the numerator and the denominator by $2\sigma_ne^{i\theta}$, we obtain \eqref{eq:counter closed} with $\tau=e^{2i\theta}$, which proves (i).

Let $K\subset\D^2$ be a compact set, and $r<1$ be such that $K\subset r\D^2$. Then, as $\lim\limits_{n\rightarrow\infty}\sigma_n=1$, for large $k$, we get $|2\sigma_n\tau+z_1+z_2|\ge 2(\sigma_n-r)>0$, for all $(z_1,z_2)\in K$. Consequently, convergence in \eqref{eq:conv counter} follows uniformly on $K$, which proves (ii). This completes the proof of the theorem.
\end{proof}

\begin{remark} \label{rem:counter}
For every $k$ and $\tau$ the denominator in \eqref{eq:counter closed} vanishes on the complex line $z_1+z_2=-2\sigma_n\tau$, which meets $\D^2$ since $\sigma_n<1$, whereas the numerator at the point $(-\sigma_n\tau,-\sigma_n\tau)$ equals $2\sigma_n\tau^2(\sigma_n^2-1)\neq0$. Thus none of the approximants is holomorphic in $\D^2$, and the convergence in \eqref{eq:conv counter} is not uniform on $\D^2$. The polar lines escape to the boundary point $(-\tau,-\tau)$, the singular point of the limit.
\end{remark}

\begin{remark}
Using \eqref{eq:simplified-expression} we see that the extremal denominators $q_{n, \theta}^*$ can be expressed as 
\begin{align*}
     q_{n,\theta}^*(z_1,z_2)&=\ltt\frac{1}{k+1}\rtt^\frac{1}{2}\ltt e^{i\theta}+e^{-i\theta}\frac{z_1+z_2}{2\sigma_n}\rtt \frac{ z_1^{k+1} + z_2^{k+1}}{z_1^2 -2z_1 z_2 \cos (\pi/(k+1)) + z_2^2} \  \sin \left(\frac{\pi}{k+1} \right).
\end{align*}
Then, using the fact that $\sigma_n \to 1$ and applying the Lebesgue dominated convergence theorem(DCT), one can check that 
$$
\frac{1}{k} \log |q_{n, \theta}^*| \rightarrow \log |(z_1, z_2)|_\infty \quad \text{in } L^1_{\operatorname{loc}}(\D^2) \quad \text{as } k\to \infty.
$$
\end{remark}

\section{Convergence in capacity} \label{sec:capacity}
As shown in the previous section, even for polynomials, the sequence of rational functions constructed via the Takagi-Pfister scheme need not converge pointwise to the original function. In this section, one of our main results shows that under suitable assumptions on the eigenpolynomials associated with the largest eigenvalue of the Takagi-Pfister antilinear problem in \eqref{Eig-problem}, convergence of these rational functions is recovered in the weaker sense of convergence in capacity. {Later in the section, we state another significant result (whose proof is deferred to a subsequent section) identifying a class of Schur functions that satisfy these hypotheses in terms of their power series coefficients.}

Let $f$ be a Schur function on $\D^d$, and  $q_n$ be any normalized eigenpolynomial of the problem in \eqref{Eig-problem} for $f$ associated with the largest eigenvalue $\sigma_n$. For each $n=n(k)=k\one$, where $k\in\N$, let us define
\begin{align}\label{eq:def v_n}
\Phi_n(z)\bydef\frac{1}{k}\log |q_n^*(z)|,\quad \text{for } z\in\D^d,
\end{align}
where $q_n^*$ as given in \eqref{eq:TnCn}. 

The following theorem shows that for a Schur function $f$ when $\Phi_n$ converges to $0$ in $L^1_{\operatorname{loc}}$, the sequence of rational functions obtained via the Takagi-Pfister scheme converges in capacity to $f$.  
\begin{theorem}\label{th:conv cap}
    Let $f$ be a Schur function on $\D^d$. For $n=n(k)=k\one$, where $k\in\N_0$, let  $q_n$ be any normalized eigenpolynomial of the problem in \eqref{Eig-problem} for $f$ associated with the largest eigenvalue $\sigma_n$. Suppose $\Phi_n$ as given in \eqref{eq:def v_n},  converges to the constant function $0$ in $L^1_{\operatorname{loc}}(\D^d)$. Then, for any compact set $F\subset\D^d$, and any $\varepsilon>0$, as $k \rightarrow\infty$,

\begin{align}\label{eq:str conclusion}
\operatorname{cap}^*\ltt\left\{z\in F:\frac{1}{k}\log\left|f(z)-\sigma_n\frac{q_n(z)}{q_n^*(z)}\right|>\log |z|_\infty+\varepsilon \right\},\D^d\rtt\rightarrow 0.
\end{align}
Consequently, as $k \rightarrow\infty$, the sequence of rational functions $\sigma_n\frac{q_n}{q_n^*}$ converges in capacity to $f$ on $\D^d$.
\end{theorem}
\begin{proof}
    Let $r_F\in(0,1)$ be such that $F\subset r_F\D^d$. From Proposition~\ref{le:error est}, we have that for $z\in F$,
    \begin{align*}
      \frac{1}{k}\log\left|f(z)-\sigma_n\frac{q_n(z)}{q_n^*(z)}\right| &=\frac{1}{k}\log |r_n(z)|-\Phi_n(z)\\
      &\leq \log |z|_\infty+\frac{C_{r_F}}{k}-\Phi_n(z),
    \end{align*}
    where $C_{r_F}=\log(\sqrt d (1-r_F^2)^{-\frac{d}{2}})$.
    For $k>\frac{2C_{r_F}}{\eta}$, we have that
    $$
    \left\{z\in F:\frac{1}{k}\log\left|f(z)-\sigma_n\frac{q_n(z)}{q_n^*(z)}\right|>\log|z|_\infty+ \varepsilon \right\}\subset \{z\in F: \Phi_n(z)<-\varepsilon/2\}.$$
    Hence, to prove \eqref{eq:str conclusion}, it is enough to show that 
    $\operatorname{cap}^*\ltt\{z\in F: \Phi_n(z)<-\frac{\varepsilon}{2}\},\D^d\rtt\rightarrow0$, as $n\rightarrow\infty$, which follows directly from Lemma~\ref{le:cap conv L^1 conv}. Finally, by direct computation, it follows that for any $\varepsilon>0$, there exists $k_\varepsilon \in\N$, such that for any $k>k_\varepsilon$,
    \[
    \left\{z\in F:\left|f(z)-\sigma_n\frac{q_n(z)}{q_n^*(z)}\right|>\varepsilon \right\}\subset\left\{z\in F:\frac{1}{k}\log\left|f(z)-\sigma_n\frac{q_n(z)}{q_n^*(z)}\right|>\log|z|_\infty+\frac{\tilde C}{2}\right\},
    \]
    where $\tilde C=-\sup\limits_{z\in F} \log |z|_{\infty} $. Thus, by \eqref{eq:str conclusion}, it follows that, as $n\rightarrow\infty$,  $$
    \operatorname{cap}^*\ltt\left\{z\in F:\left|f(z)-\sigma_n\frac{q_n(z)}{q_n^*(z)}\right|>\varepsilon \right\},\D^d\rtt\rightarrow 0$$
\end{proof}
\begin{remark}\label{rk:pcomplx green}
    For a domain $\Omega\subset\C^n$ containing the origin, the {\em pluricomplex Green function} of $\Omega$ with pole at the origin, is given by 
    $$g_\Omega(z,0)\bydef \sup\{u(z):u\in \operatorname{PSH}(\Omega), u<0, \text{ and } u(z)-\log |z|_\infty <O(1), \text{ as } z\rightarrow0\}.$$ For more details, see \cite[Chapter~6]{Klimek}. For the polydisk, $g_{\D^d}(z,0)=\log |z|_{\infty}$, for all $z\in\D^d$, which follows from \cite[Lemma~6.1.3]{Klimek}. Thus, it will be useful to interpret the $\log|z|_\infty$ as $g_{\D^d}(z,0)$ in \eqref{eq:str conclusion}. Particularly, when $q_n^*$ has no zero in $\D^d$, the function $ u_n\bydef\frac{1}{k}\log\left|f-\sigma_n\frac{q_n}{q_n^*}\right|$ is in $\operatorname{PSH}(\D^d)$, and for some constant $C>0$, $ u_n-\frac{C}{k}$ belongs to the class defining $g_{\D^d}(z,0)$. As a result, $u_n-g_{\D^d}(z,0)\leq \frac{C}{k}$, for $z\in\D^d$, and hence $\eqref{eq:str conclusion}$ immediately satisfies for large $k$. In general $q_n^*$ may have zeros, and $u_n$ may not be psh on $\D^d$. Nevertheless, \eqref{eq:str conclusion} shows that the difference $u_n-g_{\D^d}(z,0)$ cannot remain uniformly above any fixed $\varepsilon > 0$ on a compact set $F \subset \mathbb{D}^d$ of positive outer capacity.
\end{remark}
Next, we present a class of Schur functions for which the hypothesis of the Theorem~\ref{th:conv cap} holds. For this, we first need to introduce a few notations. Let $f$ be a Schur function on $\D^d$. The power series representation of $f$ is given by
\[
  f(z)=\sum_{\mu\in \N_0^d}c_\mu z^\mu, \quad \text{for } z\in\D^d.
\]
Let $S\bydef \{\mu\in \N_0^d : c_\mu \neq 0\}$. The {\em lattice of the symbol} $f$, denoted by $H_f$, is the subgroup generated by the subset $S-S$ of the additive group $\Z^d$, i.e.,
$$
H_f \bydef \langle S-S\rangle\subset\Z^d.
$$
\begin{theorem}\label{th:subclass conv}
     Let $f$ be a Schur function on $\D^d$ satisfying the following assumptions.
\begin{itemize}
    \item[A1.] $S$ is finite, i.e, $|S|<\infty$.
    \item[A2.]For each $\mu \in S$, $c_\mu>0$, and $|S|\ge 2$.
    \item[A3.] $H_f=\Z^d$.
\end{itemize}
For $n=n(k)=k\one$, let  $q_n$ be any normalized eigenpolynomial of the problem in \eqref{Eig-problem} for $f$ associated with the largest eigenvalue $\sigma_n$. Then, $\Phi_n$ as given in \eqref{eq:def v_n}, converges to the constant function $0$ in $L^1_{\operatorname{loc}}(\D^d)$. Consequently, as $n\rightarrow\infty$, the sequence of rational functions $\sigma_n\frac{q_n}{q_n^*}$ converges in capacity to $f$ on $\D^d$.
\end{theorem}
The proof of this theorem will require additional tools which will be developed in the next two sections, and the proof will be concluded in Section~\ref{sub:Proof thm}.

\begin{remark}
  The class of positive symbols satisfying the assumptions in Theorem~\ref{th:subclass conv} is quite large. The assumption (A3) can be checked via an algebraic method. Specifically, we consider the non-zero vectors $\{\gamma^{(1)}, \dots, \gamma^{(k)}\}$ of $S-S$ and consider the $d\times k$ matrix:
$$
T=[\gamma^{(1)}, \dots, \gamma^{(k)}]
$$
with $\gamma^{(j)}$'s as the column vectors. Then the $\Z$-module generated by $S-S$ is $\Z^d$ if and only if the Smith normal form of $T$ has rank $d$ and all the invariant factors are equal to $1$. Indeed, it follows from Theorem~4.3 of Chapter~12 in \cite{Artin-Algebra}.  
\end{remark}

\subsection*{Some illustrative examples} Here we provide two examples of such polynomial symbols for which the above capacity convergence theorem holds.
\begin{example}
    Let $f= (1+z_1+z_2)/3$ on $\D^2$. Then $S=\{(0, 0), (1, 0), (0, 1)\}$ and $S-S=\{(0, 0), \pm(1, 0), \pm(0, 1), \pm (1, -1)\}$. Since $(1, 0)$ and $(0, 1)$ are in $\Z^2$, obviously, $H_f=\Z^2$. 
\end{example}
\begin{example}
    Let $f=(z_2^2 + z_1 z_2 + z_1^3)/3$. Then $S=\{(0,2), (1, 1), (3,0)\}$ and $S-S=\{(0, 0), \pm(-1, 1), \pm(-3, 2), \pm(-2, 1)\}$. Note that $2(2, -1)+ (-3, 2)=(1, 0)$ and $3(-1, 1) + (3, -2)=(0, 1)$ and hence, $H_f = \Z^2$.
\end{example}

We also have seen in Section~\ref{sec:Limitation} that for the symbol $f=(z+w)/2$ the rational approximants arsing from Takagi-Pfister scheme converges to a function different from $f$ except on the diagonal $\{z_1=z_2\}$. It is easy to see that for this symbol $f$ the assumption (A3) is not satisfied as $H_f=\{(m, -m): m\in \Z \}$ which is a proper subset of $\Z^2$. 

\section{The interaction graph and the lattice of the symbol} \label{Sec:lattice}
In this section we analyze polynomials in the Schur class of the polydisk $\D^d$ with positive coefficients. We study the combinatorial geometry of the lattice in $\Z^d$ generated by the multi-indices where the coefficients of the polynomial symbol are non-zero. Essentially, for each $n\in \N_0^d$, we view the box 
$$
V_n \bydef \{\gamma \in \N_0^d:  0 \le \gamma \le n \}
$$
as graphs whose edges are determined by the distribution of the non-zero coefficients of the polynomial symbol. The combinatorial analysis will lead us to identify the crucial connected component of the graph that determines the asymptotic behaviour of the eigenpolynomials of the Takagi-Pfister antilinear eigenvalue problem.  

\textbf{Notations:} Throughout this section as well as the next section, we consider a polynomial symbol
$$
       f(z)=\sum_{\mu\in \N_0^d}c_\mu z^\mu,
$$
where $S= \{\mu\in \N_0^d : c_\mu \neq 0\}$ is a finite subset of $\N_0^d$ i.e., $S=\operatorname{supp}\widehat f\subset\N_0^d$ and $|S|<+\infty$.

\noindent The lattice of the symbol $f$, denoted by $H_f$, is the subgroup generated by the finite subset $S-S$ of the additive group $\Z^d$, i.e.,
$
H_f = \langle S-S\rangle\subseteq \Z^d.
$
Let 
$$
 D_S \bydef \max_{\gamma \in  S-S}|\gamma|_\infty, \quad
 m \bydef \max S \in \N_0^d \quad\text{(componentwise)},
 \quad \text{and} \quad  m_S \bydef |m|_\infty.
$$
Let $Q$ be a set of representatives of $(S-S)\setminus\{0\}$ modulo the identification of $\gamma$ and $-\gamma$ in $S-S$. Consider the following positive constants:
$$
       \Delta_S \bydef 4d\sqrt{d} D_S ,
       \quad R \bydef \Delta_S+m_S,  \quad \text{and} \quad A \bydef \lceil \Delta_S \rceil +1 \in \N.
$$
 The following parts of the box $V_n$ will be useful for our further analysis. We define the {\em bulk region} $V_n^{\rm bulk}$ and the {\em boundary layer} $V_n^{\rm lay}$ in the box $V_n$ as
$$
 V_n^{\rm bulk} \bydef \{\gamma \in V_n: R\one\le\gamma\le n-R\one\}
 \quad \text{and} \quad 
 V_n^{\rm lay} \bydef V_n\setminus V_n^{\rm bulk}.
$$
Also, consider the following deeper region in $V_n$,
$$
    Y_\Delta \bydef \{\gamma \in V_n:\Delta_S\one\le\gamma\le n-m-\Delta_S\one\} \supseteq V_n^{\rm bulk}.
$$

The matrix $B^{(n)}$ is the Takagi matrix associated to the symbol $f$ as defined in Subsection~\ref{subsec:Antilinear-Eig-problem}. For notational convenience sometimes we write $B$ to denote the matrix $B^{(n)}$ when the associated index $n\in \N_0^d$ is understood from the context.

\textbf{Assumptions:} With all the fixed notations associated to the polynomial $f$ as above we shall have the following assumptions in effect in the present section and the subsequent section.
\begin{enumerate}
    \item For each $\mu \in S$, $c_\mu>0$ and $|S|\ge 2$.
     \item The sup-norm, $\|f\|_\infty =1$ i.e., $\sum_{\mu\in S} c_\mu =1$.
     \item The lattice subgroup $H_f = \Z^d$.
     \item In our analysis we consider $n \in \N_0^d$ with $n \ge 2R\one$.
\end{enumerate}
   
Before going into the combinatorial analysis of this section we make a few comments regarding the assumptions made above. If $|S|=1$ then the polynomial $f$ is a monomial which is rational inner function and hence, can be detected by the Takagi-Pfister scheme in finitely many steps as observed in Subsection~\ref{subsec:detection-RIF}. Thus, the non-trivial cases arise when $|S|\ge 2$ which is included in our assumption~(1). Assumption~(2) is a normalizing condition. One can take a general polynomial with positive coefficients and then divide it by its sup-norm to normalize. The rational approximants of the original polynomial will be scalar multiple of the rational approximants of the normalized polynomial. The assumption~(4) is needed so that the regions $V_n^{\rm bulk}$, $V_n^{\rm lay}$, and $Y_\Delta$ become non-empty.

\subsection{Definitions and elementary geometry}
We consider the following graph structure on the box $V_n$ associated to the symbol $f$.
\begin{definition}[Interaction graph and lattice]\label{def:graph}
Let $n\ge 2R\one$. The {\em interaction graph} $G_n(f)$ associated to the symbol $f$, has vertex set $V_n$ and an edge
$\{\gamma,\delta\}$, loops allowed, whenever
\[
       n-\gamma-\delta\in S.
\]
We write $\gamma\sim\delta$ when there is an edge between $\gamma$ and $\delta$. Thus the Takagi matrix
$B=B^{(n)}$ is supported precisely on the edges. 
\end{definition}

The following proposition characterizes the edges and valid two-steps in the graph $G_n(f)$. 
\begin{proposition}\label{lem:edges}
Let $\gamma,\gamma'\in V_n$. Then the following are true.
\begin{enumerate}
\item[(i)] For a vertex $\delta \in V_n$, $\gamma\sim\delta$ if and only if 
      $\delta=n-\mu-\gamma$ for some $\mu\in S$.  In particular, $\gamma$
      has a neighbour vertex if and only if $\gamma\le n-\mu$ for some $\mu\in S$.
\item[(ii)] Consider a path of length two from $\gamma$ through $n-\mu-\gamma$ landing at
      $\gamma+\mu-\mu'$, where $\mu, \mu' \in S$.  This two-step is legal, i.e., a valid path in $G_n(f)$ if and only if
      $$
\gamma+\mu\le n, \quad \text{and} \quad \gamma+\mu-\mu'\ge0.
      $$
\item[(iii)] 
The matrix $B^{(n)}$ is real symmetric and the entries of the positive semidefinite matrix $K_n \bydef B^{(n)*}B^{(n)} = B^{(n)2}$ can be written as
      $$
      K_n(\gamma,\gamma') \bydef (K_n)_{\gamma, \gamma'} = \sum_{\substack{\mu,\mu'\in S\\
      \gamma+\mu=\gamma'+\mu'\le n}}
      {c}_\mu c_{\mu'}.
      $$
     Moreover, $K_n(\gamma,\gamma')>0$ exactly when there is a legal two-step from $\gamma$ to $\gamma'$ in $G_n(f)$.
\end{enumerate}
\end{proposition}

\begin{proof}
(i). The first assertion follows from the definition of $\gamma \sim \delta$. For the other assertion, let $\delta$ be a neighbour of $\gamma$ in $G_n(f)$. Then $\delta=n-\mu-\gamma$ for some $\mu \in S$. Since $\mu\ge0$ and $\gamma\le n$,  $$
\delta \in V_n \Longleftrightarrow \mu + \gamma \leq n.
$$  

(ii). The two-step given in the statement is legal if and only if $\gamma \sim n-\mu-\gamma$ and $\delta \sim  \gamma+\mu-\mu'$ in $G_n(f)$. The first intermediate point lies in $V_n$ exactly if $\gamma+\mu\le n$. The final point lies in $V_n$ exactly if it is non-negative, since $\gamma+\mu-\mu'\le\gamma+\mu\le n$.
Both conditions together are therefore necessary and sufficient.

(iii). Consider the flip map $J_n z^\delta=z^{n-\delta}$ for $0 \le \delta \le n$ in $\N_0^d$ and extend linearly to $\C_n[z]$. Since
$(T_n)_{\alpha\delta}=c_{\alpha-\delta}$, we have
$$
 (J_nT_n)_{\gamma\delta}=(T_n)_{n-\gamma,\delta}
 =c_{n-\gamma-\delta}=B_{\gamma\delta}.
$$
The flip is unitary and $J_n^{-1}=J_n$, so $B^*B=T_n^*T_n$. Expanding the
product gives
\begin{align*}
 K_n(\gamma, \gamma')=(T_n^*T_n)_{\gamma\gamma'}
 &=\sum_{\alpha\le n}\bar{c}_{\alpha-\gamma} c_{\alpha-\gamma'} \ =\sum_{\substack{\mu,\mu'\in S\\
           \gamma+\mu=\gamma'+\mu'\le n}}
        \bar{c}_\mu c_{\mu'},
\end{align*}
as asserted. Since all coefficients $c_\mu$ are positive, $B$ is real symmetric, and $B^*B=B^2$. From the above expression, $K_n(\gamma, \gamma')>0$ precisely when there is at least one admissible
pair $(\mu, \mu')\in S\times S$ is present in the above summation. Then part~(ii) of this proposition tells us that such an admissible pair exists exactly when there is legal two-step from $\gamma$ to $\gamma'$ in $G_n(f)$.
\end{proof}
We now present a basic lemma from combinatorics. This is a variant of the Euclidean Steinitz lemma \cite{Ambrus}. We record it in a form that serves our purpose. 
\begin{lemma}[Balanced ordering]\label{lem:balanced}
Suppose $u_1,\ldots,u_{L}\in S-S$ and
$u_1+\cdots+u_{L}=h$. Then these $L$ many vectors can be ordered as
$u_{j_1},\ldots,u_{j_L}$ so that every partial sum
$p_t=u_{j_1}+\cdots+u_{j_t}$, $0\le t \le L$, satisfies
\begin{align}\label{eq:Steinitz-estimate}
       \operatorname{dist}_\infty(p_t,[0,h]) \bydef \inf \{|p_t - q|_\infty : q \in [0, h]\}  \le \Delta_S. 
\end{align}
Here $[0, h]$ denotes the straight line segment joining $0$ and $h$ in $\R^d$.
\end{lemma}

\begin{proof}
To obtain such an rearrangement, we shall apply the Euclidean Steinitz lemma \cite[Theorem~1]{Ambrus}. Note that
$$
|u_j|_2 \leq \sqrt{d} |u_j|_\infty \leq \sqrt{d} D_S. 
$$
So, by the triangle inequality, $|h|_2 \leq L \sqrt{d} D_S $ and 
$$
|u_j - \frac{1}{L}h |_2 \leq 2\sqrt{d} D_S. 
$$
Denoting $v_j = \frac{1}{2\sqrt{d} D_S}\left( u_j - \frac{1}{L}h \right)$, from the hypothesis we have
$$
\sum_{j=1}^L v_j = 0 \quad \text{and} \quad |v_j |_2 \le 1.
$$
Then by the Steinitz lemma there exists an ordering $v_{j_1}, \cdots, v_{j_L}$ such that 
$$
|\sum_{k=1}^t v_{j_k} |_2 \leq 2d \quad \text{for } 1 \leq t \leq L.
$$
Substituting the values of $v_j$, we obtain an ordering $u_{j_1}, \cdots, u_{j_L}$ such that 
$$
|\sum_{k=1}^t u_{j_k} - \frac{t}{L} h |_2 \leq 4 d \sqrt{d} D_S \quad \text{for } 1\leq t \leq L.
$$
Therefore, for each $1 \leq t \leq L$,
$$
|p_t -  \frac{t}{L} h |_\infty  \leq |p_t -  \frac{t}{L} h |_2 \leq  4 d \sqrt{d} D_S
$$ 
and $\frac{t}{L} h \in [0, h]$. Recall that $\Delta_S=  4 d \sqrt{d} D_S$ and hence, the distance estimate \eqref{eq:Steinitz-estimate} holds. Notice that the bound is independent of how many steps are needed to represent $h$.
\end{proof}

\subsection{Block structure} We are interested in the largest eigenvalue $\sigma_n$ and the associated eigenvector $b$ of the antilinear problem~\eqref{eq:takagi-denominator}: $B^{(n)} b = \sigma_n \bar{b}$. Moreover, $\sigma_n = \|B^{(n)}\|$. Also, an eigenpolynomial $q_n$ and an extremal denominator $q_n^*$ are related to $b$ via the relations as in \eqref{eq:numerator-denominator-coordinates}. 
So, we investigate properties of $B^{(n)}$ and its asymptotic behaviour with respect to the underlying graph $G_n(f)$. The following theorem illustrates the block structure of $B^{(n)}$.
\begin{theorem}\label{thm:component-structure}
Let $n\ge 2R\one$. Let $\{V_n^{(i)}: i=1, \dots, r \}$ be the connected components of the finite graph $G_n(f)$. Let $B_{(i)} = (B_{\gamma, \gamma'})_{\gamma, \gamma'\in V_n^{(i)}}$ be the restriction of $B$ to $V_n^{(i)}$ for each $1\leq i \leq r$.
Then the following holds.
\begin{enumerate}
\item[(i)] The matrix $B$ can be decomposed as block diagonals:
\[
       B=\bigoplus_{i=1}^r B_{(i)},
\]
and $\sigma_n=\max_{1\le i \le r} \|B_{(i)}\|$.
Every extremal denominator is supported on the maximizing components, that are, the components $V_n^{(j)}$ such that $\sigma_n = \|B_{(j)}\|$.

\item[(ii)] Let $\gamma, \gamma'$ be two vertices of $G_n(f)$. 
If $\gamma,\gamma'\in Y_\Delta$, then they are joined by an even path.
\end{enumerate}
\end{theorem}

\begin{proof}
(i). If $\gamma$ and $\gamma'$ lie in distinct components, then there is no edge between them which means $n-\gamma -\gamma' \notin S$. So, $B_{\gamma, \gamma'}=0$. Therefore, reordering the basis by components of the graph $G_n(f)$ makes $B=\bigoplus_{1\le i\le r}B_{(i)}$.
Consequently, $\sigma_n = \|B\|=\max_{1\le i\le r} \|B_{(i)}\|$. If the vector
$b=\bigoplus_{1\le i\leq r} b_{(i)}$ satisfies $Bb=\sigma_n\bar b$, then its restrictions to each component satisfy
$$B_{(i)}b_{(i)}=\sigma_n\bar b_{(i)} \quad \text{for } 1\le i\le r.$$ Hence,
$$
 \sigma_n\|b_{(i)} \|_2=\|B_{(i)}b_{(i)}\|_2 \le\|B_{(i)}\|\|b_{(i)}\|_2\le\sigma_n\|b_{(i)}\|_2.
$$
If $b_{(i)}\ne0$, then the above inequality forces $\|B_{(i)}\|=\sigma_n$. Hence, the nonzero coefficients of $q_n^*$ lie only on maximizing components.

(ii). Let $\gamma,\gamma'\in Y_\Delta$ with $h=\gamma'-\gamma\in H_f$. So, $h$ can be represented as a finite sum of elements from $S-S$:
$$
h =\sum_{j=1}^L u_j, \quad u_j \in S-S \text{ for } \ 1\le j \le L.
$$
Applying Lemma~\ref{lem:balanced}, we get an ordering $\{u_{j_1}, \dots, u_{j_L}\}$ such that the partial sums $p_t=\sum_{k=1}^t u_{j_k}$ satisfies $\operatorname{dist}_\infty (p_t, [0, h]) \leq \Delta_S$ and so, 
$$
\operatorname{dist}_\infty (\gamma+ p_t, [\gamma, \gamma+ h]) \leq \Delta_S \quad \text{for } 1\leq t \leq L.
$$
Set $x_t=\gamma+p_t$ as the intermediate steps from $\gamma$ to $\gamma'=\gamma+h$ for each $1\le t \le L$. Then $x_t$ stays within distance $\Delta_S$ from the line segment $[\gamma,\gamma']$. Since $Y_\Delta$ is a convex box in $V_n$,
$$
 \Delta_S\one\le (1-w)\gamma+ w\gamma' \le n-m-\Delta_S\one,
$$
for any real number $0\le w \le1$. Hence, for every $1\leq t \leq L$, 
$$ 0 \leq x_t \leq n-m.$$
Write the step $x_t-x_{t-1}=\mu_t-\mu_t'$ with
$\mu_t,\mu_t'\in S$. Since $x_{t-1}\le n-m$ and
$\mu_t\le m$, we have $x_{t-1}+\mu_t\le n$. Since
$x_t\ge0$, Proposition~\ref{lem:edges}~(ii) makes this a legal two-step in $G_n(f)$. Concatenating these gives an even path from $\gamma$ to $\gamma'$:
$$
\gamma \to \gamma + x_1 \to \dots \to \gamma+ x_{L-1} \to \gamma'.
$$
\end{proof}

\begin{remark}
    We know that for the vector $b=(b_\gamma)_{\gamma\in V_n}$ satisfying $B^{(n)}b =\sigma_n \bar{b}$, the extremal denominator is given by $q_n^*(z) = \sum_{\gamma\in V_n} b_\gamma z^\gamma$. From the above theorem we see that $b_\gamma \neq 0$ precisely when $\gamma \in V^{(i)}$ which is a maximizing component. Therefore, the 
    order of vanishing of $q_n^*$ at $0$ is
    $$
    \ord_0q_n^* \ge\min_{\gamma \in\mathcal M} |\gamma|_1,
    $$
where $\mathcal M$ is the union of maximizing components of $G_n(f)$.
\end{remark}

The next proposition provides some additional insights about the connected components meeting $V_n^{\rm bulk}$. It turns out that under the hypothesis, $H_f = \Z^d$ such a component is unique as explained below. 

\begin{proposition}\label{lem:unique-bulk}
For each $n \ge 2R\one$, there is a unique component $V_n^{*}$ of $G_n(f)$ containing $Y_\Delta$ and in particular, $V_n^{\rm bulk}$. Moreover, the component $V_n^{*}$ contains an odd closed path. In particular, any two vertices of $V_n^{*}$ are joined by an even path.

All other components lie in the boundary layer $V_n^{\rm lay}$.

Moreover, for $n\in \N_0^d$ with $\min n \geq A + m_S + \lceil \Delta_S \rceil$,  
 \begin{align*} 
     A\one \in V_n^{*}, \quad \text{and} \quad \min_{\gamma \in  V_n^{*}} |\gamma|_1 \leq Ad.
 \end{align*}
\end{proposition}

\begin{proof}
We know that $V_n^{\rm bulk} \subseteq Y_\Delta$. Theorem~\ref{thm:component-structure}~(ii) states that any two vertices in $Y_\Delta$ are joined by an even path in $G_n(f)$. Hence, $Y_\Delta$ must be contained in a unique component, say, $V_n^{*}$ of $G_n(f)$.


 We now choose a point $\gamma'\in V_n^{\rm bulk}$ and fix $\mu_0\in S$. Let $\delta=n-\mu_0-\gamma'$. Then $R\one \leq \gamma' \leq n-R\one$ and $\mu_0 \leq m \leq m_S \one$. Thus,
\begin{align*}
    \delta \leq n-\mu_0- R\one =  n-\mu_0- \Delta_S \one - m_S \one  \leq  n-\mu_0- \Delta_S \one - m \leq n-m-\Delta_S \one,
\end{align*}
and 
\begin{align*}
    \delta \geq R\one -\mu_0 \geq R\one -m = \Delta_S \one + m_S\one - m \geq \Delta_S\one.
\end{align*}
Therefore, $\delta \in Y_\Delta$. Also, there is an edge $\gamma'\sim\delta$. Since, $\gamma', \delta \in Y_\Delta$, Theorem~\ref{thm:component-structure}~(ii) provides an even path from $\gamma'$ to $\delta$ in $V_n^{*}$. Following this path by the edge $\delta \sim \gamma'$, we obtain an odd closed walk in $V_n^{*}$.

Finally, if we have two vertices $\gamma, \eta$ in $V_n^{*}$, then they are joined by a path in $V_n^{*}$. If this is an even path then we have nothing to prove. So, assume that it is an odd path. Now, we consider any  path from $\eta$ to the point $\gamma'$ as above in $V_n^{*}$ and following it by the closed odd path as before at $\gamma'$. Then we return from $\gamma'$ to $\eta$ via the same path. The whole path can be described by the arrows below: 
$$
\gamma' \xrightarrow{odd \ path} \eta \rightarrow \gamma' \xrightarrow{odd \ closed \ path} \gamma' \rightarrow \eta.
$$
This results in a even path between $\gamma'$ and $\eta$ and thereby proves every pair of vertices are connected by even path.

Further, every component not intersecting $V_n^{\rm bulk}$, by definition, is in $V_n^{\rm lay}$.

Finally, note that $A\one = (\lceil \Delta_S\rceil + 1) \one \ge \Delta_S \one$ and for $\min n \ge A + m_S + \Delta_S$
$$
A\one \le n - m - \Delta_S\one.
$$
Thus we have $A\one \in Y_\Delta \subseteq V_n^*$ and
$$
\min_{\gamma \in  V_n^{*}} |\gamma|_1 \leq |A\one|_1 = Ad.
$$
whenever $\min n \ge A + m_S + \Delta_S$.

\end{proof}

\begin{remark}
The boundary-layer components can be isolated vertices, small stars, or large
components. Nevertheless, in the next section we shall show that no layer component carries the top singular value of $B^{(n)}$ for sufficiently large $n$.
\end{remark}

\section{The extremal denominators and a killed random walk}\label{Random-walk}
We continue with the notations of the previous section. Consider the multi-index $n = n(k) = k\one$ for $k\in \N_0$. Additionally, we adopt the following notations:
$$
 c_{\min}=\min_{\mu\in S}c_\mu, \quad m=\max S, \quad m^-=\min S, \quad \text{and}\quad w=m-m^-.
$$
Let
$$
 V_n'=\{0\le\gamma\le n-m\},\quad \text{and} \quad V_n''=\{w\le\gamma\le n-m\}.
$$
Recall that $A=\lceil\Delta_S \rceil +1.$
Let $V_n^{*}$ denote the unique component of the graph $G_n(f)$ intersecting $V_n^{\rm bulk}$ from
Proposition~\ref{lem:unique-bulk}. As before for a unit vector vector $b = (b_\gamma)_{\gamma \in V_n}\in \C^{|V_n|}$ satisfying 
the antilinear equation, $B^{(n)}b =\sigma_n \bar{b}$, we have an associated extremal denominator:
$$
       q_n^*(z)=\sum_{\gamma\in V_n}b_\gamma z^\gamma,
       \quad \text{with } \ \|b\|_2=1.
$$

The main aim of this section is to prove Theorem~\ref{th:subclass conv}. The real entrywise non-negative matrix $K_n = B^{(n)*}B^{(n)}=B^{(n)2}$ is a substochastic kernel and it contains crucial information about the asymptotic behaviour of the extremal denominators. To study the higher powers of $K_n$ we shall interpret the entries of its higher powers as random walks. This probabilistic approach will make our computations simpler and cleaner.

\subsection{A killed random walk associated to the polynomial symbol} \label{subsec:random-walk}
From Proposition~\ref{lem:edges}~(iii), the entries of the matrix $K_n= B^2$ are given by,
\begin{align}\label{eq:K-n}
K_n(\gamma, \gamma') \, = \sum_{\substack{\mu,\mu'\in S\\
 \gamma+\mu=\gamma'+\mu'\le n}}c_\mu c_{\mu'}.
\end{align}
We also have 
\begin{align}\label{eq:total-mass}
    \sum_{\mu-\mu'=\gamma}c_\mu c_{\mu'} = f(\one)^2 =1.
\end{align}
This motivates us to define a probability mass function $p$ on $\Z^d$ defined as:
\begin{equation}\label{eq:step-law}
       p(\gamma) \bydef \sum_{\mu-\mu'=\gamma}c_\mu c_{\mu'}.
\end{equation}
Clearly, $p(\gamma)=p(-\gamma)$, the support of $p$ is the difference set $S-S$, and 
$$
    \sum_{\gamma \in \Z^d} p(\gamma)e^{-i\gamma\cdot\theta} = |f(e^{i\theta})|^2.
$$
So, $p$ is basically the Fourier coefficients of $|f|^2$. Moreover, $p(0) = \sum_{\mu\in S}c_{\mu}^2 > 0$. 

In our subsequent analysis we study the higher powers of $K_n$ and we associate their entries with a random walk. Our computations and asymptotic analysis gets simplified via various probabilistic interpretations.
We consider the random walk in $\Z^d$ associated to the probability law $p$. Let $(\xi_j)_{j\in \N}$ be i.i.d. $\Z^d$-valued random vectors with $\mathbb{P}(\xi_j = \gamma) = p(\gamma)$. Fix a starting point $\gamma$ and set 
$$
X_0 = \gamma, \quad X_j = \gamma + \sum_{t=1}^j \xi_t \quad \text{for} \ j\in \N.
$$
Thus $(X_j)_{j\in \N_0}$ is a random walk on $\Z^d$. Equivalently, it is the time-homogeneous Markov chain with translation-invariant transition matrix:
$$
P(\eta, \delta) = \mathbb{P}_\eta(X_1=\delta) \bydef \mathbb{P}(\xi_1 = \delta -\eta) = p(\delta -\eta),
$$
for $\eta, \delta \in \Z^d$. We say that {\em $\mathbb P_\gamma$ is the probability law of the random walk $(X_j)_j$ when started at $\gamma$}.

We also note from \eqref{eq:K-n} that the entries of $K_n$ defines a step-law similar to $p$. But in this case the vertices $\gamma$ and $\gamma'$ are required to be in $V_n$ and to satisfy the admissible condition of the sum \eqref{eq:K-n}. So, we view the random walk determined by $K_n$ in this manner as a partially killed random walk.

\noindent \textbf{Positive definite covariance matrix:}
Since $p$ is symmetric, the random vector $\xi_j$ has expectation $\mathbb{E} \xi_j = 0$ and its covariance matrix is given by,
$$
\Sigma = \mathbb{E}(\xi_j \xi_j^\mathsf T) = \sum_{\gamma \in S-S} p(\gamma) \gamma \gamma^\mathsf T.
$$
Then $\Sigma $ is positive definite. Indeed, for a non-zero vector $v$ in $\C^d$, there exists $\eta \in S-S$ such that $\eta^\mathsf T v \neq 0$ as $H_f = \Z^d$. So,
$$
v^\mathsf T \Sigma v =  \sum_{\gamma \in S-S} p(\gamma) v^\mathsf T \gamma \gamma^\mathsf T v \geq p(\eta) (v^\mathsf T \eta)^2 >0.
$$

A {\em legal chain of length $L$} between two vertices $\gamma$ and $\gamma'$ in $V_n$ is an $L$-step random walk  with $X_0 =\gamma$, $X_L=\gamma'$ and for each $0\leq j \leq L-1$, there is a legal two step from $X_j$ to $X_{j+1}$.

The following result provides lower and upper estimates for the entries of powers of the matrix $K_n$ via the aforementioned random walk.
\begin{proposition}\label{prop:killed-kernel}
Let $n\ge 2R\one$. Then for $\gamma,\gamma'\in V_n$, the following estimates hold.
\begin{enumerate}
\item[(i)] The entries of $K_n=B^2$ satisfies: 
\begin{align}\label{eq:Kn-one-step-upper}
0 \leq K_n(\gamma, \gamma') \leq p(\gamma - \gamma').
\end{align}
Moreover, 
\begin{equation}\label{eq:Kn-one-step-interior}
 \quad K_n(\gamma,\gamma')=p(\gamma'-\gamma)
          \quad \text{when } \ \gamma\in V_n'.
\end{equation}
Further, $K_n(\gamma,\gamma')>0$ exactly when there is a legal two-step between $\gamma$ and $\gamma'$.  

\item[(ii)] The row sum $r_n(\gamma) = \sum_{\gamma'\in V_n} K_n(\gamma, \gamma')$ of $K_n$ satisfies:
$$
 r_n=1\text{ on }V_n'',
 \quad
 r_n\le1-c_{\min}\text{ on } V_n \setminus V_n',
 \quad
 r_n\le1-c_{\min}^2\text{ on }V_n'\setminus V_n''.
$$
In particular, $K_n$ is a substochastic matrix.
\item[(iii)] For $L\ge1$, we can compare a restricted random walk with the unrestricted walk in $V_n$:
\begin{align*}
 K_n^L(\gamma,\gamma')
 &\le \mathbb P_\gamma\bigl(\{X_L=\gamma',\, X_1,\ldots,X_{L-1}\in V_n \} \bigr);\\
 K_n^L(\gamma,\gamma')
 &\ge \mathbb P_\gamma\bigl(\{X_L=\gamma',\, X_1,\ldots,X_{L-1}\in V_n'\}\bigr)
       \quad \text{whenever }\ \gamma\in V_n'.
\end{align*}

If there is a legal chain of length $L$ between $\gamma$ and $\gamma'$ then
\[
       K_n^L(\gamma,\gamma')\ge c_{\min}^{2L}.
\]
\end{enumerate}
\end{proposition}

\begin{proof}
(i). The first assertion follows directly from \eqref{eq:K-n} and \eqref{eq:step-law}.
For the next assertion, let $\gamma \in V_n'$ i.e.,  $0\le \gamma \le n-m$.
Then for every $\mu\in S$, $\gamma +\mu\le n$.
Thus, the upper restriction on the intermediate points in the sum \eqref{eq:K-n}
for $K_n(\gamma, \gamma')$ is automatic. The endpoint restriction is satisfied because $\gamma'\in V_n$.
Therefore, every pair $(\mu,\mu')\in S\times S$ such that
$\mu-\mu'=\gamma'-\gamma$ contributes its full mass $c_\mu c_{\mu'}$, which proves \eqref{eq:Kn-one-step-interior}.

For the other assertion, observe that atleast one summand $c_\mu c_{\mu'}$ in \eqref{eq:K-n} is positive for some $\mu, \mu' \in S$ exactly when
$$
 \gamma+\mu=\gamma'+\mu'\le n.
$$
This is equivalent to, by Proposition~\ref{lem:edges}(ii), having a legal two-step:
$$\gamma\to n-\mu-\gamma\to\gamma'.$$

(ii). The expression for $r_n(\gamma)$ can be rewritten as
\begin{align*} 
 r_n(\gamma)
  =\sum_{\mu,\mu'\in S}c_\mu c_{\mu'}
       \mathbf1_{\{\gamma+\mu\le n\}}
       \mathbf1_{\{\gamma+\mu-\mu'\ge0\}}.
\end{align*}

To prove the upper estimates for $r_n(\gamma)$, we consider the following function $\psi$ on the finite set $S \times S$:
$$
\psi(\mu, \mu')=c_\mu c_{\mu'},\quad \text{for } (\mu, \mu')\in S\times S.
$$
The positivity of the coefficients $c_\mu$ and \eqref{eq:total-mass} guarantees that $\psi$ is a probability mass function. Let $\textbf{Q}$ be the associated probability measure. Setting $\mathcal{G}_\gamma=\{(\mu, \mu')\in S\times S:  \mu + \gamma \leq n, \ \gamma+\mu-\mu'\ge 0 \}$, we have
$$
r_n(\gamma) = \textbf{Q}(\mathcal{G}_\gamma).
$$
Now, if $\gamma\in V_n''$, then $\gamma\le n-m$ and $\gamma\ge w=m-m^-$. Then for $\mu, \mu' \in S$, 
$$\mu + \gamma \leq n- m + \mu \leq n \quad \text{as} \quad \mu \leq m,$$
and 
$$
\gamma + \mu -\mu' \ge \gamma + m^- -m = \gamma - w \ge 0.
$$
This shows that $(\mu, \mu') \in \mathcal{G}_\gamma$. So, $S\times S = \mathcal{G}_\gamma$ and $r_n(\gamma) = \textbf{Q}(S\times S)=1$.

If $\gamma\notin V_n'$, then there is some coordinate $\gamma_j$ of $\gamma$ such that
$\gamma_j>n_j-m_j$. Choose now $\mu\in S$ so that $\mu_j=m_j$. Then $\gamma+\mu\not\le n$ independently of $\mu'$ in $S$. For this fixed $\mu$, the set $\{\mu\} \times S$ is contained in $(S\times S) \setminus \mathcal{G}_\gamma.$ Thus,
$$
r_n(\gamma) =1-\textbf{Q}((S\times S) \setminus \mathcal{G}_\gamma) \leq 1- \textbf{Q}(\{\mu\} \times S) = 1- \sum_{\mu'\in S} c_\mu c_{\mu'} \leq 1-c_{\min},
$$
as $\sum_{\mu'\in S} c_{\mu'}=f(\one)=1$ and $c_{\mu'}\ge c_{\min}$.

If $\gamma\in V_n'\setminus V_n''$, then for some $j$, $\gamma_j<w_j=m_j-m_j^-$. Choose $\mu,\mu'\in S$ such that $\mu_j=m_j^-$ and $\mu_j'=m_j$. Then the $j$th coordinate of $\gamma+\mu-\mu'$ is negative. This implies that the pair
$(\mu, \mu') \in (S\times S) \setminus \mathcal{G}_\gamma$ and so,
$$
r_n(\gamma)=1-\textbf{Q}((S\times S) \setminus \mathcal{G}_\gamma)\leq 1-\textbf{Q}(\{(\mu, \mu')\}) =1-c_\mu c_{\mu'} \leq 1-c_{\min}^2.
$$

Finally, each row of $K_n$ contains non-negative entries whose sum is less than or equal to $1$ and so, $K_n$ is substochastic.

(iii). 
Fix $L\ge1$ and $\gamma,\gamma'\in V_n$. Set
$\gamma^{(0)}=\gamma$ and $\gamma^{(L)}=\gamma'$. Expanding the matrix product gives 
\begin{equation}\label{eq:Kn-power-expansion}
 K_n^L(\gamma,\gamma')
 =\sum_{\gamma^{(1)},\ldots,\gamma^{(L-1)}\in V_n}
      \prod_{j=1}^{L}K_n(\gamma^{(j-1)},\gamma^{(j)}).
\end{equation}
The same intermediate-point sum, with $K_n(x,y)$ replaced by
$p(y-x)$, is the probability of the corresponding unrestricted walk event in $V_n$. More precisely, independence of the increments gives
\begin{align}\label{eq:walk-path-expansion}
 &\mathbb{P}_\gamma\left(\{X_L=\gamma',\, X_1,\ldots,X_{L-1}\in V_n\}\right)
 = \sum_{\gamma^{(1)},\ldots,\gamma^{(L-1)}\in V_n}
       \prod_{j=1}^{L}p(\gamma^{(j)}-\gamma^{(j-1)}).
\end{align}
 By \eqref{eq:Kn-one-step-upper}, every factor in \eqref{eq:Kn-power-expansion} is bounded above by
the corresponding factor in \eqref{eq:walk-path-expansion}. All factors are non-negative and hence,
summing term by term yields:
$$
 K_n^L(\gamma,\gamma')
 \le\mathbb P_\gamma\left(\{X_L=\gamma',\, X_1,\ldots,X_{L-1}\in V_n\} \right).
$$

For the lower bound, assume additionally that $\gamma\in V_n'$.
As all the summands in \eqref{eq:Kn-power-expansion} are
non-negative, we may retain only the intermediate vertices in
$V_n'$:
\begin{align*}
 K_n^L(\gamma,\gamma')
 &\ge\sum_{\gamma^{(1)},\ldots,\gamma^{(L-1)}\in V_n'}
           \prod_{j=1}^{L}K_n(\gamma^{(j-1)},\gamma^{(j)})\\
 &=\sum_{\gamma^{(1)},\ldots,\gamma^{(L-1)}\in V_n'}
           \prod_{j=1}^{L}p(\gamma^{(j)}-\gamma^{(j-1)})\\
 &=\mathbb P_\gamma\left( \{X_L=\gamma',\, X_1,\ldots,X_{L-1}\in V_n' \}\right).
\end{align*}
The equality in the second line is justified factor-by-factor
using \eqref{eq:Kn-one-step-interior}: each starting vertex
$\gamma^{(j-1)}$ belongs to $V_n'$ (including
$\gamma^{(0)}=\gamma$), whereas each endpoint $\gamma^{(j)}$ belongs
to $V_n$ (including the terminal vertex
$\gamma^{(L)}=\gamma'$). This proves the lower bound for $K_n^L(\gamma, \gamma')$ as required. 

Finally, suppose that
$\gamma=\gamma^{(0)},\gamma^{(1)},\ldots,\gamma^{(L)}=\gamma'$
is a legal chain, i.e., for every $1\le j\le L$ there exist
$\mu^{(j)},\mu^{(j')}\in S$ such that
$$
 \gamma^{(j-1)}+\mu^{(j)}
     =\gamma^{(j)}+\mu^{(j')}\le n,
 \quad \gamma^{(j)}\in V_n.
$$
The pair $(\mu^{(j)},\mu^{(j')})$ contributes a term
$c_{\mu^{(j)}}c_{\mu^{(j')}}\ge c_{\min}^2$ to
$K_n(\gamma^{(j-1)},\gamma^{(j)})$, and therefore,
$$
 K_n(\gamma_{j-1},\gamma_j)\ge c_{\min}^2 \quad \text{for } \ 1\le j\le L.
$$
Retaining the single summand corresponding to this chain in the sum
\eqref{eq:Kn-power-expansion} we obtain
$$
 K_n^L(\gamma,\gamma')
 \ge \prod_{j=1}^{L}K_n(\gamma^{(j-1)},\gamma^{(j)}) \ge c_{\min}^{2L},
$$
as required. 
\end{proof}

The following theorem shows that for sufficiently large $n$ the components of the $G_n(f)$ inside $V_n^{\rm lay}$ are not the maximizing ones for $\|B^{(n)}\|$. They do not contribute in our asymptotic spectral analysis of the largest singular value and associated singular vector of $B^{(n)}$. 

\begin{theorem}\label{lem:layer-gap}
Let $n\ge 2R\one$. Then there exist $m_0\in\N$ and $p_0\in(0,1)$, depending only on $S$ and
$c_{\min}$, such that every component
$V_n^{(i)}\subset V_n^{\rm lay}$ of $G_n(f)$ satisfies
$$
 \|B_{(i)}\| \le (1-p_0)^{1/(2m_0)}, \quad \text{where } B_{(i)}= B|_{V_n^{(i)}}.
$$
\end{theorem}

\begin{proof}
Let us consider the probability mass function $p$ on $\Z^d$ as in \eqref{eq:step-law}.
Note that $p(0)\ge c_{\min}^2$, and $p(\gamma)\ge c_{\min}^2$ for every
$\gamma \in S-S$. Consider the $2d$ many vectors:
$$\pm(\lceil R \rceil +1)e_j \in H_f =\Z^d \quad \text{for } 1\leq j \leq d.
$$ 
Thus, they can be expressed as linear combination of elements of $S-S$ with integer coefficients. We choose and fix one
such representation for each of these finitely many vectors. We view each of these fixed linear combinations as a path 
starting from the origin with the associated elements of $S-S$ as steps counted with multiplicities given by the integer coefficients. By padding with the zero-step ($0\in S-S$) which has positive probability, all the paths can be
chosen to have the same length $m_0$ (say). The probability of having a walk following one of the 
prescribed paths in the list is at least
$\varepsilon_0 \bydef c_{\min}^{2m_0}$. Let
$$p_0 \bydef \min(\varepsilon_0,1/2)>0.$$

Fix $\gamma\in V_n^{\rm lay}$. Then there exists $1\leq j\le d$ such that either
$\gamma_j<R$ or $\gamma_j>n_j-R$. In the first case, if we start a walk from $\gamma$ to $\gamma' = \gamma - (\lceil R \rceil+1)e_j$ following the steps prescribed by the $m_0$ steps associated to the previously fixed integer linear combination representation of the vector $- (\lceil R \rceil+1)e_j$ by elements of $S-S$, then $\gamma' \notin \N_0^d$. In the second case, if we do a similar walk from $\gamma$ to $\gamma'' = \gamma +(\lceil R \rceil + 1)e_j$ with $m_0$ steps associated to the fixed integer linear combination representation of the vector $(\lceil R \rceil +1)e_j$, then $j$-th component of $\gamma''$ becomes greater than $n_j$ and so, $\gamma'' \notin V_n$.
Thus, the probability of having a random walk starting at $\gamma$ such that $X_{m_0} \notin V_n$ is at least $p_0$, that is, 
$$
 \mathbb P_\gamma(\{X_{m_0}\notin V_n\})\ge p_0.
$$
Note that for the calculation of the above probability we are only concerned about an exit from $V_n$ at the $m_0$-th step and we do not need the intermediate steps to be legal.

Now fix a graph component $V_n^{(i)}\subset V_n^{\rm lay}$.
The matrix $K_n|_{V_n^{(i)}}=B_{(i)}^2$ is non-negative,
substochastic and symmetric. 
For the integer $m_0 \in \N$ as above, expanding a product into paths and using the upper estimates,
$K_n(\gamma, \gamma')\le p(\gamma-\gamma')$, we get as in Proposition~\ref{prop:killed-kernel}(iii)
$$
 (K_n|_{V_n^{(i)}})^{m_0}(\gamma,\eta)
 \le\mathbb P_\gamma \left( \{X_{m_0} =\eta, \ X_1,\ldots,X_{m_0-1}\in V^{(i)} \} \right), \quad \text{for } \gamma, \eta \in V_n^{(i)},
$$
and therefore, for $\gamma \in V_n^{(i)}$,
\begin{align*}
    \sum_{\eta \in V_n^{(i)}}(K_n|_{V_n^{(i)}})^{m_0}(\gamma,\eta)
 &\le\mathbb P_\gamma \left( \{X_1,\ldots,X_{m_0-1}, X_{m_0}\in V^{(i)} \}\right)\\
 &\le 1- \mathbb P_\gamma( \{X_{m_0}\notin V_n \}) \\
 & \le 1-p_0.
\end{align*}
 This shows that the maximum of row-sums of the real symmetric entrywise positive matrix $(K_n|_{V_n^{(i)}})^{m_0}$ is less than or equal to $1-p_0$. Hence, the spectral radius $\rho((K_n|_{V_n^{(i)}})^{m_0}) \le 1-p_0$. Again, $K_n|_{V_n^{(i)}}$ being real symmetric matrix, $$\rho((K_n|_{V_n^{(i)}})^{m_0}) = (\rho(K_n|_{V_n^{(i)}}))^{m_0}.$$ Thus, 
 $$
 \|B_{(i)}\| =\|K_n|_{V_n^{(i)}}\|^{1/2} = \rho((K_n|_{V_n^{(i)}})^{1/2} \leq (1-p_0)^{1/(2m_0)} < 1.
 $$
\end{proof}

In the preceding section we observed that for sufficiently large $n$, there is a unique component of $V_n$ intersecting $V_n^{\rm bulk}$. Theorem~\ref{lem:layer-gap} gives a positive constant $\vartheta = (1-p_0)^{1/(2m_0)} < 1$, independent of $n$, such that for every component $V_n^{(i)}$ entirely in $V_n^{\rm lay}$ the associated block $B_{(i)}$ of $B^{(n)}$ has norm at most $\vartheta$. This implies that every component inside $V_n^{\rm lay}$ is no longer a maximizing one. We also know that $\sigma_n \to \|f\|_\infty=1$ as $ \min n \to \infty$.
Consequently, we can choose and fix a positive integer $N_\vartheta$ such that 
\begin{align}\label{eq:Ntheta}
\sigma_n>\vartheta \quad \text{for} \ n\in \N_0^d \ \text{with} \ \min n \geq N_\vartheta.
\end{align}

We now show that there is exactly one maximizing component. Since the diagonal block of $B_n$ corresponding to the maximizing component is a real symmetric and entrywise positive matrix, we use the Perron-Frobenius theorem \cite[Theorem~8.4.4]{Horn-Johnson} to extract information about the Takagi vector associated to its leading singular value.
 
\begin{theorem}\label{prop:extremal-perron}
Let $n\ge \max \{2R\one, N_\vartheta \one \}$. Then there is exactly on component $V_n^{\rm max}$ of $G_n(f)$ such that $$\|B^{(n)}\| = \sigma_n = \|B^{(n)}|_{V_n^{\rm max}}\|.$$
The leading singular value $\sigma_n$ of $B^{(n)}$ is simple, and the unique normalized positive Takagi vector $b=(b_\gamma)_{\gamma\in V_n}$ associated to the extremal denominator satisfies
\begin{align} \label{eq:unique-Takagi}
     B^{(n)}b=\sigma_n b, \quad K_nb=\sigma_n^2b,
\end{align}
and
\begin{align} \label{eq:positive-perron}
   b_\gamma>0\quad \text{for }\gamma\in V_n^{\rm max}, \quad b_\gamma=0\quad \text{for } \gamma\notin V_n^{\rm max}.
\end{align}
Every normalized Takagi vector for the positive values differs from $b$ by at most a sign. Moreover, when $ \min n \ge \max \{ A+m_S + \lceil \Delta_S \rceil, 2R, N_\vartheta\}$,
$$
\operatorname{ord}_0 q_n^* \leq Ad \quad \text{and} \quad \operatorname{deg} q_n \geq |n|_1 - Ad. 
$$
\end{theorem}
\begin{proof}
Let us take $n \ge \max \{2R\one, N_\vartheta \one \}$. Then by Theorem~\ref{lem:layer-gap}, for every component $V_n^{(i)}$ entirely in $V_n^{\rm lay}$, the associated block $B_{(i)}$ of $B^{(n)}$ has norm at most $\vartheta$. From the discussion preceding the statement of this theorem, $\vartheta < \sigma_n$.
Therefore, each maximizing component of $G_n(f)$ must intersect $V_n^{\rm bulk}$. But we know from Proposition~\ref{lem:unique-bulk} that there is a unique component of $G_n(f)$ meeting $V_n^{\rm bulk}$. Hence, there is exactly one maximizing component $V_n^{\rm max}$ of $G_n(f)$ and
$$
\|B^{(n)}\| = \sigma_n = \|B^{(n)}|_{V_n^{\rm max}}\|.
$$
Again, Proposition~\ref{lem:unique-bulk} tells us that the any two vertices of the component $V_n^{\rm max}$ are joined by an even-path. Each even-step in the graph $G_n(f)$ corresponds to a
positive entry of $K_n$ by Proposition~\ref{prop:killed-kernel}(i). So, $K_n|_{V_n^{\rm max}}$ is an
irreducible matrix. Each vertex $\gamma$ of $V_n^{\rm max}$ has some graph neighbour $\delta=n-\mu-\gamma$ for some $\mu\in S$ (as
the component contains $V_n^{\rm bulk}$ and is not isolated). Therefore, in the summation \eqref{eq:K-n} for $K_n(\gamma,\gamma)$, the pair $(\mu, \mu)$ contributes as $c_\mu^2>0$. Thus, all diagonal
entries of $K_n|_{V_n^{\rm max}} =( B^{(n)}|_{V_n^{\rm max}})^2$ are positive and the matrix is primitive. Consequently, $B^{(n)}|_{V_n^{\rm max}}$ is primitive. 

Therefore, by Perron-Frobenius theorem, the Perron root $\rho(B^{(n)}|_{V_n^{\rm max}})=\sigma_n$ is simple (i.e., strictly larger than all its other eigenvalues), and its Perron vector has strictly positive entries. We extend that Perron vector by zero to $V_n$ and normalize it. Let us call this vector as $b$. Then the block structure of $B^{(n)}$ and the relation $K_n = B^{(n)2}$ imply that $b$ satisfies \eqref{eq:unique-Takagi} and \eqref{eq:positive-perron}.

If $b'$ is any normalized top Takagi vector for $B^{(n)}$, then $B^{(n)}b' = \sigma_n \overline{b'}$. Therefore,
$K_n b' = \sigma_n^2 b'$. But $\sigma_n^2$ is a simple eigenvalue of $K_n$ and the associated eigenspace is spanned by $b$. Thus, $b'= \lambda b$ for some unimodular complex scalar $\lambda$. Again,
$$
B^{(n)} (\lambda b) = \sigma_n \overline{\lambda b}  \ \Longrightarrow  \ \lambda = \overline{\lambda}.
$$
Therefore, $\lambda = \pm 1$ i.e., $b'=\pm b$. This proves uniqueness of the top Takagi vector up to sign.

Finally, when $ \min n \ge \max \{ A+m_S + \lceil \Delta_S \rceil, 2R, N_\vartheta\}$, by Proposition~\ref{lem:unique-bulk}, $A\one \in V_n^{\rm max}$. So, $b_{A\one}>0$ and $\operatorname{ord}_0 q_n^* \leq Ad$. Since $q_n = C_n(q_n^*)$, we get 
$$\operatorname{deg} q_n = |n|_1 -\operatorname{ord}_0 q_n^* \ge |n|_1 - Ad.$$
\end{proof}
\begin{remark}
   It is now transparent that the non-uniqueness in Theorem~\ref{th:counter} comes from the fact that the extremal block of $B^{(n)}$ is the adjacency matrix of a bipartite graph (i.e., it contains no odd-cycles), so that $-\sigma_n$ is an eigenvalue together with $\sigma_n$. However, in Theorem~\ref{prop:extremal-perron}, where an odd closed walk (as described in Proposition~\ref{lem:unique-bulk}) excludes this by making $B^{(n)}$ and $B^{(n)2}$ both primitive.
\end{remark}

\begin{remark}
The theorem above in particular implies that the origin may not be in the maximizing component $V_n^{\rm max}$ and so, the extremal denominator $q_n^*$ can vanish at the origin. However, $q_n^*(0)\ne0$ if and only if we can reach to a vertex $\gamma \ge R\one$ from the origin by a path whose each single-step is an element of $(S-S)\setminus \{0\}$. 
\end{remark}

\subsection{Asymptotic behaviour of the top singular value and the Takagi vector}
For $j=1,\ldots, d$, consider the coordinate multipliers $S_j\bydef M_{z_j}$ on the Hardy space $H^2(\D^d)$ and the monomial shifts 
$$S^\mu \bydef S_1^{\mu_1}\cdots S_d^{\mu_d}=M_{z^\mu} \quad  \text{for } \mu \in \N_0^d.$$
Every $S^\mu$ is an isometry, and for our polynomial symbol $f$ we have
\[
       M_f=f(S) \bydef \sum_{\mu\in S}c_\mu S^\mu. 
\]
In function theoretic notation, the truncated Toeplitz matrix $T_n$ associated to the polynomial symbol $f$ is the non-negative weighted sum of truncated coordinate shifts: 
\begin{align} \label{eq:Shifts-sum}
    T_n (\varphi)  = \cP_n f(S)|_{\C_n[z]} (\varphi) = \sum_{\mu\in S} c_\mu \cP_n S^\mu (\varphi), \quad \varphi \in \C_n[z].
\end{align}

The next result illustrates the growth of the top singular value $\sigma_n$ of $B^{(n)}$ along the diagonal sequence $n=k\one$, $k\in \N$. It will be crucial for our subsequent analysis of the extremal denominator. Nevertheless, it is of independent interest in the Takagi-Pfister scheme for polynomial symbol with positive coefficients; compare with the exact value $\sigma_{(k, k)}=\cos \frac{\pi}{2(k+1)}$ in Theorem~\ref{th:counter}.
\begin{proposition}\label{cor:sigma-gap} 
Let $n=n(k)=k\one \in \N_0^d$. Then there is a positive constant
$$
       C_S=\frac{\pi^2}{2}\sum_{\mu\in S}c_\mu|\mu|_2^2
$$
such that, for $n= k\one \geq (2m_S-2) \one$,
$$
1-\frac{C_S}{k^2}\le\sigma_n\le1, \quad \text{and} \quad 1-\sigma_n^2\le\frac{2C_S}{k^2}.
$$
\end{proposition}

\begin{proof}
Let $n=k\one$. We know that $\sigma_n=\|T_n\|\le \|f\|_\infty=1$. Consider the scalars:
$$
 s_k(j) \bydef \sqrt{\frac2{k+2}}\sin\frac{\pi(j+1)}{k+2}, \quad \text{for } 0\le j\le k,
$$
and $s_k(j) \bydef 0$ for integers $j>k$. For each $\gamma=(\gamma_1,\ldots, \gamma_d) \in V_n$, set
$v_\gamma \bydef \prod_{j=1}^d s_k{(\gamma_j)}.$

\noindent Note that $$\sum_{j=0}^{k} |s_k(j)|^2 =\frac2{k+2} \sum_{j=0}^{k}\sin^2(\pi (j+1)/(k+2))=1.$$
Then the vector $v=(v_\gamma)_{\gamma \in V_n}$ in $\C^{|V_n|}$ is a unit vector and the associated polynomial
$$
q(z) = \sum_{\gamma\in V_n} v_\gamma z^\gamma = \sum_{\gamma\in V_n} \prod_{j=1}^d s_k(\gamma_j) z_j^{\gamma_j} = \prod_{j=1}^d \tilde{q}(z_j) \in \C_n[z],
$$
where $\tilde{q}(z_j)$ is the one-variable polynomial $\sum_{r=0}^k s_k(r) z_j^r$ for $1\leq j \leq d$.

Since all the entries of the matrix $T_n$ and the coefficients of the polynomial $q$ are non-negative with $\|q\|_2 =1$, using \eqref{eq:Shifts-sum} we have 
\begin{align} \label{eq:gap-estimate}
 \sigma_n\ge\langle T_n q, q\rangle_{H^2(\D^d)} =\sum_{\mu\in S}c_\mu \langle \cP_nS^\mu q, q\rangle_{H^2(\D^d)} &= \sum_{\mu\in S}c_\mu  \prod_{j=1}^d\langle  S_j^{\mu_j}\tilde{q}(z_j), \tilde{q}(z_j)\rangle_{H^2(\D^d)}. 
\end{align}
The penultimate step of the above equation is obtained by viewing $q$ as $d$-fold tensor product of $\tilde{q}$ and the standard properties of the inner product in $H^2(\D^d)$. Again, for $1\le j \le d$,
\begin{align*}
    \langle S_j^{\mu_j }\tilde{q}(z_j), \tilde{q}(z_j)\rangle_{H^2(\D^d)}  = \langle z_j^{\mu_j} \tilde{q}(z_j), \tilde{q}(z_j)\rangle_{H^2(\D^d)} &= \sum_{r, \ell=0}^k s_k(r) s_k(\ell) \langle z_j^{\mu_j + r}, z_j^{\ell} \rangle_{H^2(\D^d)} \\
    &= \frac2{k+2}\sum_{r=0}^{k-\mu_j} \sin\frac{\pi(r+\mu_j+1)}{k+2} \sin\frac{\pi(r+1)}{k+2} 
\end{align*}

For each fixed integer $\mu_j\ge0$, a one-variable trigonometric identity
gives
\begin{equation}\label{eq:sine-shift-expanded}
 \frac2{k+2}\sum_{r=0}^{k-\mu_j}
 \sin\frac{\pi(r+\mu_j+1)}{k+2}
\  \sin\frac{\pi(r+1)}{k+2}
 \ \ge\ \cos\frac{\pi\mu_j}{k+2} \ge 0,
\end{equation}
when $k \ge 2m_S -2$ with $m_S=|m|_\infty$ and $m =\max S$ (componentwise). For such $k$, clearly, $k \geq 2\mu_j -2$. To verify the above inequality, extend the
sum to $r=0,\ldots,k$. But the added terms $r=(k-\mu_j +1), \ldots, k$ have
$\sin(\pi(r+\mu_j +1)/(k+2)) \le 0$ and $\sin(\pi(r+1)/(k+2))\ge 0$. Thus, the extended sum is not larger than the original sum. Product-to-sum formula and equating the real parts of the identity $\sum_{r=1}^{k+1}e^{2\pi ir/(k+2)} e^{\pi i \mu_j/(k+2)}=- e^{\pi i \mu_j/(k+2)}$ yield the extended
sum as $((k+2)/2)\cos(\pi\mu_j/(k+2))$ proving
\eqref{eq:sine-shift-expanded}.

Therefore, for $k\ge 2m_S-2$, 
\begin{align} \label{eq:prod-ineq}
  \prod_{j=1}^d\langle S_j^{\mu_j} \tilde{q}(z_j),\tilde{q}(z_j) \rangle
       \ge\prod_{j=1}^d\cos\frac{\pi\mu_j}{k+2}. 
\end{align}
For any $k \ge 2m_S-2$, the term $\cos\frac{\pi\mu_j}{k+2}$ is non-negative for each $j$. Using the inequalities:

\noindent $\prod_j(1-a_j)\ge 1-\sum_ja_j$ for $0\le a_j\le1$ and $1-\cos t\le t^2/2$, we obtain
\begin{align} \label{eq:cosine-estimate}
   \prod_{j=1}^d\cos\frac{\pi\mu_j}{k+2} \ge 1-\frac{\pi^2|\mu|_2^2}{2(k+2)^2}. 
\end{align}
Combining \eqref{eq:gap-estimate}, \eqref{eq:prod-ineq} and \eqref{eq:cosine-estimate}, we have
$$
\sigma_n \ge \sum_{\mu \in S } c_\mu \left(1-\frac{\pi^2|\mu|_2^2}{2(k+2)^2}\right)
$$
Since $\sum_{\mu\in S} c_\mu=1$, setting $C_S=(\pi^2/2)\sum_{\mu\in S} c_\mu|\mu|_2^2$, we get
$$
1-C_S/k^2 \leq 1-C_S/(k+2)^2 \leq \sigma_n \leq 1,
$$
and thereby,
$1-\sigma_n^2=(1-\sigma_n)(1+\sigma_n)\le 2C_S/k^2$ whenever $n=k\one \ge (2m_S-2)\one$. 
\end{proof}

The next lemma shows the top Takagi vector of $B^{(n)}$ dominates the vectors obtained by applying $K_n$ recursively. In particular, we obtain lower bounds for entries of the Takagi vector associated to certain region of $V_n$.

\begin{lemma}\label{lem:domination}
Let $n\ge \max \{2R\one, N_\vartheta \one \}$. Let $b$ be the vector as in Theorem~\ref{prop:extremal-perron}.
Then for every $L \in \N$, the following holds entrywise:
$$
b=\sigma_n^{-2L}K_n^Lb\ge K_n^Lb.
$$
 In particular, if $\gamma\in V_n'$, then
\begin{align}\label{eq:domination}
 b_\gamma\ge
 \sum_{\gamma' \in V_n}
 \mathbb P_\gamma \left( \{X_L=\gamma',\ X_1,\ldots,X_{L-1}\in V_n' \} \right) \ b_{\gamma'}.
\end{align}
Moreover, if there is a legal chain of length $L$ from $\gamma$ to $\gamma'$, then
$$
       b_\gamma\ge c_{\min}^{2L}b_{\gamma'}.
$$
\end{lemma}

\begin{proof}
Let $n\ge \max \{2R\one, N_\vartheta \one \}$. From Theorem~\ref{prop:extremal-perron} we have
$K_nb=\sigma_n^2b$ and $b\ge0$. Iterating this equality we get
$K_n^Lb=\sigma_n^{2L}b$ and so,
$$
 b=\sigma_n^{-2L}K_n^Lb.
$$
Because $0<\sigma_n\le1$ and $K_n^Lb$ is entrywise non-negative,
we have $b\ge K_n^Lb$. Evaluating its $\gamma$-th coordinate yields:
$$
 b_\gamma\ge\sum_{\gamma'\in V_n}K_n^L(\gamma,\gamma')b_{\gamma'}.
$$
The lower bound for $K_n^L(\gamma,\gamma')$ as in Proposition~\ref{prop:killed-kernel}(iii)
proves \eqref{eq:domination} for $\gamma\in V_n'$. Moreover, if
there is a legal chain from $\gamma$ to $\gamma'$, retain the
single term associated to $\gamma'$ in the above some and use 
$K_n^L(\gamma,\gamma')\ge c_{\min}^{2L}$ as obtained in Proposition~\ref{prop:killed-kernel}(iii) to show $b_\gamma \ge c_{\min}^{2L} b_{\gamma'}$.
\end{proof}

\subsection{Concentration by monomial shift operators}\label{subsec:elementary-concentration}
The purpose of this subsection is to show that the mass of the extremal denominator
$q_n^*$ as obtained in Theorem~\ref{prop:extremal-perron} cannot concentrate near the boundary of the box $V_n$.
The proof is entirely operator-theoretic: near-extremality for the
compression $T_n$ forces the different monomial translates of $q_n^*$
to be close in $H^2(\D^d)$.  The lattice hypothesis then transfers
this control to the coordinate shifts, and elementary telescoping
controls the coefficients near the coordinate walls.


We shall need the following identity related to the monomial shifts. For any $h \in H^2(\D^d)$, one has
\begin{equation}\label{eq:shift-variance}
 \|h\|_2^2-\|f(S)h\|_2^2
 =\frac12\sum_{\mu,\nu\in S}c_\mu c_\nu
       \|(S^\mu-S^\nu)h\|_2^2.
\end{equation}
 Indeed, since $S^\mu$ is an isometry, expanding the squares on the right and utilizing $\sum_{\mu\in S} c_\mu=1$, we observe that the cross term is
$\|\sum c_\mu S^\mu h\|_2^2=\|f(S)h\|_2^2$.

Let $k\in \N$. For an integer $1\le r\le\lfloor k/2\rfloor$, let
\[
 \Lambda_r \bydef \{\gamma \in V_n:\ \gamma_j<r\ \text{or}\ \gamma_j>k-r
                         \text{ for some }j\}.
\]

\begin{lemma}\label{lem:deep-mass}
Let $n=n(k)=k\one \ge \max \{2R\one, N_\vartheta \one \}$ and let $b\in \C^{|V_n|}$ be the entrywise non-negative the normalized vector associated to the normalized extremal denominator $q_n^*$.
Then there are constants $C_0,C_1>0$, depending only on $f$, such that the following are true.
\begin{enumerate}
\item[(i)] For every $1\le j \le d$,
$$
  \|(I-S_j)q_n^*\|_{H^2(\D^d)}^2 \le\frac{C_0}{k^2}.
$$
\item[(ii)] For $1\le r\le\lfloor k/2\rfloor$,
$$
  \sum_{\gamma \in\Lambda_r}b_\gamma^2\le C_1\frac{r^2}{k^2}.
$$
\end{enumerate}
\end{lemma}

\begin{proof}
(i). We have $\|q_n^*\|_{H^2(\D^d)}=1$. Also, the polynomial $q_n^*$ satisfies:
$T_nq_n^*=\sigma_n C_nq_n^*$. As $C_n$ is an antilinear isometry on $\C_n[z]$,
$\|T_nq_n^*\|_2=\sigma_n$. Since $T_n=\cP_nf(S)|_{\C_n[z]}$,
$$\|f(S)q_n^*\|_2\ge\sigma_n.$$ 
Applying \eqref{eq:shift-variance} to $h=q_n^*$ and utilizing Proposition~\ref{cor:sigma-gap}, we get
\begin{equation*} 
 \frac12\sum_{\mu,\nu\in S}c_\mu c_\nu
    \|(S^\mu-S^\nu)q_n^*\|_2^2
 \le1-\sigma_n^2\le\frac{2C_S}{k^2}.
\end{equation*}
Each summand in LHS of the equation above is non-negative. Consequently, for any
$\mu,\nu\in S$,
\begin{equation}\label{eq:shift-pair-bound}
 \|(S^\mu-S^\nu)q_n^*\|_2^2
  \le\frac{4C_S}{c_\mu c_\nu k^2}
  \le\frac{4C_S}{c_{\min}^2k^2}.
\end{equation}
The assumption
$H_f=\langle S-S\rangle=\Z^d$ implies that, for each $1 \le j\leq d$,
we can fix pairs $\mu^{(j,\ell)},\nu^{(j,\ell)}\in S$ with $1\le\ell\le \alpha_j$ such that the standard unit vectors can be represented as
$$
 e_j=\sum_{\ell=1}^{\alpha_j}(\mu^{(j,\ell)}-\nu^{(j,\ell)}).
$$
Clearly, the integer $\alpha_j$ depends only on $S$. Put
$h_{j,0}=0$ and
$h_{j,\ell}=\sum_{r=1}^\ell(\mu^{(j,r)}-\nu^{(j,r)})$,
so that $h_{j,\alpha_j}=e_j$.
Choose a multi-index $\beta^{(j)}\in\N_0^d$ large enough so that
$$
 \beta^{(j)}+h_{j,\ell-1}-\nu^{(j,\ell)}\in\N_0^d \quad \text{for } 1\le\ell\le \alpha_j.
$$
Then the following is an polynomial identity holds:
\begin{align}
 z^{\beta^{(j)}}(z_j-1) &=\sum_{\ell=1}^{\alpha_j}
      \left(z^{\beta^{(j)}+h_{j,\ell}} -z^{\beta^{(j)}+h_{j,\ell-1}}\right)\notag\\
    &=\sum_{\ell=1}^{\alpha_j}
      z^{\beta^{(j)}+h_{j,\ell-1}-\nu^{(j,\ell)}}
          \left(z^{\mu^{(j,\ell)}}-z^{\nu^{(j,\ell)}} \right).
       \label{eq:shift-polynomial-telescope}
\end{align}
Note that all the prefactor exponents are non-negative by the choice of $\beta^{(j)}$. Replacing the monomials in \eqref{eq:shift-polynomial-telescope} by the corresponding commuting shift operators, and applying the
result to the polynomial $q_n^*$, we obtain
\begin{align*}
 \|(S_j-I)q_n^*\|_2
 =\|S^{\beta^{(j)}}(S_j-I)q_n^*\|_2 \le\sum_{\ell=1}^{\alpha_j}
      \|(S^{\mu^{(j,\ell)}}-S^{\nu^{(j,\ell)}})q_n^*\|_2.
\end{align*}
The first equality comes from the fact that the monomial shifts are isometries.
By the Cauchy-Schwarz inequality and \eqref{eq:shift-pair-bound}, we have
$$
 \|(I-S_j)q_n^*\|_2^2 \le \alpha_j\sum_{\ell=1}^{\alpha_j}
    \|(S^{\mu^{(j,\ell)}}-S^{\nu^{(j,\ell)}})q_n^*\|_2^2
 \le \frac{4C_S \alpha_j^2}{c_{\min}^2k^2}.
$$
Setting
$$
 C_0=\frac{4C_S}{c_{\min}^2}\max_{1\le j\le d} \alpha_j^2
$$
which clearly depends only on $f$, we obtain (i).

(ii). Let $1\le r\le\lfloor k/2\rfloor$.
Fix \(j\in\{1,\ldots,d\}\), and let $I_j=\{1,\ldots,d\}\setminus\{j\}.$
For each fixed $d-1$ tuple
$$
a=(a_\ell)_{\ell\in I_j} \in \{0, \ldots, k\}^{I_j},
$$
consider the one-dimensional line parallel to the $j$-th coordinate axis given by 
$$
\{ x^{(j)}(a,t) \bydef (\gamma_1, \ldots, \gamma_d) \in \Z^d : \gamma_\ell = a_\ell \ \text{ for }  \ \ell \in I_j \text{ and } \gamma_j =t \}.
$$
Define
$$
v_a(t) \bydef  \tilde b \left(x^{(j)}(a,t)\right), \quad t\in\mathbb Z,
$$
where $\tilde b$ denotes the extension of $b$ by zero outside $V_n$. In particular,
$$
v_a(-1)=v_a(k+1)=0.
$$

We first estimate the mass of $\tilde b$ near the lower endpoint of this line.
For $0\le t<r$, telescoping gives
$$
v_a(t)=\sum_{s=0}^{t} \left(v_a(s)-v_a(s-1)\right).
$$
By the Cauchy-Schwarz inequality,
\begin{align*}
|v_a(t)|^2 &\le (t+1)\sum_{s=0}^{t} |v_a(s)-v_a(s-1)|^2
\le r\sum_{s\in\mathbb Z} |v_a(s)-v_a(s-1)|^2.
\end{align*}
Summing over \(t=0,\ldots,r-1\), we obtain
\begin{align*} 
\sum_{t=0}^{r-1}|v_a(t)|^2
\le r^2\sum_{s\in\mathbb Z}
       |v_a(s)-v_a(s-1)|^2.
\end{align*}
Similarly, using \(v_a(k+1)=0\), for \(k-r<t\le k\) we have
\begin{align*} 
    v_a(t) =-\sum_{s=t+1}^{k+1} (v_a(s)-v_a(s-1)).
\end{align*}
Again application of the Cauchy-Schwarz inequality yields
$$
|v_a(t)|^2
\le r\sum_{s\in\mathbb Z}
       |v_a(s)-v_a(s-1)|^2.
$$
Consequently,
\begin{align*}  
\sum_{t=k-r+1}^{k}|v_a(t)|^2
\le r^2\sum_{s\in\mathbb Z}
       |v_a(s)-v_a(s-1)|^2.
\end{align*}

We now sum these estimates over all $a\in\{0,\ldots,k\}^{I_j}$. Since the corresponding
one-dimensional lines partition the box $V_n$, and since
$$
\|(I-S_j)q_n^*\|_2^2 = \sum_{\gamma \in\mathbb Z^d} | \tilde b(\gamma +e_j)- \tilde b(\gamma)|^2,
$$
we obtain
$$
\sum_{\substack{\gamma \in V_n\\\gamma_j<r}}b_\gamma^2 \le r^2 \|(I-S_j)q_n^*\|_2^2,
\quad \text{and} \quad 
\sum_{\substack{\gamma \in V_n\\ \gamma_j>k-r}}b_\gamma^2
\le r^2 \|(I-S_j)q_n^*\|_2^2.
$$
Thus, for each $j=1,\ldots,d$,
\begin{align*} 
\sum_{\substack{\gamma \in V_n\\ \gamma_j<r\ \text{or}\ \gamma_j>k-r}} b_\gamma^2
\le 2r^2 \|(I-S_j)q_n^*\|_2^2.
\end{align*}
Finally, from definition of $\Lambda_r$, using the above union bound (a point belonging to more than one
coordinate strip may be counted more than once), we get
\begin{align*}
\sum_{\gamma \in\Lambda_r}b_\gamma^2 &\le \sum_{j=1}^{d}
\sum_{\substack{\gamma \in V_n\\ \gamma_j<r\ \text{or}\ \gamma_j>k-r}}
b_\gamma^2  \, \le \,  2r^2\sum_{j=1}^{d} \|(I-S_j)q_n^*\|_2^2.
\end{align*}
By part~(i), $\|(I-S_j)q_n^*\|_2^2 \le C_0/k^2$ for every $1\le j \le d$ and, therefore,
$$
\sum_{\gamma \in\Lambda_r}b_\gamma^2 \le \frac{C_1r^2}{k^2}, \quad \text{where } C_1= 2dC_0.
$$
This completes the proof of~(ii).
\end{proof}
\begin{remark}
The lemma above shows that all monomial translates $S^\mu q_n^*$, $\mu\in S$, are $O(k^{-1})$-close in norm. In terms of the coefficients, if $\gamma' =\mu-\nu$ and $b$ is extended by zero to $\Z^d$, then
$$
 \|(S^\mu-S^\nu)q_n^*\|_2^2
   =\sum_{\gamma \in\Z^d}(b_{\gamma+\gamma'}-b_\gamma)^2.
$$
\end{remark}

Let us choose and fix a positive real number $\epsilon \in (0, 1/8)$ such that the positive constant $C_1$ as in Lemma~\ref{lem:deep-mass} satisfying $C_1 \epsilon^2 < 1/4$. Thus, $\epsilon$ depends only on the symbol $f$. Let $r_k \bydef \lceil \epsilon k\rceil$ for $k\in \N$. Since $r_k/k \to \epsilon$, there exists $N_\epsilon \in \N$ such $C_1\frac{r_k^2}{k^2} < 1/4$ for every $k \ge N_\epsilon$. We consider the region complementary to $\Lambda_{r_k}$:
$$
 \Omega_k \bydef \{\gamma \in V_n : r_k\le \gamma_j\le k-r_k, \ j=1,\ldots,d\}.
$$
We have the following mass concentration phenomena for the normalized non-negative Takagi vectors for sufficiently large $n$.
\begin{proposition} \label{prop:Omega_k-bound}
Let $n=n(k)=k\one \ge \max\{2R\one, N_\vartheta \one, N_\epsilon \one \}$. With the fixed $\epsilon \in (0, 1/8)$ as before, we then have 
$$
  \sum_{\gamma \in\Omega_k}b_\gamma^2\ge\frac34, \quad \text{and} \quad 
  \sum_{\gamma \in\Omega_k}b_\gamma \ge\frac34.
$$
\end{proposition}

\begin{proof}
With $n \in \N_0^d$ as in the statement, the bound in Lemma~\ref{lem:deep-mass}~(ii) gives
$$
 \sum_{\gamma \notin \Omega_k} b_\gamma^2 =\sum_{\gamma \in \Lambda_{r_k}} b_\gamma^2 \le C_1\frac{r_k^2}{k^2} \le \frac14.
$$
It follows from $\|b\|_2=1$ that
$\sum_{\gamma \in \Omega_k}b_\gamma^2\ge3/4$.

Finally, recall that $\|b\|_2=1$ and the entries of $b$ are non-negative. In fact, the entries of $b$ associated to the indices in the maximizing component $V_n^{\rm max}$ are positive and the remaining entries are zero. Therefore,
$$0\le b_\gamma^2 \le b_\gamma \le1 \quad \text{for every} \ \gamma \in V_n.$$
Thus,
$$
 \sum_{\gamma \in\Omega_k}b_\gamma \ge \sum_{\gamma \in\Omega_k}b_\gamma^2\ge\frac34.
$$
This completes the proof.
\end{proof}

\subsection{An estimate near the origin inside a box}
We now return to the random walk associated to the polynomial symbol $f$ illustrated in Subsection~\ref{subsec:random-walk} following the symmetric probability law $p$ on $\Z^d$:
$$
 p(\gamma)=\sum_{\mu-\mu'=\gamma, \  \mu, \mu'\in S}c_\mu c_{\mu'}.
$$
We have the random walk $(X_j)_{j\ge 1}$ with i.i.d. increment random vectors $(\xi_j)_{j\ge 1}$ i.e.,
$\xi_j = X_j - X_{j-1}$ with a starting point $X_0 = \gamma$ with its law by $\mathbb P_\gamma$. We observed that the covariance matrix:
\begin{equation*} 
 \Sigma=\mathbb E(\xi_j\xi_j^{\mathsf{T}}) =\sum_{g\in S-S}p(g)gg^{\mathsf{T}},
\end{equation*}
is positive definite. 

\smallskip

\noindent \textbf{Polygonal rescaling of the random walk:} Utilizing the above random walk, for each positive integer $L$, we construct a continuous path $W^{(L)}\in C([0,1];\R^d)$ as described in \eqref{eq:brownian-rescaling} in Subsection~\ref{subsec:prob-th-objects}.
Thus, $W^{(L)}$ is the walk seen relative to its starting point, with space divided by $L$ and time divided by $L^2$.
The law of $W^{(L)}$ does not depend on the starting point $\gamma$.

Therefore, the Donsker invariance principle (Theorem~\ref{thm:Donsker}) gives
\begin{equation*} 
 W^{(L)}\ \Rightarrow\ W,
\end{equation*}
where $W=(W_t)_{0\le t\le1}$ is Brownian motion with covariance
matrix $\Sigma$. By Theorem~\ref{thm:Portmanteau}, for every
open set $\mathcal U\subset C([0,1],\R^d)$, we have
\begin{equation}\label{eq:brownian-portmanteau}
 \liminf_{K\to\infty}
  \mathbb P \left( \{W^{(K)}\in\mathcal U\} \right)
 \ge\mathbb P \left(\{W\in\mathcal U\}\right).
\end{equation}
Our application will use only open balls in the
uniform norm, consisting of paths close to a prescribed straight
line. This makes the transition from the discrete walk to $W$
completely explicit.

Let $L_k=k-m_S$, so $(0,L_k)^d\cap\Z^d\subset V_n'$.  Fix
$0<\delta<1/4$ and set
\begin{align}\label{eq:Tdelta}
 \mathcal{T}_{\delta, k} \bydef \{\gamma \in\Z^d:\delta L_k \le \gamma_j<2\delta L_k, \ j=1,\ldots,d\}.
\end{align}
For $r_k=\lceil \epsilon k\rceil$, recall the definition of $\Omega_k$:
$$
 \Omega_k=\{\gamma \in V_n:r_k\le \gamma_j\le k-r_k, \ j=1,\ldots,d\}.
$$

To prove Theorem~\ref{th:subclass conv} the following estimation will be crucial. It illustrates that a rescaled random walk can travel from any point of the macroscopic interior box to a microscopic box near the origin, without coming close to the boundary, with a probability bounded below independently of $k$ and of the starting point. 

\begin{lemma}\label{lem:box-step}
For every $0<\delta<1/4$ there exist positive constants $C(\epsilon,\delta)>0$ and $k_0(\epsilon)\in \N$ such that for $k\ge k_0(\epsilon)$ and for every $\gamma \in\Omega_k$,
$$
 \mathbb P_\gamma \left( \{ X_{L_k^2}\in \mathcal{T}_{\delta,k}, \ X_t\in(0,L_k)^d\text{ for }0\le t\le L_k^2 \}
 \right)\ge C(\epsilon, \delta).
$$
\end{lemma}

\begin{proof}
We divide the proof of this lemma into four steps. 
\smallskip

\noindent {\em Step 1:} Let $\gamma \in \Omega_k$. We first scale this starting point $\gamma$. For each $1\le j\le d$, we have $r_k \le \gamma_j \le k-r_k$ with $r_k = \lceil \epsilon k \rceil$. Since, $L_k =k-m_S$, where $m_S$ is fixed, $\frac{\epsilon k}{L_k} \to \epsilon$ and $\frac{k-\epsilon k}{L_k} \to 1-\epsilon$ as $k$ tends to $\infty$.   
Also,
\begin{align*}
    \frac{\epsilon k}{L_k} \le \frac{\gamma_j}{L_k} \le \frac{k-\epsilon k}{L_k}.
\end{align*}
Thus, there exists $N_\epsilon' \in \N$ such that $ \frac{\epsilon}{2} \le \frac{\gamma_j}{L_k} \le 1-\frac{\epsilon}{2}$ and hence,
$$
s= \frac{\gamma}{L_k} \in [\epsilon/2, \ 1-\epsilon/2]^d \subseteq (0, 1)^d,
$$
for every $k \ge N_\epsilon'.$
Note that the target box $\mathcal{T}_{\delta, k}$ is the lattice version of the solid box $(\delta, 2\delta)^d$. Fix an interior point $$a \bydef \frac{3}{2}\delta \one \in (\delta, 2\delta)^d \subset (0, 1)^d.$$ 
The straight line segment
$$
\ell_s(t)=(1-t)s + t a, \quad t \in [0, 1],
$$
lies entirely inside $(0, 1)^d$ and its final point $\ell_s(1)=a$ is in $(\delta, 2\delta)^d$. 
Let us take a real number $\epsilon_0 > 0$ such that $$3\epsilon_0 < \min \{\epsilon/2, 1-\epsilon/2, 3\delta/2, 1-3\delta/2, \delta/2 \}.$$ 
Then it is easy to check that for every continuous path $g\in C([0, 1]; \R^d)$, 
\begin{align}\label{eq:margin-from-cube}
    g(t)\in (0, 1)^d \quad \text{for } t\in [0, 1) \quad \text{and } g(1) \in (\delta, 2\delta)^d,
\end{align}
whenever $ \| g - \ell_s \|_{\infty}  < 3\epsilon_0$ and $s \in [\epsilon/2, 1-\epsilon/2]^d$.

\smallskip
\noindent {\em Step 2:} 
Let us denote consider the translation of the path $\ell_s$,
$$
\phi_s(t) \bydef \ell_s(t)-s = t(a-s) \quad \text{for } t\in [0, 1],
$$
which starts at $0$ and ends at the point $a-s$.

Consider the open ball in $C([0, 1]; \R^d)$ given by
$$
\mathcal{U}_s \bydef \left\lbrace g\in C([0, 1]; \R^d) : \ \|g-\phi_s\|_\infty < \epsilon_0  \right\rbrace.
$$
Then from Proposition~\ref{prop:brownian-tube-intro} for the Brownian motion $W$ with covariance $\Sigma>0$, we get  
\begin{align} \label{eq:positive-prob}
    \mathbb P \left(\{W \in \mathcal{U}_s \} \right)>0.
\end{align}

\smallskip
\noindent {\em Step 3:} Now we shall make the above probability uniform over the compact set $[\epsilon/2, \ 1-\epsilon/2]^d$. For that purpose we note that the path $\phi_s$ depends continuously on $s$ in the uniform norm on $C([0,1];\R^d)$. 

By the compactness of $[\epsilon/2, \ 1-\epsilon/2]^d$, we get finitely many points $s^{(1)}, \ldots, s^{(M)}$ in $[\epsilon/2, \ 1-\epsilon/2]^d$ such that for every $s\in [\epsilon/2, \ 1-\epsilon/2]^d$ there exists $1\le i \leq M$ such that 
$$
\|s-s^{(i)}\| \le \epsilon_0.
$$
For each $1\le j \le M$, we consider the open ball $\mathcal{U}_{s_j}$ around $\phi_{s_j}$ in $C([0,1];\R^d)$. Then from \eqref{eq:positive-prob} we have
$$
p_i \bydef \mathbb P \left(\{W \in \mathcal{U}_{s_i} \} \right)>0 \quad \text{for } 1\le i \leq M.
$$

Apply \eqref{eq:brownian-portmanteau} to $\mathcal{U}=\mathcal U_{s_i}$ for each $1\le i \le M$ to get
\begin{align*}
     \liminf_{L\to\infty}\mathbb P( \{W^{(L)}\in\mathcal U_{s_i}\}) \ge\mathbb P(\{W\in\mathcal U_{s_i}\}).
\end{align*}
Thus, we can find a posive integer $k_0(\epsilon)$, depending only on $\epsilon$ and hence on the symbol $f$, such that for every $k\geq k_0(\epsilon)$,
\begin{align*}
    P(\{W^{(k)}\in\mathcal U_{s_i}\}) \geq \frac{1}{2} p_i, \quad \text{for } 1\le i \le M.
\end{align*}
Set,
$$
C(\epsilon, \delta) \bydef \frac12  \min \{p_i : 1\le i \le M \}.
$$
Clearly, this positive constant is independent of $k$ and the starting point $s$ in $\Omega_k$.

\smallskip
\noindent {\em Step 4:}
We now return to the lattice random walk from the limiting Brownian motion. Suppose $k\ge k_0(\epsilon) + m_S$ and $s=\gamma/L_k$ with $L_k=k-m_S$ in $\Omega_k$. Then there is an $1\le i \le M$ such that $\|s-s_i\|_\infty < \epsilon_0$. On the event $W^{(L_k)}\in\mathcal U_{s_i}$, for every $t\in[0,1]$,
\begin{align*}
 \big\|s+W^{(L_k)}(t)-\ell_{s_i}(t)\big\|_\infty
 &\le\|s-s_i\|_\infty
    +\|W^{(L_k)}(t)-t(a-s_i)\|_\infty <2\epsilon_0.
\end{align*}
By estimate \eqref{eq:margin-from-cube} in Step~1, the rescaled continuous walk $s+ W^{(L_k)}$ satisfies:
$$
s+ W^{(L_k)}(t) \in (0,1)^d \quad \text{for } t\in [0, 1), \quad \text{and } \ s+ W^{(L_k)}(1) \in (\delta,2\delta)^d.
$$
In particular, for $t=j/L_k^2$ with $0\le j < L_k^2$, we have $X_0=\gamma$ and
\begin{equation}\label{eq:brownian-legal-path}
 \frac{X_j}{L_k} = s+ W^{(L_k)}(j/L_k^2) = \in(0,1)^d\cap\Z^d,
 \quad \text{and} \quad  \frac{X_{L_k^2}}{L_k}\in (\delta, 2\delta)^d.
\end{equation}
This implies that $X_j \in (0, L_k)^d \cap \Z^d$ for $0 \le j < L_k^2$ and $X_{L_k^2} \in \mathcal{T}_{\delta, k}$. Therefore,
\begin{align*}
    \mathbb{P}_\gamma \left( \{ X_{L_k^2} \in \mathcal{T}_{\delta, k}, \ X_1, \ldots, X_{L_k^2 -1} \in (0, L_k)^d \}\right ) \ge \mathbb{P} \left( \{W^{(L_k)} \in \mathcal{U}_{s_i} \} \right) \ge C(\epsilon, \delta).
\end{align*}
\end{proof}

We show below for sufficiently large $k$, the sum of the coefficients of $b$ associated to the indices in the microscopic deeper box $\mathcal{T}_{\delta, k}$ is bounded away from zero.
\begin{lemma}\label{lem:corner-mass}
For every $0<\delta<1/4$ and all $k \ge \max\{2R\one, N_\vartheta \one, N_\epsilon \one, (k_0(\epsilon) + m_S)\one \}$,
$$
    \sum_{\gamma \in T_{\delta,k}}b_\gamma \ge \frac34 C(\epsilon,\delta).
$$
\end{lemma}

\begin{proof}
Let $k$ be as in the statement of the lemma. By Lemma~\ref{lem:domination},
$$b_\gamma \ge \sum_{\gamma \in V_n} K_n^{L_k^2}(\gamma, \gamma')b_{\gamma'},\quad \text{for } \gamma \in V_n',$$ where $n=k\one$. Summing over $\gamma \in T_{\delta,k}$ and discarding terms $\gamma' \notin\Omega_k$, we get
$$
 \sum_{\gamma \in \mathcal{T}_{\delta, k}} b_\gamma  \ge\sum_{\gamma \in \mathcal{T}_{\delta, k}}\sum_{\gamma' \in\Omega_k}
                      K_n^{L_k^2}(\gamma, \gamma') b_{\gamma'}.
$$
Recall that the matrix $K_n = B^{(n)2}$ is real positive semidefinite, and so is $K_n^{L_k^2}$.
Interchanging the two finite sums yields
\begin{align} \label{eq:final-estimate}
 \sum_{\gamma \in \mathcal{T}_{\delta, k}}b_{\gamma} \ge\sum_{\gamma' \in\Omega_k}b_{\gamma'}
       \sum_{\gamma \in \mathcal{T}_{\delta, k}}K_n^{L_k^2}(\gamma', \gamma).
\end{align}
Since $L_k=k-m_S$ and $m_j\le m_S$,
$$
 (0,L_k)^d\cap\Z^d\subseteq V_n'=\{x\in\Z^d:0\le x\le n-m\}.
$$
Thus, the lower bound as in Proposition~\ref{prop:killed-kernel}~(iii) can be applied to the right hand side of \eqref{eq:final-estimate} to obtain
\begin{align*}
 \sum_{\gamma \in \mathcal{T}_{\delta, k}}K_n^{L_k^2}(\gamma', \gamma)
 &\ge \mathbb P_{\gamma'} \left( \{X_{L_k^2}\in T_{\delta,k}, \  X_1,\ldots,X_{L_k^2 -1}\in V_n'\} \right)\\
 &\ge \mathbb P_{\gamma'} \left( \{X_{L_k^2}\in T_{\delta,k}, \ X_1,\ldots,X_{L_k^2 -1} \in (0, L_k)^d\} \right)\\
 &\ge C(\epsilon,\delta) \quad \text{(by Lemma~\ref{lem:box-step})}.
\end{align*}
Hence, from Proposition~\ref{prop:Omega_k-bound} we infer that
$$
 \sum_{\gamma \in \mathcal{T}_{\delta, k}} b_\gamma
 \ge C(\epsilon,\delta)\sum_{\gamma' \in\Omega_k}b_{\gamma'} \ge\frac34 C(\epsilon,\delta).
$$


\end{proof}

\subsection{Proof of Theorem~\ref{th:subclass conv}}\label{sub:Proof thm}
Finally, combining all the details, we conclude the proof of Theorem~\ref{th:subclass conv} in this section.
\begin{proof}[Proof of the Theorem~\ref{th:subclass conv}]
    Let $f$ be a Schur function on $\D^d$ with $\|f\|_\infty=1$ satisfying the hypothesis of Theorem~\ref{th:subclass conv}. For $n=n(k)=k\one$, let $q_n$ be a normalized eigenpolynomial of the problem in \eqref{Eig-problem} for $f$ associated with the largest eigenvalue $\sigma_n$. Since the problem in \eqref{Eig-problem} is equivalent to the matrix equation \eqref{eq:takagi-denominator}, Theorem~\ref{prop:extremal-perron} applies. Hence for $n\ge \max\{2R\one,\,N_\vartheta\one\}$, where  $R$ and $N_\vartheta$ are the constants given in beginning of Section~\ref{Sec:lattice} and \eqref{eq:Ntheta}, respectively, the largest eigenvalue $\sigma_n$ is simple and the normalized Takagi vector $b=(b_\gamma)_{\gamma\in V_n}$ is unique. Moreover, $b_\gamma\ge 0$ for all $\gamma\in V_n$, and $b$ satisfies \eqref{eq:positive-perron}. Hence, by \eqref{eq:numerator-denominator-coordinates}, $q_n$ is unique and $q_n^*(z)=\sum_{\gamma\in V_n}b_{\gamma} z^{\gamma},$ for $z\in\D^d$. Combining this with Lemma~\ref{lem:corner-mass}, for every $0<\delta<1/4$, and for all $n \ge \max\{2R\one, N_\vartheta \one, N_\epsilon \one, (k_0(\epsilon) + m_S)\one \}$, where $m_S$, $N_\epsilon$, and $k_0(\epsilon)$ are given as in beginning of the Section~\ref{Sec:lattice}, before Proposition~\ref{prop:Omega_k-bound}, and in Lemma~\ref{lem:box-step}, respectively, we get that for every $t\in(0,1)$,
 \begin{align}\label{eq: bound q_n^*}
 q_n^*(t\one)=\sum_{\gamma\le n} b_\gamma t^{|\gamma|_1}
 \ge \sum_{\gamma\in T_{\delta,k}} b_\gamma t^{|\gamma|_1}\ge  t^{2d\delta k}\sum_{\gamma\in T_{\delta,k}}b_\gamma
 \ge\frac{3}{4} C(\epsilon,\delta)t^{2d\delta k}.
 \end{align}
 where $T_{\delta,k}$ is as given in \eqref{eq:Tdelta}.
 Thus, 
 \[
 \liminf_{k\rightarrow\infty} \frac{1}{k}\log q_n^*(t\one)\ge 2d\delta \log t.
 \]
 Since $\delta$ is arbitrary in $(0,\frac{1}{4})$, we get that $\liminf\limits_{k\rightarrow\infty} \frac{1}{k}\log q_n^*(t\one)\ge 0$.
Since $\|q_n^*\|_{2}^2=\sum\limits_{\gamma\le n} |b_\gamma|^2=1$,   applying the Cauchy-Schwarz inequality, we obtain that for any $w\in\D^d$, 
\begin{align}\label{eq:upper bd q_n}
     \nonumber |q_n^*(z)|&\le \ltt\sum\limits_{\gamma\le n} |b_\gamma|^2\rtt^\frac{1}{2}\ltt\sum\limits_{\gamma\le n}|z^\gamma|^2 \rtt^\frac{1}{2}\\
     &\le  \ltt\sum\limits_{\gamma\in  \N_0^d}|z^\gamma|^2 \rtt^\frac{1}{2}= \prod_{l=1}^d \frac{1}{(1-|z_l|^2)^{\frac{1}{2}}}.
\end{align}
 Thus, for any $t\in(0,1)$ and $k\in\N$,
 \[
 \frac{1}{k}\log |q_n^*(t\one)|\le -\frac{d}{2k}\log(1-t^2). 
 \]
 Hence, for each $t\in(0,1)$, $\limsup\limits_{k\rightarrow\infty} \frac{1}{k}\log |q_n^*(t\one)|\le 0$.
 Consequently, for each $t\in(0,1)$,
 \begin{align}\label{eq:q_n^* limit}
     \lim_{k\infty} \frac{1}{k}\log |q_n^*(t\one)|=0.
 \end{align}
 Furthermore, by \eqref{eq:upper bd q_n}, for any $r\in(0,1)$,
 \[
 |q_n^*(z)|\le{(1-r^2)^{-\frac{d}{2}}}, \quad\text{for any } z\in r\D^d .
 \]
Hence, the sequence of psh functions $\Phi_n(z)=\frac{1}{k}\log |q_n^*(z)|$ is locally uniformly bounded on $\D^d$. Thus, by {\cite[Theorem~3.2.12, and the comment before Theorem~4.1.8]{Horm}}, $\Phi_n$ has a subsequence $\Phi_{n_\ell}$, where $n_\ell=k_\ell\one$, such that $\Phi_{n_\ell}$ converge to a psh function $\Phi$ in $L^1_{\operatorname{loc}}(\D^d)$, as $k_\ell\rightarrow\infty$. Hence, there exists a subsequence of $\Phi_{n_\ell}$, denoted as $\Phi_{n_{\ell_j}}$ such that $\Phi_{n_{\ell_j}}$ converges $\Phi$ pointwise almost everywhere in $\D^d$, as $n_{\ell_j}=k_{\ell_j}\one\rightarrow\infty$.
Consequently, by \eqref{eq:upper bd q_n}, it follows that for $\Phi(w)\leq 0$, almost everywhere in $\D^d$. However, as $\Phi$ is psh in $\D^d$, by sub-mean value property $\Phi(w)\leq 0$, for all $w\in\D^d$. However, by \eqref{eq:q_n^* limit}, and \cite[Theorem~4.1.8, and (3.2.6)]{Horm}, we yield, for each $t\in(0,1)$,
\[
0=\limsup_{j\rightarrow\infty} \Phi_{n_{\ell_j}}(t\one)\leq \Phi(t\one)\leq 0
\]
Hence, $\Phi(t\one)=0$, for each $t\in(0,1)$. Since $v$ is a non-positive psh function, by the maximum principle, $\Phi(w)=0$, for all $w\in\D^d$. This shows that every subsequence of $\Phi_n$ has a further subsequence which converges to the constant function $0$ in $L^1_{\operatorname{loc}}(\D^d)$. Hence, $\Phi_n$ converges to the constant function $0$ in $L^1_{\operatorname{loc}}(\D^d)$, as $n=k\one\rightarrow\infty$, which completes the proof of the Theorem~\ref{th:subclass conv} for normalized(with respect to $\|.\|_\infty$-norm) Schur function on $\D^d$. To generalize this for any Schur function $f$ on $\D^d$, it is enough to carry out the same proof with $\frac{f}{\|f\|_\infty}$.  
 \end{proof}
 
\section{Concluding remarks}\label{sec:conlusion}
We would like to point out that a rotation $z\mapsto\omega z$ and a global unimodular scalar leave the scheme equivariant. Thus, our analysis can be done for Schur class polynomial symbol $f$ whose coefficients satisfy
$$
c_\mu=e^{i\theta}\omega^\mu|c_\mu|, \quad \omega\in\T^d, \ \ \mu \in S.
$$

Non-diagonal sequences of multi-indices, non-polynomial symbols and lattices $H_f$ of finite index in $\Z^d$ are natural next cases worth thorough investigation.

The results of this article leave open the asymptotic distribution of the zeros of $q_n^*$, that is, of the poles of the Takagi-Pfister approximants, which we regard as the main open question on the subject. Theorem~\ref{th:subclass conv} asserts that the normalized zero currents $k^{-1}dd^c\log|q_n^*|$ tend to zero in $\D^d$, but it does not decide whether the denominators are eventually zero-free on compact subsets, in which case the convergence would be locally uniform. Positivity of the coefficients enters in two places, the spectral separation of the boundary layer and the strict positivity of the coefficients of the extremal denominators on the maximizing graph component. We expect both to persist for symbols whose boundary modulus has a unique non-degenerate maximum on $\T^d$, where $T_n^*T_n$ should behave semi-classically like a finite Dirichlet Toeplitz operator.

\vspace{2mm}
\noindent \textbf{Acknowledgment:} The research of the first author is supported by ANRF-NPDF (Grant No. PDF/2025/002836). He is also thankful for the generous support provided
by the SPARC (Project No. 1698) at the initial stage of this work at the Indian Institute of Science, Bengaluru. The research of the second author is supported by the postdoctoral fellowship at the Bergische Universität Wuppertal, Germany.

\vspace{2mm}
\noindent \textbf{AI disclosure:} During the elaboration of this article, we have benefited from feedback and bibliographical orientation offered by ChatGPT 6.2 (OpenAI) and Fable 5.2 (Anthropic) models. The authors take full responsibility for the contents and organization of this work.

\end{document}